\documentclass[11pt,a4paper]{article}
\usepackage{authblk}
\usepackage[T1]{fontenc}
\usepackage{lmodern}
\usepackage{amsmath,amssymb,amsthm}
\usepackage[margin=24.5mm,top=23mm,bottom=24mm]{geometry}
\usepackage{enumitem}
\usepackage[hidelinks]{hyperref}
\usepackage{microtype}
\setlist{topsep=5pt,itemsep=3pt,parsep=1pt}
\numberwithin{equation}{section}
\hypersetup{pdftitle={Multiplication operators as explicit counterexamples to the T2-problem of Halmos},pdfauthor={Catalin Badea and Ryan O'Loughlin}}

\newtheorem{mainthm}{Theorem}

\newtheorem{theorem}{Theorem}[section]
\newtheorem{lemma}[theorem]{Lemma}
\newtheorem{proposition}[theorem]{Proposition}
\newtheorem{corollary}[theorem]{Corollary}
\theoremstyle{remark}
\newtheorem{remark}[theorem]{Remark}
\newtheorem{question}[theorem]{Question}
\newcommand{\R}{\mathbb R}
\newcommand{\C}{\mathbb C}
\newcommand{\Z}{\mathbb Z}
\newcommand{\cP}{\mathcal P}          
\newcommand{\cB}{\mathcal B}          
\newcommand{\cW}{\mathcal W}          
\newcommand{\cI}{\mathcal I}          
\newcommand{\bM}{\mathbb M}           
\newcommand{\Lat}{\operatorname{Lat}}
\newcommand{\dist}{\operatorname{dist}}
\newcommand{\diag}{\operatorname{diag}}
\newcommand{\hT}{\widehat T}          
\newcommand{\tP}{\widetilde P}
\newcommand{\io}{\iota}
\newcommand{\norm}[1]{\left\lVert #1\right\rVert}
\newcommand{\ip}[2]{\langle #1,#2\rangle}
\newcommand{\cn}[1]{\lvert #1\rvert_2}        
\newcommand{\co}[1]{[z^{#1}]}                 
\newcommand{\wh}{\widehat}
\DeclareMathOperator{\Rea}{Re}
\allowdisplaybreaks[2]
\title{Multiplication operators as explicit counterexamples to the
\texorpdfstring{$T^2$}{T2}-problem of Halmos}
\author[1,2]{Catalin Badea}
\author[1]{Ryan O'Loughlin}
\affil[1]{Department of Mathematics and Statistics, University of Reading,
Whiteknights, Reading RG6~6AX, United Kingdom}
\affil[2]{UMR 8524 -- Laboratoire Paul Painlev\'e, Universit\'e de Lille, France}
\affil[ ]{\texttt{c.badea@reading.ac.uk} \quad \texttt{cbadea@univ-lille.fr} \quad
\texttt{r.d.oloughlin@reading.ac.uk}}
\affil[ ]{\url{https://www.reading.ac.uk/maths-and-stats/staff/catalin-badea}}
\affil[ ]{\url{https://www.ryanoloughlin.co.uk/}}
\date{}
\begin{document}
\maketitle

\begin{abstract}
We give two explicit counterexamples to the $T^2$-problem of Halmos on
Hilbert space. Each of them is the operator of multiplication by $z$
on a Hilbert space completion of the polynomials, and the two inner
products are specified by orthonormal bases of products of sparse
polynomials. Both operators are quasinilpotent contractions without
non-trivial closed invariant subspaces, and both squares have such
subspaces. For the first operator $T$ we have $\{T^2\}'=\{T\}'$. Its
square is strongly irreducible and has a continuum of invariant
subspaces, no two of which have a non-zero vector in common. Every
non-zero polynomial is cyclic for $T^2$, although the non-cyclic
vectors contain a dense linear subspace. The second operator is
unitarily equivalent to the operator matrix of Foia\c{s}, Jung, Ko and
Pearcy built on $T$, and its square is unitarily equivalent to
$T\oplus T$. We give a common proof that neither operator has a
non-trivial closed invariant subspace, with explicit estimates at
every stage. We also show that the $k$th power of each of the two
operators has a non-trivial closed invariant subspace if and only if
$k$ is even, and that $T$ has no bounded roots. Both examples work
over the real field as well.
\end{abstract}



\section{Introduction}\label{intro}

\subsection{The \texorpdfstring{$T^2$}{T2}-problem}

In 1970 Halmos~\cite{Halmos} formulated ten problems on bounded linear
operators on a separable, infinite-dimensional, complex Hilbert space.
In his discussion of the third problem, which concerns the invariant
subspaces of an invertible operator and of its inverse, he mentioned
a related question. It has become known as the \emph{$T^2$-problem}
of Halmos; see~\cite{CG1,CG2,FJKP}.

\begin{quote}
\emph{The $T^2$-problem.} If the square $T^2$ of an operator $T$ has a
non-trivial closed invariant subspace, must $T$ also have one?
\end{quote}

\noindent
Here a subspace is \emph{non-trivial} if it is neither $\{0\}$ nor the
whole space. Foia\c{s}, Jung, Ko and Pearcy~\cite{FJKP} suggested that
the $T^2$-problem might be equivalent to the invariant subspace
problem, and they proposed to study it by means of operator matrices.
For an operator $S$ on a Hilbert space $K$ let
\begin{equation}\label{AT}
 A_S=\begin{pmatrix}0&I\\ S&0\end{pmatrix}\qquad\text{on }K\oplus K .
\end{equation}
The square of $A_S$ is $S\oplus S$, which is reduced by the two
coordinate subspaces. Thus the $T^2$-problem contains the question
whether every operator of the form $A_S$ has a non-trivial closed
invariant subspace. This approach was developed further
in~\cite{CG1,CG2}.

In Banach spaces the $T^2$-problem was settled long ago. Read~\cite{Read86} constructed an operator on $\ell^1$
without non-trivial closed invariant subspaces such that all its
powers of order at least two have such subspaces. See
also~\cite{Read85} and~\cite{FJKP}. In the opposite direction,
Gallardo-Guti\'errez and Read~\cite{GR} constructed a quasinilpotent
operator $S$ on $\ell^1$ such that $f(S)$ has no non-trivial closed
invariant subspace for every non-constant analytic germ $f$ at $0$.

On a Hilbert space, a counterexample to the $T^2$-problem is in
particular an operator without non-trivial closed invariant
subspaces. The invariant subspace problem on Hilbert space was
recently solved in the negative by Claude
(Anthropic)~\cite{Claude}, and expositions of the construction were
given in~\cite{Badea1} and~\cite{Tao}. It has been remarked in \cite{Badea1} (see also \cite{Badea2}) 
that counterexamples can be taken to be quasinilpotent. In this paper we give two
explicit counterexamples to the $T^2$-problem. Each of them is the
operator of multiplication by $z$ on a Hilbert space completion of
the polynomials, for an inner product which is given by an explicit
orthonormal basis. The idea of prescribing a norm on the polynomials
and of studying multiplication by $z$ goes back to Enflo's
counterexample on a Banach space~\cite{Enflo}. For the first operator
$T$, the square commutes
with no non-trivial idempotent. The second operator is unitarily
equivalent to the operator matrix $A_T$ of~\eqref{AT}. Since the
square of $A_T$ is reducible, the second operator also answers in the
negative the question of Pearcy, recorded
in~\cite[p.~898]{Halmos}, whether an operator with a reducible square
must have a non-trivial invariant subspace. Both questions have also
been answered in the negative by Sendall~\cite{Sendall}, and the
$T^2$-problem by Kmita and Lizama~\cite{KL2} as well. Their results
are described in Section~\ref{related}.

\subsection{The two operators}\label{twoops}
Let $\cP$ be the vector space of the complex polynomials in one
variable $z$. Both examples are defined by means of one sequence of
integers. Let $d_0=1$ and, for $n\ge1$,
\begin{equation}\label{recursion}
 a_n=(2d_{n-1})^{d_{n-1}},\qquad m_n=a_n^{4d_{n-1}},\qquad
 d_n=2m_nd_{n-1}.
\end{equation}
The first values are $a_1=2$, $m_1=16$ and $d_1=32$, and the integers
$d_n$ grow very rapidly. For instance $a_2=2^{192}$ and
$d_2=2^{24582}$.

For $n\ge1$ we define a monomial $w_n$ and a binomial $b_n$ by
\begin{equation}\label{wb}
 w_n(z)=m_nz^{d_{n-1}},\qquad b_n(z)=1-2w_n(z)^{m_n}.
\end{equation}
Next we define, for every $n\ge1$, a family of $2m_n$ polynomials
$F_{n,j,\delta}$, where $0\le j<m_n$ and $\delta\in\{0,1\}$. For
$j=0$ we put $F_{n,0,0}=1$ and $F_{n,0,1}=b_n$, and for $1\le j<m_n$
\begin{equation}\label{factors}
 F_{n,j,\delta}(z)=w_n(z)^jb_n(z)^{\delta}
 +\Bigl(1-\frac j{m_n}\Bigr)a_nz\,w_n(z)^{j-1}b_n(z)^{1-\delta}.
\end{equation}
Each of these polynomials has at most three non-zero coefficients,
and its degree is less than $d_n$. We call them the \emph{factors} at
the \emph{level} $n$. Finally let $\cB_0=\{1\}$ and, for $n\ge1$,
\begin{equation}\label{basis}
 \cB_n=\Bigl\{\prod_{s=1}^nF_{s,j_s,\delta_s}:\ 0\le j_s<m_s,\
 \delta_s\in\{0,1\}\Bigr\},\qquad \cB=\bigcup_{n\ge0}\cB_n .
\end{equation}
Thus $\cB_n$ consists of the products of $n$ factors, one at each of
the levels $1,\dots,n$, and the sets $\cB_n$ increase with $n$
because $F_{n,0,0}=1$. All the exponents and all the coefficients are
determined by the single recursion~\eqref{recursion}. For instance
$w_1(z)=16z$ and $b_1(z)=1-2(16z)^{16}$, and $\cB_1$ consists of the
$32$ polynomials $F_{1,j,\delta}$.

We shall prove that $\cB_n$ is a basis of the space of the
polynomials of degree less than $d_n$, so that $\cB$ is a basis of
the vector space $\cP$ (Lemma~\ref{basislemma}). Hence there is a
unique inner product on $\cP$ for which $\cB$ is orthonormal.
Throughout the paper, $H$ denotes the Hilbert space completion of
$\cP$ for this inner product.

For the second example we use the family of polynomials
\begin{equation}\label{secondbasis}
 \cB^{[2]}=\{F(z^2),\,zF(z^2):F\in\cB\}.
\end{equation}
Every polynomial is in a unique way the sum of an even polynomial
$p_0(z^2)$ and of an odd polynomial $zp_1(z^2)$. Since $\cB$ is a
basis of $\cP$, it follows that $\cB^{[2]}$ is a basis of $\cP$ as
well. We denote by $H^{[2]}$ the Hilbert space completion of $\cP$
for the inner product for which $\cB^{[2]}$ is orthonormal.

Our first main result says that multiplication by $z$ on each of
these two spaces is a counterexample to the $T^2$-problem.

\begin{mainthm}[Two counterexamples to the $T^2$-problem]\label{thm:main}
\leavevmode
\begin{enumerate}[label=\textup{(\roman*)},ref=\roman*]
\item\label{M:space} Multiplication by $z$ on $\cP$ extends to a
bounded operator $T$ on $H$, and $T$ is a quasinilpotent contraction.
\item\label{M:trans} The operator $T$ has no non-trivial closed
invariant subspace.
\item\label{M:square} The operator $T^2$ has non-trivial closed
invariant subspaces. More precisely, there are a vector $f\in H$ and a
bounded linear functional $\lambda$ on $H$ such that
$\lambda(T^{2j}f)=0$ for every $j\ge0$ and $\lambda(Tf)=8/113$.
\item\label{M:second} Multiplication by $z$ on $\cP$ extends to a
bounded operator on $H^{[2]}$. This operator is quasinilpotent, it
has norm one, and it is unitarily equivalent to the operator matrix
$A_T$ of~\eqref{AT}. It has no non-trivial closed invariant subspace.
Its square is reduced by the closure of the even polynomials and by
the closure of the odd polynomials.
\end{enumerate}
The same assertions hold over the real field, that is, for the
completions of the space of the polynomials with real coefficients.
\end{mainthm}

In~(\ref{M:square}) the closed linear span of the vectors $T^{2j}f$,
$j\ge0$, is invariant under $T^2$. It is not zero, because
$\lambda(Tf)\ne0$ forces $f\ne0$, and it is a proper subspace, because
it is contained in the kernel of $\lambda$. The number $8/113$ is the
norm of the first finite matrix of the construction, and it differs
from $\norm T$ by at most $2^{-149}$ (Lemma~\ref{levelone}).
In~(\ref{M:second}) the restrictions of the square to the two
reducing subspaces are unitarily equivalent to $T$.

We add two complements to Theorem~\ref{thm:main}. First, $T$ and $-T$
are the only bounded square roots of $T^2$
(Corollary~\ref{commcor}), whereas $T$ itself has no bounded root of
any order (Theorem~\ref{thm:C}). Secondly, neither of the two squares
has a non-trivial hyperinvariant subspace. Recall that a closed
subspace is \emph{hyperinvariant} for an operator $S$ if it is
invariant under every operator which commutes with $S$. Since $S$
commutes with $S^2$, a hyperinvariant subspace of $S^2$ is invariant
under $S$.

Multiplication by $z$ on a completion of the polynomials is a
universal model. Indeed, every operator $S$ without non-trivial
closed invariant subspaces on an infinite-dimensional Hilbert space
can be realised in this way. For a non-zero vector $u$ the map
$p\mapsto p(S)u$ is injective and has dense range, and with the inner
product $\ip pq=\ip{p(S)u}{q(S)u}$ it extends to a unitary operator
from the completion of $\cP$ onto the space, which carries
multiplication by $z$ to $S$. Our aim is the opposite one, namely to
write down the inner product and the operator without first
constructing $S$. No matrices are needed to define either operator.

The common proof of the absence of invariant subspaces follows the
proof of~\cite{Claude} closely. It uses the same construction of
finite-dimensional spaces as orthogonal sums of copies of the
preceding space, the same isometric inclusion into two of the
summands, and the same polynomial approximation argument. As is
observed in~\cite[Section~3]{Tao}, the inductive limit
in~\cite{Claude} is explicit, but the inclusions complicate its
description in coordinates. Here the inclusion of one polynomial space
into the next one is $p\mapsto p$. Moreover the dimensions
in~\cite{Claude} depend on lower bounds which are obtained by
compactness~\cite[Section~9c]{Badea1}, whereas here an explicit lower
bound shows that the dimensions prescribed by~\eqref{recursion}
suffice.

\subsection{Terminology}\label{terminology}

Unless otherwise indicated, operators are bounded and linear, and an
\emph{invariant subspace} is a closed invariant subspace. Let $S$ be
an operator on a Hilbert space $K$. We write $\Lat S$ for the lattice
of the closed subspaces which are invariant under $S$, and we write
$\{S\}'$ for the commutant of $S$ and $\{S\}''$ for its bicommutant.
Following Halmos, we call $S$ \emph{transitive} if
$\Lat S=\{\{0\},K\}$, and \emph{intransitive} otherwise. A vector
$f\in K$ is \emph{cyclic} for $S$ if the linear span of its orbit
$\{S^kf:k\ge0\}$ is dense in $K$. Thus $S$ is transitive if and only
if every non-zero vector is cyclic for $S$. An operator is called
\emph{strongly irreducible} if the only idempotents in its commutant
are $0$ and $I$. We write
\[
 \cW(S)=\overline{\{p(S):p\in\cP\}}^{\,\mathrm{WOT}}
\]
for the closure, in the weak operator topology, of the unital algebra
of the polynomials in $S$. A closed subspace is invariant under $S$
if and only if it is invariant under $\cW(S)$, and an operator
commutes with $S$ if and only if it commutes with $\cW(S)$.

In this terminology, Theorem~\ref{thm:main} says that $T$ and $A_T$
are transitive and that their squares are intransitive.

\subsection{The square of the first operator}

Our second main result describes the square of the first operator in
more detail. It shows that no non-trivial invariant subspace of $T^2$
is the range of an idempotent which commutes with $T^2$, that $T^2$
has many invariant subspaces, and that no proper invariant subspace of
$T^2$ contains a non-zero polynomial.

\begin{mainthm}[The square of $T$]\label{thm:A}
Let $T$ be the operator of Theorem~\textup{\ref{thm:main}}.
\begin{enumerate}[label=\textup{(\roman*)},ref=\roman*]
\item\label{A:comm} $\{T^2\}'=\{T\}'=\cW(T)$. In particular this
algebra is commutative, the only idempotents which commute with $T^2$
are $0$ and $I$, so that $T^2$ is strongly irreducible, and
$T\in\{T^2\}''$.
\item\label{A:even} Let $M$ be a non-zero proper closed subspace of
$H$ which is invariant under $T^2$. Put $M_s=(I+sT)M$ for $s\in\C$ and
$M_\infty=\overline{TM}$. These are non-zero proper closed subspaces
which are invariant under $T^2$. Whenever $s\ne t$ in
$\C\cup\{\infty\}$, we have $M_s\cap M_t=\{0\}$, the sum $M_s+M_t$ is
dense in $H$ but not closed, and the Friedrichs angle between $M_s$
and $M_t$ is zero.
\item\label{A:cyclic} Every non-zero polynomial is cyclic for $T^2$.
Thus no proper closed invariant subspace of $T^2$ contains a non-zero
polynomial. There is also a dense linear subspace of $H$ none of whose
vectors is cyclic for $T^2$.
\item\label{A:dist} $T\notin\cW(T^2)$. More precisely,
\[
 \frac{8}{113(1+2^{-109})}\ \le\ \dist\bigl(T,\cW(T^2)\bigr)\ \le\ \norm T
 \ \le\ \frac{8}{113}+2^{-149}.
\]
\end{enumerate}
\end{mainthm}

Part~(\ref{A:comm}) follows from two facts. No non-zero bounded
operator anticommutes with $T$ (Theorem~\ref{anticomm}), and every
operator which commutes with $T$ is the limit, in the strong operator
topology, of a sequence of polynomials in $T$
(Theorem~\ref{commT}). In part~(\ref{A:even}) one can take for $M$ the
closed linear span of the vectors $T^{2j}f$ of
Theorem~\ref{thm:main}(\ref{M:square}). The definition of the
Friedrichs angle is recalled in Section~\ref{ss:angles}. By
parts~(\ref{A:comm}) and~(\ref{A:dist}), the bicommutant
$\{T^2\}''=\cW(T)$ of $T^2$ is strictly larger than the weakly closed
algebra $\cW(T^2)$ generated by $T^2$, and the distance from $T$ to
$\cW(T^2)$ is almost equal to the norm of $T$. Sharper bounds are
given in Proposition~\ref{sharp}.

\subsection{Powers and roots}\label{ss:powersintro}

Our third main result concerns the other powers of the two operators
and the roots of $T$. It involves a family of operators which contains
both examples. Let $r\ge1$ be an integer. For a Hilbert space $K$ we
write $K^{(r)}$ for the orthogonal sum of $r$ copies of $K$, and for
an operator $S$ on $K$ we write $S^{(r)}$ for the operator on
$K^{(r)}$ which acts as $S$ on each copy. Let $R_r(S)$ be the operator
on $K^{(r)}$ given by
\begin{equation}\label{Rr}
 R_r(S)(u_0,u_1,\dots,u_{r-1})=(u_1,\dots,u_{r-1},Su_0).
\end{equation}
Thus $R_1(S)=S$ and $R_2(S)=A_S$, and $R_r(S)^r=S^{(r)}$ for every
$r$. The corresponding polynomial models are defined as
in~\eqref{secondbasis}. The family
\begin{equation}\label{rbasis}
 \cB^{[r]}=\{z^iF(z^r):\ 0\le i<r,\ F\in\cB\}
\end{equation}
is a basis of $\cP$, and we denote by $H^{[r]}$ the Hilbert space
completion of $\cP$ for the inner product for which $\cB^{[r]}$ is
orthonormal. Thus $H^{[1]}=H$, and $H^{[2]}$ is the second space of
Theorem~\ref{thm:main}.

\begin{mainthm}[Powers and roots]\label{thm:C}
Let $T$ be the operator of Theorem~\textup{\ref{thm:main}}.
\begin{enumerate}[label=\textup{(\roman*)},ref=\roman*]
\item\label{C:T} For every integer $k\ge1$, the operator $T^k$ is
transitive if and only if $k$ is odd. If $k$ is even, then
$\cW(T^k)=\cW(T^2)$, so that $T^k$ and $T^2$ have the same invariant
subspaces. Moreover $\{T^k\}'=\{T\}'$ for every $k\ge1$.
\item\label{C:Rr} Let $r\ge1$. Multiplication by $z$ on $\cP$ extends
to a bounded operator on $H^{[r]}$, which is a quasinilpotent
contraction and is unitarily equivalent to $R_r(T)$. For every
$k\ge1$, its $k$th power is transitive if and only if
$\gcd(k,2r)=1$. In particular $A_T^k$ is transitive if and only if $k$
is odd.
\item\label{C:roots} Let $r\ge2$. There is no bounded operator $X$ on
$H$ with $X^r=T$. More generally, there is no closable linear operator
$J$ in $H$, with domain $\mathcal D(J)\ne\{0\}$, such that
$J\mathcal D(J)\subseteq\mathcal D(J)$ and $J^rx=Tx$ for every
$x\in\mathcal D(J)$.
\end{enumerate}
\end{mainthm}

Thus each of the two operators of Theorem~\ref{thm:main} has exactly
the odd positive integers as transitive exponents. For every $r\ge2$
the operator $R_r(T)$ is transitive, whereas its $r$th power is the
orthogonal sum of $r$ copies of $T$. The proof of
part~(\ref{C:T}) rests on the fact that
\[
 \Bigl(\frac{m_n}{a_n}\Bigr)^2\,T^{2d_{n-1}}\longrightarrow T^2
 \qquad(n\to\infty)
\]
in the strong operator topology (Lemma~\ref{return}), and on an
arithmetical property of the integers $d_n$ (Lemma~\ref{gcd}).

Section~\ref{complements} contains some complements. We describe the
commutant of $R_r(T)$, the reducing subspaces and the square roots of
$A_T^2$, and some properties of the lattice of the invariant subspaces
of $T^2$, about which we ask a question. We also show that
\[
 0<\norm T-\frac8{113}<2^{-48490},\qquad
 \dist\bigl(T,\cW(T^2)\bigr)\ge\frac{8}{113\,(1+2^{-48000})}.
\]

\subsection{Related results}\label{related}

Sendall~\cite{Sendall} constructs, for every $m\ge2$, a transitive
quasinilpotent contraction with a unitary symmetry of order $m$ whose
$m$th power is the orthogonal sum of $m$ transitive operators. Our
second example admits such a symmetry for $m=2$, whereas for the
first example no non-zero bounded operator anticommutes with $T$
(Theorem~\ref{anticomm}). The operators $R_m(T)$ of
Theorem~\ref{thm:C}(\ref{C:Rr}) are explicit examples with a symmetry
of order $m$, for every $m\ge2$ (Remark~\ref{gradings}).

Kmita and Lizama~\cite[Theorem~E and Proposition~11.2]{KL2}
obtained a negative answer to the $T^2$-problem by a different
method. For every integer $m\ge2$ they construct an invertible
contraction $V$ such that, for each positive integer $k$, $V^k$
is transitive if and only if $1\le k<m$. In particular, for $m=2$
the operator $V$ is transitive, and its square is intransitive and
has the whole unit circle as its spectrum. In another direction,
they construct in~\cite[Theorem~B]{KL2} a transitive quasinilpotent
operator $Q$ such that $Q$ belongs to the norm-closed unital
algebra generated by $f(Q)$ for every non-constant holomorphic
germ $f$ at zero. In particular, all the positive powers of $Q$
are transitive. For the two operators of Theorem~\ref{thm:main} the
transitive powers are exactly the odd ones, by Theorem~\ref{thm:C}.
As is reported in~\cite[Section~11.2]{KL2}, Y.~Lin has announced
quasinilpotent operators $V$ such that $V^k$ is transitive precisely
when no prime number in a prescribed set divides $k$. By
Theorem~\ref{thm:C}, the operators $R_r(T)$ are explicit examples with
this property for the set of the prime divisors of $2r$. For $T$ and
for $A_T$ this set is $\{2\}$.

\subsection{The ideas of the proofs}\label{ideas}

\emph{Transitivity.} For $n\ge0$ let $H_n$ be the space of the
polynomials of degree less than $d_n$. By the definition~\eqref{basis}
of the basis, for every $n\ge1$ the space $H_n$ is the orthogonal sum
of the $2m_n$ subspaces $F_{n,j,\delta}H_{n-1}$, each of which is an
isometric copy of $H_{n-1}$. It is more convenient to use the $2m_n$
copies $g_jH_{n-1}$, where the polynomials $g_j$ are the normalised
sums and differences of the factors $F_{n,j,0}$ and $F_{n,j,1}$;
see~\eqref{gj}. We call these copies the blocks of $H_n$. The
subspace $H_{n-1}$ is not one of them. It is embedded diagonally into
two distinguished blocks. Let $T_n$ be the matrix, in orthonormal
coordinates, of multiplication by $z$ on $H_n$ followed by the
deletion of the term of degree $d_n$. The construction rests on two
estimates, which hold for $n\ge2$ (Proposition~\ref{estimates}).
First, $T_n$ is close to the matrix which acts as $T_{n-1}$ on every
block. Secondly, the multiple $(m_n/a_n)\,T_n^{\,d_{n-1}}$ of a high
power of $T_n$ is close to the matrix which acts as $-T_{n-1}$ on one
of the two distinguished blocks, as $T_{n-1}$ on the other one, and as
zero on all the other blocks. The opposite signs permit us to separate
the two distinguished blocks. At a transition to a level $n\ge4$, two
polynomials in $T_{n-1}$ without constant and linear terms, each of
operator norm at most one, can be approximated on the two
distinguished blocks by a single polynomial in $T_n$ which is close
to zero on the remaining blocks (Proposition~\ref{gluing}). Starting
at a level $n\ge4$ and iterating this up to a level $N>n$, we can
prescribe $2^{N-n}$ such actions of norm at most one. The error is at
most $2\mu_n^2$ at the level $N$ and at most $3\mu_n^2$ on $H$,
independently of $N$ (Lemma~\ref{iteration}). Here $\mu_n>0$ is an
explicit number which depends only on $n$. The restriction to actions
of norm at most one is essential for this uniformity.

To prove that $T$ is transitive we must find, for given unit vectors
$f$ and $g$, a polynomial $p$ with $\ip{p(T)f}{g}\ne0$. We fix a
level $n$ at which $f$ and $g$ are well approximated. In at least
half of the $2^{N-n}$ distinguished blocks the normalised components
of $f$ and of $g$ are then close to two fixed vectors. For each such
block we find a power of $T_n$ whose matrix coefficient on these
components has modulus at least $\mu_n$ (Lemma~\ref{lowerr}). The
crucial point is that this lower bound and the error $3\mu_n^2$ are
independent of $N$, that is, of how far we subsequently go in the
construction. Prescribing these powers, with suitable constants of
modulus one, on the corresponding blocks, we obtain the polynomial
$p$. For the operators $R_r(T)$, and in particular for $A_T$, we apply
the same argument to $r$-tuples of vectors, after interlacing the
coefficients of $r$ polynomials as in~\eqref{rbasis}.

\smallskip
\emph{The invariant subspaces of $T^2$.} The proof that $T^2$ is
intransitive uses an exact parity identity. If $d$ is even and $f$
and $G$ are polynomials of degree less than $d$ such that $fG$ is an
even polynomial, then the coefficient of $z^{d-1}$ in $G\cdot z^{2j}f$
vanishes for every $j\ge0$. In other words, the functional
$u\mapsto\co{d-1}(Gu)$ vanishes on the polynomials $z^{2j}f$. We show
that a polynomial $f$ and a functional of this kind can be transported
from each finite-dimensional space of the construction to the next
one, with an exact parity identity at every level and with summable
errors. For the estimates of the errors we also require that
$f(0)=G(0)=0$. The transport requires different extensions for $f$ and
for $G$ (Section~\ref{square}). In the limit we obtain the vector $f$
and the functional $\lambda$ of
Theorem~\ref{thm:main}(\ref{M:square}).

\smallskip
\emph{The other powers.} In the limit, the second of the two
estimates above shows that the operators
$(m_n/a_n)^2\,T^{2d_{n-1}}$ converge to $T^2$ in the strong operator
topology. Hence, for every $j\ge2$, the power $T^j$ is the strong
limit of scalar multiples of the powers $T^{\,j+2(d_{n-1}-1)}$. If $k$
is odd, an arithmetical property of the integers $d_n-1$ then shows
that the weakly closed algebra generated by $T^k$ contains $T^j$ for
every $j\ge2$, and the transitivity of $T^k$ follows from that of $T$.
The same argument applies to the operators $R_r(T)$.

\subsection{Organisation}
Section~\ref{model} contains the construction of the space $H$ and of
the operator $T$, and describes $T$ as a norm limit of operators which
are unitarily equivalent to finite matrices with infinite
multiplicity. It also contains the description of the spaces
$H^{[r]}$. Section~\ref{transitive} proves that the operators
$R_r(T)$, and in particular $T$ and $A_T$, are transitive, by one
argument. Section~\ref{square} constructs the invariant subspaces of
$T^2$ and completes the proof of Theorem~\ref{thm:main}.
Section~\ref{commutants} deals with the commutants of $T^2$ and of $T$
and completes the proof of Theorem~\ref{thm:A}. Section~\ref{powers}
deals with the powers and contains the proof of
Theorem~\ref{thm:C}. Section~\ref{complements} contains the
complements and a question.

\subsection{Conventions}
Inner products are linear in the first variable. Vectors in $\C^r$
and matrices are indexed from zero, and $(e_i)$ denotes the standard basis
of the relevant space $\C^r$. We write $\norm{\cdot}_2$ for the
Euclidean norm, $\norm{\cdot}$ for operator norms and $\bM_r$ for the
algebra of complex $r\times r$ matrices. The symbol $\delta_{i,j}$ is
equal to $1$ if $i=j$ and to $0$ otherwise. For a polynomial or
Laurent polynomial $F$ we write $\co jF$ for the coefficient of $z^j$
in $F$. A polynomial is \emph{even} if it contains only even powers of
$z$, and \emph{odd} if it contains only odd powers of $z$.

\section{The polynomial model}\label{model}

This section contains the construction and all the estimates on which
the later sections depend. It is organised as follows. In
Section~\ref{ss:basis} we prove that $\cB$ is a basis of $\cP$. In
Section~\ref{ss:coord} we introduce orthonormal coordinates on the
spaces of the polynomials of bounded degree, and the matrices $T_n$
of multiplication by $z$ in these coordinates. In
Sections~\ref{ss:fact} and~\ref{ss:est} we factorise the change of
basis and we derive the estimates for the matrices $T_n$. In
Section~\ref{ss:limit} we show that multiplication by $z$ extends to a
quasinilpotent contraction $T$ on $H$, which is the norm limit of
operators built from the matrices $T_n$. Section~\ref{ss:first}
treats the first level explicitly, and Section~\ref{ss:second}
describes the spaces $H^{[r]}$ and the second operator. The notation which is used in the
later sections is collected in Section~\ref{ss:summary}. The absence
of invariant subspaces is proved in Section~\ref{transitive}.

\subsection{The basis}\label{ss:basis}
Recall the integers $d_n$, $a_n$ and $m_n$ of~\eqref{recursion}, the
polynomials $w_n$, $b_n$ and $F_{n,j,\delta}$ of~\eqref{wb}
and~\eqref{factors}, and the sets $\cB_n$ of~\eqref{basis}. Every
$d_n$ is a power of two, and $d_n\ge32$ for $n\ge1$. For $n\ge0$ let
\[
 H_n=\{p\in\cP:\deg p<d_n\}.
\]
Thus $H_n$ is a vector space of dimension $d_n$, the space $H_0$
consists of the constants, and $\cP$ is the union of the increasing
sequence $(H_n)$.

Most computations compare two consecutive spaces $H_{n-1}$ and $H_n$.
For a fixed $n\ge1$ we then use the abbreviations
\begin{equation}\label{abbrev}
 d=d_{n-1},\quad a=a_n,\quad m=m_n,\quad D=2m,\quad q=d_n=dD,\quad
 w=w_n,\quad \alpha_j=1-\frac jm .
\end{equation}
Thus $a=(2d)^d$, $m=a^{4d}$, $w=mz^d$ and $b_n=1-2w^m$, and the
factors~\eqref{factors} are
$F_{n,j,\delta}=w^jb_n^{\delta}+\alpha_j\,az\,w^{j-1}b_n^{1-\delta}$
for $1\le j<m$.

The sum and the difference of the two factors with the same index $j$
have a simple form. Let $h^\pm_0=1$ and
\begin{equation}\label{hpm}
 h_j^\pm=w^j\pm\alpha_j\,az\,w^{j-1}\qquad(1\le j<m).
\end{equation}
Since $1+b_n=2(1-w^m)$ and $1-b_n=2w^m$, the definition~\eqref{factors}
gives
\begin{equation}\label{sumdiff}
 F_{n,j,0}+F_{n,j,1}=2(1-w^m)\,h_j^+,\qquad
 F_{n,j,0}-F_{n,j,1}=2w^m\,h_j^-\qquad(0\le j<m).
\end{equation}

\begin{lemma}\label{basislemma}
\begin{enumerate}[label=\textup{(\alph*)},ref=\alph*]
\item\label{bas:basis} For every $n\ge0$ the set $\cB_n$ is a basis of
$H_n$, and the $d_n$ products in~\eqref{basis} are distinct. Moreover,
for $n\ge1$ the polynomials $z^iF_{n,j,\delta}$, with $0\le i<d$,
$0\le j<m$ and $\delta\in\{0,1\}$, form a basis of $H_n$.
\item\label{bas:inner} There is a unique inner product on $\cP$ for
which $\cB$ is orthonormal. Its completion $H$ is a separable
infinite-dimensional Hilbert space, and every $H_n$ is a closed
subspace of $H$.
\end{enumerate}
\end{lemma}

\begin{proof}
(\ref{bas:basis}) The assertion holds for $n=0$. Let $n\ge1$, suppose
that $\cB_{n-1}$ is a basis of $H_{n-1}$ with $d$ elements, and
use~\eqref{abbrev}. We claim that $\deg h_j^\pm=jd$. For $j=0$ this is
clear. Let $j\ge1$. If $d>1$, the second term in~\eqref{hpm} has
degree $(j-1)d+1<jd$. If $d=1$, the coefficient of $z^j$ in $h_j^\pm$
is $m^{j-1}(m\pm\alpha_ja)$, which is not zero because $m>a$. Hence,
for each choice of the sign, the polynomials $z^ih_j^\pm$, with
$0\le i<d$ and $0\le j<m$, have the distinct degrees
$0,1,\dots,md-1$, and they form a basis of the space of the
polynomials of degree less than $md$.

Now $q=2md$ and $w^m=m^mz^{md}$. Hence every $p\in H_n$ has a unique
representation
\begin{equation}\label{split}
 p=(1-w^m)\,u+w^m\,v=u+w^m(v-u),\qquad\deg u,\deg v<md .
\end{equation}
Indeed, the coefficients of $p$ of degree less than $md$ determine
$u$, and the other coefficients determine $v-u$. We expand $u$ in the
basis $(z^ih_j^+)$ and $v$ in the basis $(z^ih_j^-)$.
By~\eqref{split} and~\eqref{sumdiff}, the $2md=q$ polynomials
$z^iF_{n,j,\delta}$ span $H_n$. Since $\dim H_n=q$, they form a basis
of $H_n$. For fixed $j$ and $\delta$ we may replace the monomials
$1,z,\dots,z^{d-1}$ by the basis $\cB_{n-1}$ of $H_{n-1}$. The family
obtained in this way is $\cB_n$, by~\eqref{basis}. It is a basis of
$H_n$, and it has $q$ elements.

(\ref{bas:inner}) Since $F_{n,0,0}=1$, we have
$\cB_{n-1}\subseteq\cB_n$. Any two polynomials lie in some $H_n$, and
by~(\ref{bas:basis}) they have unique expansions in $\cB_n$. We let
their inner product be the usual inner product of the vectors of the
coefficients. This does not depend on $n$, because the expansions in
$\cB_\ell$, for $\ell>n$, are obtained by adjoining zero coefficients.
The uniqueness is clear. The countable orthonormal family $\cB$ spans
$\cP$, so $H$ is separable and infinite-dimensional. Each $H_n$ is
finite-dimensional, hence closed in $H$.
\end{proof}

We write $\norm{\cdot}_H$ for the norm of $H$.

\begin{remark}\label{notfunctions}
The meaning of the elements of $H$ requires some care. The polynomials
$b_n$, $n\ge1$, belong to $\cB$ and satisfy $b_n(0)=1$. Hence the
polynomials $N^{-1}(b_1+\dots+b_N)$ have norm $N^{-1/2}$ and take the
value $1$ at $0$. Thus evaluation at $0$ is unbounded on $\cP$ for the
norm of $H$, and the elements of $H$ are not functions in any obvious
sense. More precisely, the norm of the evaluation at $0$ on $H_n$ is
$2^{n/2}$. Indeed, exactly the $2^n$ products in~\eqref{basis} with
$j_1=\dots=j_n=0$ take the value $1$ at $0$, and all the other
products vanish there.
\end{remark}

\subsection{Orthonormal coordinates}\label{ss:coord}
Fix $n\ge1$ and use~\eqref{abbrev}. By~\eqref{sumdiff} the sum and
the difference of the factors $F_{n,j,0}$ and $F_{n,j,1}$ are simpler
than the factors themselves. We therefore replace each such pair by
its normalised sum and difference. For $0\le j<m$ put
\begin{equation}\label{gj}
 g_j=\frac{F_{n,j,0}+F_{n,j,1}}{\sqrt2}=\sqrt2\,(1-w^m)\,h_j^+,\qquad
 g_{m+j}=\frac{F_{n,j,0}-F_{n,j,1}}{\sqrt2}=\sqrt2\,w^m\,h_j^- .
\end{equation}
This defines $D=2m$ polynomials $g_0,\dots,g_{D-1}$. They depend on
$n$, which is not shown in the notation.

\begin{lemma}\label{isometries}
For each of the $2m$ factors $F=F_{n,j,\delta}$, and for each of the
$D$ polynomials $F=g_j$, multiplication by $F$ is an isometry of
$H_{n-1}$ into $H_n$. In each of the two families the ranges are
mutually orthogonal, and their sum is $H_n$. Moreover
\begin{equation}\label{unit}
 \frac{g_0+g_m}{\sqrt2}=F_{n,0,0}=1,\qquad
 \frac{g_0-g_m}{\sqrt2}=F_{n,0,1}=b_n .
\end{equation}
\end{lemma}

\begin{proof}
By~\eqref{basis}, $\cB_n$ is the union of the $2m$ sets
$F_{n,j,\delta}\,\cB_{n-1}$. Each of them has at most $d$ elements,
and $\cB_n$ has $2md$ elements by Lemma~\ref{basislemma}. Hence these
sets are pairwise disjoint, and multiplication by $F_{n,j,\delta}$
maps the orthonormal basis $\cB_{n-1}$ of $H_{n-1}$ bijectively onto a
subset of the orthonormal basis $\cB_n$ of $H_n$. This proves the
assertions for the factors $F_{n,j,\delta}$. For $0\le j<m$ and
$F\in\cB_{n-1}$, the polynomials $g_jF$ and $g_{m+j}F$ are obtained
from the orthonormal pair $F_{n,j,0}F$, $F_{n,j,1}F$ by a unitary
matrix of order two. Hence the same assertions hold for the
polynomials $g_j$. Finally \eqref{unit} is the case $j=0$
of~\eqref{gj}.
\end{proof}

Thus $H_n$ is the orthogonal sum of the $D$ subspaces $g_jH_{n-1}$,
each of which is an isometric copy of $H_{n-1}$. The subspace
$H_{n-1}$ itself is not one of these copies. By~\eqref{unit}, a
polynomial $u\in H_{n-1}$ is equal to $(g_0u+g_mu)/\sqrt2$, so that,
if $u\ne0$, it has two non-zero components, in the copies with the
indices $0$ and $m$. These two copies play a distinguished part throughout the paper.

We now pass to coordinates. We identify $\C^q$ with the orthogonal
sum of $D$ copies of $\C^d$. For $v\in\C^q$ we write
$v_0,\dots,v_{D-1}\in\C^d$ for its \emph{blocks}, and for $u\in\C^d$
we write $[u]_j$ for the vector of $\C^q$ whose $j$th block is $u$ and
whose other blocks are zero. We write $Q_j$ for the orthogonal
projection $v\mapsto[v_j]_j$ onto the $j$th block. For $B\in\bM_d$
the matrix $I_D\otimes B$ acts as $B$ on each block. Let
$V_0:\C\to H_0$ send a scalar to the corresponding constant
polynomial, and define $V_n:\C^{d_n}\to H_n$ and
$J_n:\C^{d_{n-1}}\to\C^{d_n}$ by
\begin{equation}\label{VJ}
 V_nv=\sum_{j=0}^{D-1}g_j\,V_{n-1}v_j,\qquad
 J_nu=\frac{[u]_0+[u]_m}{\sqrt2}.
\end{equation}
Thus the $j$th block of $\C^q$ corresponds to the copy $g_jH_{n-1}$ of
$H_{n-1}$.

\begin{lemma}\label{VJlemma}
The map $V_n$ is unitary, $J_n$ is an isometry, and
\begin{equation}\label{VJrel}
 V_nJ_n=V_{n-1},\qquad (I_D\otimes B)J_n=J_nB\quad(B\in\bM_d).
\end{equation}
\end{lemma}

\begin{proof}
If $V_{n-1}$ is unitary, then Lemma~\ref{isometries} gives
$\norm{V_nv}_H^2=\sum_j\norm{V_{n-1}v_j}_H^2=\norm v_2^2$. Both
spaces have dimension $q$, so $V_n$ is unitary. Since $V_0$ is unitary,
the first assertion follows by induction. By~\eqref{unit},
$V_nJ_nu=2^{-1/2}(g_0+g_m)V_{n-1}u=V_{n-1}u$. The last identity is
clear.
\end{proof}

Thus $J_n$ is the matrix of the inclusion $H_{n-1}\subseteq H_n$ in
the orthonormal bases $(V_{n-1}e_i)$ and $(V_ne_i)$, and its image is
contained in the sum of the blocks $0$ and $m$. We regard $V_n$ as an
isometry of $\C^{d_n}$ into $H$. Then $P_n=V_nV_n^*$ is the orthogonal
projection of $H$ onto $H_n$. By~\eqref{unit} and the orthogonality of
the ranges in Lemma~\ref{isometries},
\begin{equation}\label{projg}
 P_{n-1}(g_ju)=\frac{\delta_{j,0}+\delta_{j,m}}{\sqrt2}\,u
 \qquad(u\in H_{n-1},\ 0\le j<D).
\end{equation}

Next we introduce the matrices which relate the orthonormal
coordinates to the monomial coefficients. For $r\ge1$ let
$N_r\in\bM_r$ be the matrix with $N_re_i=e_{i+1}$ for $i<r-1$ and
$N_re_{r-1}=0$. It is the matrix of multiplication by $z$ modulo
$z^r$, acting on the monomial coefficients of the polynomials of
degree less than $r$. Let $A_n\in\bM_{d_n}$ be the matrix which takes
the coordinates in the orthonormal basis $(V_ne_i)$ to the monomial
coefficients, so that $(V_nv)(z)=\sum_i(A_nv)_iz^i$. For a polynomial
$p=\sum_ip_iz^i$ we write $\cn p=(\sum_i|p_i|^2)^{1/2}$. Thus
$\cn p=\norm{A_nV_n^*p}_2$ for $p\in H_n$, and
\begin{equation}\label{twonorms}
 \norm{A_n^{-1}}^{-1}\norm p_H\le\cn p\le\norm{A_n}\,\norm p_H
 \qquad(p\in H_n).
\end{equation}
Also $A_n^{-1}e_k=V_n^*z^k$ for $0\le k<d_n$. In particular
$A_n^{-1}e_0=V_n^*1$ is a unit vector. Finally let
\begin{equation}\label{Tn}
 T_n=A_n^{-1}N_{d_n}A_n .
\end{equation}
The vector of the coefficients of $zV_nv$ in the degrees
$0,\dots,d_n-1$ is $N_{d_n}A_nv=A_nT_nv$. Thus $T_n$ is the matrix, in
the basis $(V_ne_i)$, of multiplication by $z$ followed by the
deletion of the term in $z^{d_n}$. Hence $T_n^{d_n}=0$ and, for every
polynomial $p$ and every $v\in\C^{d_n}$,
\begin{equation}\label{modz}
 V_n\,p(T_n)v\equiv p\cdot V_nv\pmod{z^{d_n}} .
\end{equation}
In particular $V_np(T_n)V_n^*f=pf$ if $f\in H_n$ and
$\deg p+\deg f<d_n$. Note that the deletion of the terms of high
degree is not the orthogonal projection $P_n$.

\subsection{The factorisation of the change of basis}\label{ss:fact}
The aim of this subsection is an exact formula which expresses $A_n$
in terms of $A_{n-1}$ (Proposition~\ref{factorisation}). The
estimates of Section~\ref{ss:est} are derived from it.

Fix $n\ge1$ and use~\eqref{abbrev}. Since $w=mz^d$, the polynomials
\begin{equation}\label{wbasis}
 w^jz^i\qquad(0\le j<D,\ 0\le i<d),
\end{equation}
ordered as $1,z,\dots,z^{d-1},w,wz,\dots$, form a basis of $H_n$.
Since $w^jz^i=m^jz^{jd+i}$, a polynomial of $H_n$ whose vector of
coefficients in this basis is $c\in\C^q$ has the vector of monomial
coefficients $Lc$, where
\[
 L=\diag(I_d,mI_d,\dots,m^{D-1}I_d).
\]
We also use the matrices
\[
 X=I_D\otimes N_d,\qquad E=e_0e_{d-1}^*\in\bM_d .
\]

\begin{lemma}\label{ZYlemma}
In the basis~\eqref{wbasis}, the matrices $Z$ and $Y$ of
multiplication by $z$ and by $w$, modulo $z^q$, are
\begin{equation}\label{ZY}
 Z=L^{-1}N_qL=X+\frac1m\,N_D\otimes E,\qquad Y=mZ^d=N_D\otimes I_d .
\end{equation}
In particular $\norm Z\le1$, $\norm{Z-X}=1/m$, $\norm Y=1$ and
$Y^{2m}=0$.
\end{lemma}

\begin{proof}
The first equality follows from the definition of $L$. For $i<d-1$ we
have $z\cdot w^jz^i=w^jz^{i+1}$, which is the action of $X$. For
$i=d-1$ the corresponding column of $X$ is zero, whereas
$z\cdot w^jz^{d-1}=w^{j+1}/m$, which is zero modulo $z^q$ if $j=D-1$,
because $w^D=m^Dz^q$. This is the action of $m^{-1}N_D\otimes E$.
Multiplication by $w$ sends $w^jz^i$ to $w^{j+1}z^i$, and the last $d$
elements of the basis to zero modulo $z^q$. This gives the formula for
$Y$. Finally $Z$ is a weighted shift with weights $1$ and $1/m$, and
$\norm{N_D\otimes E}=1$.
\end{proof}

The two signs in~\eqref{hpm} lead to the weighted backward shift
$R\in\bM_D$ given by
\begin{equation}\label{R}
\begin{gathered}
 Re_0=0,\qquad Re_j=r_je_{j-1}\quad(1\le j<D),\\
 r_j=\alpha_j,\qquad r_m=0,\qquad r_{m+j}=-\alpha_j\qquad(1\le j<m).
\end{gathered}
\end{equation}
Thus the weights of $R$ are $\alpha_1,\dots,\alpha_{m-1}$, followed
by $0$ and by $-\alpha_1,\dots,-\alpha_{m-1}$. Put
\begin{equation}\label{PtP}
 P=I_q+aR\otimes N_d,\qquad
 \tP=I_q+aZ(R\otimes I_d)=P+\frac am\,N_DR\otimes E,\qquad
 U=I_D\otimes A_{n-1}.
\end{equation}
The last expression for $\tP$ follows from~\eqref{ZY}. The matrix
$\tP$ occurs in the exact formula for $A_n$, and $P$ is convenient for
the estimate of the inverse, because $(R\otimes N_d)^d=0$. Finally,
for $n\ge1$ let
\begin{equation}\label{yn}
 y_n(z)=\frac{w_n(z)}{a_n}=\frac{m_n}{a_n}\,z^{d_{n-1}} .
\end{equation}
The matrix $y_n(T_n)$ is the multiple of a power of $T_n$ which was
mentioned in Section~\ref{ideas}.

\begin{proposition}\label{factorisation}
For every $n\ge1$ the matrix $\tP$ is invertible,
\begin{equation}\label{An}
 A_n=\sqrt2\,L\,(I_q-Y^m)\,\tP\,U ,
\end{equation}
and consequently
\begin{equation}\label{TnY}
 T_n=U^{-1}\tP^{-1}Z\,\tP\,U,\qquad
 y_n(T_n)=\frac ma\,T_n^{d}=\frac1a\,U^{-1}\tP^{-1}Y\,\tP\,U .
\end{equation}
\end{proposition}

\begin{proof}
Let $v\in\C^q$ and put $p_j=V_{n-1}v_j$ for $0\le j<D$. The $j$th
block of $Uv$ is $A_{n-1}v_j$, the vector of the monomial coefficients
of $p_j$. Thus $Uv$ is the vector of the coefficients of
$\sum_jw^jp_j$ in the basis~\eqref{wbasis}. The matrix $R\otimes I_d$
sends it to the coefficients of $\sum_{j\ge1}r_jw^{j-1}p_j$, and $Z$
is multiplication by $z$. By~\eqref{R} and~\eqref{hpm}, $\tP\,Uv$ is
therefore the vector of the coefficients of
\begin{equation}\label{PtUv}
 \sum_{j<D}w^jp_j+az\sum_{1\le j<D}r_jw^{j-1}p_j
 =\sum_{j<m}h_j^+\,p_j+w^m\sum_{j<m}h_j^-\,p_{m+j}.
\end{equation}
Each of the two sums on the right has degree less than $md$, so this
polynomial has degree less than $q$ and nothing is lost modulo $z^q$.
By~\eqref{ZY}, applying $I_q-Y^m$ corresponds to the multiplication
of~\eqref{PtUv} by $1-w^m$ modulo $z^q$. Since $w^{2m}=m^{2m}z^q$, the
result is
\[
 (1-w^m)\sum_{j<m}h_j^+\,p_j+w^m\sum_{j<m}h_j^-\,p_{m+j}
 =\frac{V_nv}{\sqrt2},
\]
by~\eqref{gj} and~\eqref{VJ}. Passing to the monomial coefficients by
means of $L$ we obtain~\eqref{An}.

Since $Y^{2m}=0$, we have $(I_q-Y^m)^{-1}=I_q+Y^m$. The matrices
$A_n$, $L$ and $U$ are invertible, so $\tP$ is invertible
by~\eqref{An}. Substituting~\eqref{An} into~\eqref{Tn} and using
$N_q=LZL^{-1}$, the factors $I_q-Y^m$ and $I_q+Y^m$ cancel, because
$Z$ commutes with $Y$. This is the first identity in~\eqref{TnY}. The
second one follows from $mZ^d=Y$.
\end{proof}

\subsection{Estimates}\label{ss:est}
All the estimates are expressed in terms of the numbers
\begin{equation}\label{Cr}
 C_r=(2r)^{r/64},
\end{equation}
where $r$ is a positive integer. We have $a_n=C_{d_{n-1}}^{64}$. Since
$d_{\ell+1}\ge2d_\ell$ we have $C_{d_{\ell+1}}\ge C_{d_\ell}^2$, and
therefore
\begin{equation}\label{geom}
 \sum_{\ell\ge n}C_{d_\ell}^{-k}\le2C_{d_n}^{-k}\qquad(n\ge1,\ k\ge1).
\end{equation}
Fix $n\ge1$, use~\eqref{abbrev}, and let
\begin{equation}\label{xSigma}
 x=I_D\otimes T_{n-1},\qquad \Sigma=Q_m-Q_0 .
\end{equation}
Thus $x$ acts as $T_{n-1}$ on every block, and $x\Sigma$ acts as
$-T_{n-1}$ on block $0$, as $T_{n-1}$ on block $m$ and as zero on the
other blocks. Recall that these are the two blocks which carry the
image of $J_n$. The main result of this subsection,
Proposition~\ref{estimates}(\ref{est:T}), says that $T_n$ is close to
$x$ and that $y_n(T_n)$ is close to $x\Sigma$. The opposite signs on
the two distinguished blocks will allow us to prescribe two different
actions on these two blocks.

For $\ell>n$ and $B\in\bM_{d_n}$ we write $I_{d_\ell/d_n}\otimes B$
for the matrix in $\bM_{d_\ell}$ which acts as $B$ on each of the
$d_\ell/d_n$ blocks of dimension $d_n$ which are obtained by iterating
the decomposition into blocks.

We begin with the properties of the matrices $P$ and $\tP$ which are
needed. The identity~\eqref{NRRN} in the proof of the next lemma is
the reason for the choice of the coefficients $1-j/m$
in~\eqref{factors}.

\begin{lemma}\label{Pinverse}
For every $n\ge1$,
\begin{equation}\label{PPt}
 P^{-1}=\sum_{i=0}^{d-1}(-a)^i\,R^i\otimes N_d^{\,i},\qquad
 \norm{P^{-1}}\le a^d,\qquad
 \norm{P^{-1}\tP-I_q}\le a^{1-3d}\le\frac14 ,
\end{equation}
and
\begin{equation}\label{commR}
 \Bigl\lVert\frac{Y\tP-\tP Y}{a}-\tP X\Sigma\Bigr\rVert\le\frac2m .
\end{equation}
\end{lemma}

\begin{proof}
Since $N_d^{\,d}=0$, the finite geometric series gives the formula
for $P^{-1}$. We have $\norm R\le1$, so
$\norm{P^{-1}}\le\sum_{i<d}a^i\le a^d$. By~\eqref{PtP},
$\norm{P^{-1}\tP-I_q}\le a^d\cdot a/m=a^{1-3d}$.

Let $r_0=r_D=0$. Then $(N_DR-RN_D)e_j=(r_j-r_{j+1})e_j$ for
$0\le j<D$. By~\eqref{R} the first $m$ of these differences are
$-1+1/m,1/m,\dots,1/m$, and the next $m$ differences are their
negatives. Hence
\begin{equation}\label{NRRN}
 (N_DR-RN_D)\otimes I_d=\Sigma+\frac1m\,\diag(I_{md},-I_{md}).
\end{equation}
Since $Y=N_D\otimes I_d$ commutes with $Z$,
\eqref{PtP} gives
\[
 \frac{Y\tP-\tP Y}{a}=Z\bigl((N_DR-RN_D)\otimes I_d\bigr).
\]
Moreover $(R\otimes I_d)X\Sigma=0$, because $X$ leaves each block
invariant and $Re_0=Re_m=0$. Hence $\tP X\Sigma=X\Sigma$.
By~\eqref{NRRN} the matrix in~\eqref{commR} is
$(Z-X)\Sigma+m^{-1}Z\,\diag(I_{md},-I_{md})$, and its norm is at most
$\norm{Z-X}+\norm Z/m\le2/m$.
\end{proof}

\begin{proposition}\label{estimates}
\leavevmode
\begin{enumerate}[label=\textup{(\alph*)},ref=\alph*]
\item\label{est:P} For $n\ge1$, $\norm{\tP}\le1+a$ and
$\norm{\tP^{-1}}\le2a^d$.
\item\label{est:A} For $n\ge1$,
$\max\{\norm{A_n},\norm{A_n^{-1}}\}\le6m_n^{2m_n}\le(2d_n)^{d_n}=a_{n+1}$,
and for $n\ge3$,
\begin{equation}\label{AC}
 \max\{\norm{A_n},\norm{A_n^{-1}}\}\le C_{d_n}.
\end{equation}
\item\label{est:T} Every $T_n$ is a contraction, and for $n\ge2$,
\begin{equation}\label{close}
 \norm{T_n-x}\le C_d^{-50},\qquad
 \norm{y_n(T_n)-x\Sigma}\le C_d^{-50}.
\end{equation}
\item\label{est:tail} For $\ell>n\ge1$,
\begin{equation}\label{tail}
 \norm{T_\ell-I_{d_\ell/d_n}\otimes T_n}\le2C_{d_n}^{-50}.
\end{equation}
\end{enumerate}
\end{proposition}

\begin{proof}
(\ref{est:P}) The first bound follows from~\eqref{PtP}, since
$\norm Z\le1$ and $\norm R\le1$. By~\eqref{PPt} and the Neumann
series, $\norm{(P^{-1}\tP)^{-1}}\le4/3$, and
$\tP^{-1}=(P^{-1}\tP)^{-1}P^{-1}$ has norm at most $2a^d$.

(\ref{est:A}) We have $A_0=(1)$. Let $n\ge1$ and suppose that
$\max\{\norm{A_{n-1}},\norm{A_{n-1}^{-1}}\}\le(2d)^d=a$, so that
\begin{equation}\label{Ubound}
 \norm U\le a,\qquad\norm{U^{-1}}\le a .
\end{equation}
The matrices $I_q\pm Y^m$ have norm at most $2$, and
$\norm L=m^{D-1}$, $\norm{L^{-1}}=1$. Applying~(\ref{est:P})
and~\eqref{Ubound} to~\eqref{An} and to its inverse we get
\[
 \norm{A_n}\le\sqrt2\,m^{D-1}\cdot2\,(1+a)\,a,\qquad
 \norm{A_n^{-1}}\le a\cdot2a^d\cdot2\cdot\frac1{\sqrt2}.
\]
Both are at most $6m^{D-1}a^{d+1}\le6m^D$, because $a^{d+1}\le m$.
Moreover $2q=4dm$ and $q\ge D$, so that $(2q)^q\ge(4m)^D\ge6m^D$. This
proves the first assertion by induction. If $d\ge128$, then
$q/64\ge2D$ and $6m^D\le(2q)^{2D}\le C_q$. Since $d_2>128$, this
gives~\eqref{AC} for $n\ge3$.

(\ref{est:T}) We have $x=U^{-1}XU$. Subtracting this from the first
identity in~\eqref{TnY} gives
\begin{equation}\label{Tminusx}
 T_n-x=U^{-1}\tP^{-1}\bigl(Z\tP-\tP X\bigr)U,\qquad
 Z\tP-\tP X=(Z-X)+aZ(Z-X)(R\otimes I_d),
\end{equation}
where we used that $X$ commutes with $R\otimes I_d$. By~\eqref{ZY},
$\norm{Z\tP-\tP X}\le(1+a)/m$. Hence, by~(\ref{est:P})
and~\eqref{Ubound},
\begin{equation}\label{Tminusxest}
 \norm{T_n-x}\le2a^{d+2}\,\frac{1+a}m\le4a^{3-3d}.
\end{equation}
The matrix $U$ commutes with $Y$ and with $\Sigma$. By the second
identity in~\eqref{TnY},
\begin{equation}\label{yminus}
 y_n(T_n)-x\Sigma=\frac Ya+U^{-1}\tP^{-1}
 \Bigl(\frac{Y\tP-\tP Y}{a}-\tP X\Sigma\Bigr)U .
\end{equation}
Since $\norm Y=1$, \eqref{commR}, (\ref{est:P}) and~\eqref{Ubound}
give
\begin{equation}\label{yminusest}
 \norm{y_n(T_n)-x\Sigma}\le\frac1a+\frac{4a^{d+2}}m=\frac1a+4a^{2-3d}.
\end{equation}
If $n\ge2$, then $d\ge32$, and the right-hand sides
of~\eqref{Tminusxest} and~\eqref{yminusest} are at most $2/a$, which
is at most $C_d^{-50}$ because $a=C_d^{64}$ and $C_d\ge C_{32}=8$.
This proves~\eqref{close}.

It remains to bound the norms. We have $T_0=0$. For $n=1$ we have
$d=1$, $a=2$, $m=16$, $U=I_q$ and $Z=N_D/16$, so that
$\norm{\tP-I_q}\le1/8$ by~\eqref{PtP}, and the first identity
in~\eqref{TnY} gives $\norm{T_1}\le(8/7)(1/16)(9/8)<1/8$.
By~\eqref{close}, $\norm{T_n}\le\norm{T_{n-1}}+C_{d_{n-1}}^{-50}$ for
$n\ge2$. Summing and using~\eqref{geom} we get
$\norm{T_n}\le1/8+2\cdot8^{-50}<1$ for all $n$.

(\ref{est:tail}) The matrix $T_\ell-I_{d_\ell/d_n}\otimes T_n$ is the
sum over $n<s\le\ell$ of the matrices
$I_{d_\ell/d_s}\otimes(T_s-I_{2m_s}\otimes T_{s-1})$, and the $s$th
of them has the same norm as $T_s-I_{2m_s}\otimes T_{s-1}$. Hence
by~\eqref{close} and~\eqref{geom},
\[
 \norm{T_\ell-I_{d_\ell/d_n}\otimes T_n}
 \le\sum_{s=n}^{\ell-1}C_{d_s}^{-50}\le2C_{d_n}^{-50}. \qedhere
\]
\end{proof}

The two estimates in~\eqref{close} are the mechanism of the
construction which was described in Section~\ref{ideas}. The matrix
$T_n$ is close to a direct sum of copies of $T_{n-1}$, and the scalar
multiple $y_n(T_n)$ of the power $T_n^{\,d}$ acts approximately as
$-T_{n-1}$ and as $T_{n-1}$ on the two blocks which carry the image of
$J_n$, and as zero elsewhere.

The following elementary bounds for the coefficients of a polynomial
in a nilpotent matrix will be used several times.

\begin{lemma}\label{coefficients}
Let $r\ge1$, let $A\in\bM_r$ be invertible with
$\max\{\norm A,\norm{A^{-1}}\}\le C$, and let $S=A^{-1}N_rA$.
\begin{enumerate}[label=\textup{(\alph*)},ref=\alph*]
\item\label{co:norm} If $p$ is a polynomial of degree less than $r$
such that $\norm{p(S)}\le1$, then $\cn p\le C^2$.
\item\label{co:diff} Let $p=\sum_{i<r}p_iz^i$ be a polynomial with
$\cn p\le C^2$. Then
\begin{equation}\label{coeffsums}
 \sum_{i<r}|p_i|\le\sqrt r\,C^2,\qquad
 \sum_{i<r}i\,|p_i|\le r^{3/2}C^2 ,
\end{equation}
and for all contractions $B$ and $B'$ on the same Hilbert space,
\begin{equation}\label{polydiff}
 \norm{p(B)}\le\sqrt r\,C^2,\qquad
 \norm{p(B)-p(B')}\le r^{3/2}C^2\,\norm{B-B'} .
\end{equation}
\end{enumerate}
\end{lemma}

\begin{proof}
(\ref{co:norm}) Since $N_r^{\,i}e_0=e_i$ for $i<r$, the vector of the
coefficients of $p$ is $p(N_r)e_0=A\,p(S)A^{-1}e_0$, and its norm is
at most $C^2$.

(\ref{co:diff}) The bounds~\eqref{coeffsums} follow from the
Cauchy--Schwarz inequality. For contractions $B$ and $B'$ we have
\begin{equation}\label{telescope}
 \norm{B^k-B'^{\,k}}\le k\norm{B-B'}\qquad(k\ge1),
\end{equation}
because $B^k-B'^{\,k}=\sum_{i<k}B^{k-1-i}(B-B')B'^{\,i}$.
Applying this to each monomial of $p$ we obtain~\eqref{polydiff}.
\end{proof}

\subsection{The limit of the finite matrices}\label{ss:limit}
The space $H$ is the closure of the increasing union of the spaces
$H_n=V_n\C^{d_n}$, and $V_{n-1}=V_nJ_n$. In particular $P_n\to I$
strongly. We use the following way of letting a matrix on one of
these spaces act on the whole of $H$.

\begin{lemma}\label{iota}
Let $n\ge0$. For every
$B\in\bM_{d_n}$ there is a unique operator $\io_n(B)$ on $H$ such that
\begin{equation}\label{iotadef}
 \io_n(B)V_\ell=V_\ell\,(I_{d_\ell/d_n}\otimes B)\qquad(\ell\ge n).
\end{equation}
The map $\io_n:\bM_{d_n}\to B(H)$ is an isometric unital
$*$-homomorphism, every $H_\ell$ with $\ell\ge n$ reduces $\io_n(B)$,
and $\io_{n-1}(B)=\io_n(I_{2m_n}\otimes B)$ for $n\ge1$ and
$B\in\bM_{d_{n-1}}$.
\end{lemma}

\begin{proof}
On $H_\ell$ we define $\io_n(B)$ by~\eqref{iotadef}. These definitions
are consistent, since for $u\in\C^{d_\ell}$
\[
 V_{\ell+1}(I\otimes B)J_{\ell+1}u
 =V_{\ell+1}J_{\ell+1}(I\otimes B)u=V_\ell(I\otimes B)u .
\]
On $H_\ell$ the operator so defined is unitarily equivalent to
$I\otimes B$, so it has norm $\norm B$, and it extends by continuity to
$H$. The map is clearly a unital homomorphism. The operators
$\io_n(B)$ and $\io_n(B^*)$ leave every $H_\ell$ with $\ell\ge n$
invariant, and $\ip{\io_n(B)f}{g}=\ip{f}{\io_n(B^*)g}$ for
$f,g\in H_\ell$. Hence $\io_n(B)^*=\io_n(B^*)$, and $H_\ell$ reduces
$\io_n(B)$. The last assertion follows from~\eqref{iotadef}, since
$I_{d_\ell/d_n}\otimes(I_{2m_n}\otimes B)=I_{d_\ell/d_{n-1}}\otimes B$.
\end{proof}

In particular $\io_n(B)$ is unitarily equivalent to a direct sum of
countably many copies of $B$. Indeed, on $H_n$ it acts as one copy.
In passing from $H_\ell$ to $H_{\ell+1}$, for $\ell\ge n$, the
inclusion $J_{\ell+1}$ identifies the old space with
$\C(e_0+e_{m_{\ell+1}})\otimes\C^{d_\ell}$. The orthogonal complement
of this subspace is a sum of $2m_{\ell+1}-1$ copies of $\C^{d_\ell}$
on each of which the action is $I_{d_\ell/d_n}\otimes B$.

\begin{proposition}\label{normlimit}
Multiplication by $z$ on $\cP$ has a unique extension to a bounded
operator $T$ on $H$. The operator $T$ is a quasinilpotent contraction,
and it is the norm limit of the operators $\hT_n=\io_n(T_n)$.
More precisely,
\begin{equation}\label{global}
 \norm{T-\hT_n}\le2C_{d_n}^{-50}\qquad(n\ge1).
\end{equation}
\end{proposition}

\begin{proof}
By Lemma~\ref{iota} and~\eqref{tail}, for $\ell>n\ge1$,
\[
 \norm{\hT_\ell-\hT_n}=\norm{T_\ell-I_{d_\ell/d_n}\otimes T_n}
 \le2C_{d_n}^{-50}=:\delta_n .
\]
Thus the operators $\hT_n$ converge in norm to a contraction $S$
with $\norm{S-\hT_n}\le\delta_n$. Since $\hT_n^{d_n}=0$,
\eqref{telescope} gives $\norm{S^{d_n}}\le d_n\delta_n$, and
\[
 (d_n\delta_n)^{1/d_n}=(2d_n)^{1/d_n}\,(2d_n)^{-50/64}\longrightarrow0 .
\]
The spectral radius formula shows that $S$ is quasinilpotent.
If $f$ is a polynomial and $d_\ell>\deg f+1$, then
$\hT_\ell f=V_\ell T_\ell V_\ell^*f=zf$ by~\eqref{iotadef}
and~\eqref{modz}. Hence $Sf=zf$ for every polynomial $f$. The
extension is unique because $\cP$ is dense in $H$.
\end{proof}

For $f\in H$ we have $Tf=\lim_izp_i$ whenever $p_i$ are polynomials
which converge to $f$ in $H$. No pointwise interpretation of this
limit is required.

\subsection{The first level and the condition numbers}\label{ss:first}
For $n=1$ we have $d=1$, $a=2$, $m=16$, $q=32$ and $w(z)=16z$. In this
case everything is explicit. The first level is the starting point of
the construction of Section~\ref{square}, and it is the source of the
numerical values in Theorems~\ref{thm:main} and~\ref{thm:A}.

\begin{lemma}\label{levelone}
Let $\tau_0=\tau_{16}=1$ and, for $1\le j<16$,
\[
 \tau_j=1+\frac{16-j}{128},\qquad \tau_{16+j}=1-\frac{16-j}{128}.
\]
Then the orthonormal basis $(g_j)_{0\le j<32}$ of $H_1$ is given by
\begin{equation}\label{g1}
 g_j=\sqrt2\,\tau_j\,(1-w^{16})\,w^j,\qquad
 g_{16+j}=\sqrt2\,\tau_{16+j}\,w^{16+j}\qquad(0\le j<16),
\end{equation}
and $T_1$ is the weighted shift
\begin{equation}\label{T1}
 T_1e_j=\frac{\tau_j}{16\tau_{j+1}}\,e_{j+1}\quad(0\le j<31),\qquad
 T_1e_{31}=0 .
\end{equation}
Consequently
\begin{equation}\label{normT1}
 \norm{T_1}=\ip{T_1e_{16}}{e_{17}}=\frac8{113},\qquad
 \Bigl|\norm T-\frac8{113}\Bigr|\le2^{-149},\qquad
 \norm{A_1}\,\norm{A_1^{-1}}\le8\cdot16^{31}=2^{127}.
\end{equation}
\end{lemma}

\begin{proof}
For $d=1$ and $1\le j<16$ we have
$h_j^\pm=w^{j-1}(16\pm2\alpha_j)z=(1\pm\alpha_j/8)w^j$ and
$\alpha_j/8=(16-j)/128$, which gives~\eqref{g1}. Since $zw^j=w^{j+1}/16$
and $w^{32}\equiv0$ modulo $z^{32}$, multiplication by $z$ modulo
$z^{32}$ sends $g_j$ to $(\tau_j/(16\tau_{j+1}))g_{j+1}$ for $j<31$ and
$g_{31}$ to zero. This is~\eqref{T1}. The quotients $\tau_j/\tau_{j+1}$ are
$128/143$ for $j=0$, at most $130/129$ for $1\le j\le14$, equal to
$129/128$ for $j=15$ and to $128/113$ for $j=16$, and less than one
for $17\le j\le30$. The largest one is $128/113$, so
$\norm{T_1}=8/113$. The estimate for $\norm T$ follows
from~\eqref{global}, since $\norm{\hT_1}=\norm{T_1}$ and
$2C_{32}^{-50}=2\cdot8^{-50}=2^{-149}$. Finally, \eqref{g1} says that
$A_1=\sqrt2\,L\,(I-N_{32}^{16})\,\Delta$ with $L=\diag(16^j)$ and
$\Delta=\diag(\tau_j)$. Here $\norm L=16^{31}$, $\norm{L^{-1}}=1$,
$(I-N_{32}^{16})^{-1}=I+N_{32}^{16}$, both of norm at most $2$,
$\norm\Delta=143/128$ and $\norm{\Delta^{-1}}=128/113$. The product of
these bounds is less than $8\cdot16^{31}$.
\end{proof}

For $n\ge0$ let
\begin{equation}\label{kappa}
 \kappa_n=\norm{A_n}\,\norm{A_n^{-1}}
\end{equation}
be the condition number of the change of basis. By~\eqref{twonorms} it
controls the operations on $H_n$ which are isometric for the
coefficient norm. For instance, if $f\in H_n$ and $f(0)=0$, then
\begin{equation}\label{divide}
 \norm{f/z}_H\le\norm{A_n^{-1}}\,\cn{f/z}=\norm{A_n^{-1}}\,\cn f
 \le\kappa_n\norm f_H .
\end{equation}

\begin{lemma}\label{condition}
For every $n\ge2$ we have $\kappa_{n-1}\le a_n^{2/3}$. More precisely,
$\kappa_1\le a_2^{2/3}$, $\kappa_2\le a_3^{1/8}$ and
$\kappa_{n-1}\le a_n^{1/32}$ for $n\ge4$.
\end{lemma}

\begin{proof}
We have $a_2=64^{32}=2^{192}$, so $\kappa_1\le2^{127}<a_2^{2/3}$
by~\eqref{normT1}. Next, Proposition~\ref{estimates}(\ref{est:A}) gives
$\kappa_2\le36\,m_2^{4m_2}$. Since $d_2=64m_2$ and $m_2<d_2$, this is
at most $(2d_2)^{8m_2}=(2d_2)^{d_2/8}=a_3^{1/8}$. For $n\ge4$,
\eqref{AC} gives $\kappa_{n-1}\le C_{d_{n-1}}^2=a_n^{1/32}$.
\end{proof}

\subsection{The spaces \texorpdfstring{$H^{[r]}$}{H[r]} and the second operator}\label{ss:second}
Let $r\ge1$ be an integer. Recall from
Section~\ref{ss:powersintro} the operator $R_r(S)$ of~\eqref{Rr},
which acts on the orthogonal sum $K^{(r)}$ of $r$ copies of the space
$K$ of $S$, and recall that $H^{[r]}$ is the completion of $\cP$ for
the inner product for which the basis $\cB^{[r]}$ of~\eqref{rbasis} is
orthonormal. For $r=2$ these are the operator matrix $A_S$
of~\eqref{AT}, which acts by $A_S(u,v)=(v,Su)$, and the space
$H^{[2]}$ of Theorem~\ref{thm:main}. The operator $R_r(S)$ shifts the
coordinates cyclically and applies $S$ to the coordinate which passes
from the first place to the last one. Hence, for $0\le\sigma\le r$,
\begin{equation}\label{Rrpowers}
 R_r(S)^{\sigma}(u_0,\dots,u_{r-1})
 =(u_\sigma,\dots,u_{r-1},Su_0,\dots,Su_{\sigma-1}),
 \qquad\text{so that}\qquad R_r(S)^r=S^{(r)} .
\end{equation}
In particular $R_r(S)$ is a contraction if $S$ is a contraction, it is
injective if $S$ is injective, and it is quasinilpotent if $S$ is
quasinilpotent.

Every polynomial has a unique representation
$\sum_{i<r}z^ip_i(z^r)$ with $p_0,\dots,p_{r-1}\in\cP$. Let
$\mathcal U_r$ be the linear map from $\cP$ onto the space of the
$r$-tuples of polynomials which is given by
\begin{equation}\label{interlace2}
 \mathcal U_r\Bigl(\sum_{i<r}z^ip_i(z^r)\Bigr)
 =(p_{r-1},p_{r-2},\dots,p_0) .
\end{equation}
For $r=2$ this is the map
$p_0(z^2)+zp_1(z^2)\mapsto(p_1,p_0)$.

\begin{proposition}\label{secondop}
Let $r\ge1$. The map $\mathcal U_r$ extends to a unitary operator from
$H^{[r]}$ onto $H^{(r)}$. Multiplication by $z$ on $\cP$ extends to
the bounded operator $\mathcal U_r^{-1}R_r(T)\,\mathcal U_r$ on
$H^{[r]}$, which is a quasinilpotent contraction, of norm one if
$r\ge2$. Its $r$th power is reduced by the closures of the $r$
subspaces $\{z^ip(z^r):p\in\cP\}$, $0\le i<r$, which $\mathcal U_r$
maps onto the $r$ coordinate subspaces of $H^{(r)}$, and its
restriction to each of them is unitarily equivalent to $T$. For $r=2$
these are the closure of the even polynomials, which $\mathcal U_2$
maps onto $\{0\}\oplus H$, and the closure of the odd polynomials,
which it maps onto $H\oplus\{0\}$.
\end{proposition}

\begin{proof}
The map $\mathcal U_r$ takes the basis $\cB^{[r]}$ onto the
orthonormal basis of $H^{(r)}$ which consists of the $r$-tuples with
one coordinate in $\cB$ and all the other coordinates equal to zero.
Hence it extends to a unitary operator from $H^{[r]}$ onto $H^{(r)}$.
Multiplying the polynomial in~\eqref{interlace2} by $z$ gives
\[
 (zp_{r-1})(z^r)+\sum_{i=1}^{r-1}z^i\,p_{i-1}(z^r),
\]
whose image under $\mathcal U_r$ is
$(p_{r-2},\dots,p_0,Tp_{r-1})=R_r(T)(p_{r-1},\dots,p_0)$.
Consequently multiplication by $z$ extends to
$\mathcal U_r^{-1}R_r(T)\,\mathcal U_r$. By~\eqref{Rr}, $R_r(T)$ is a
contraction, and it is isometric on the vectors with $u_0=0$ if
$r\ge2$. It is quasinilpotent by~\eqref{Rrpowers}. The image of
$\{z^ip(z^r):p\in\cP\}$ under $\mathcal U_r$ consists of the
$r$-tuples of polynomials which vanish outside the coordinate
$r-1-i$. Its closure is a coordinate subspace of $H^{(r)}$. These
subspaces reduce $R_r(T)^r=T^{(r)}$, which acts as $T$ on each of
them.
\end{proof}

The transitivity of the operators $R_r(T)$ is proved in the next
section.

\begin{remark}\label{gradings}
Let $r\ge2$, and let $M_z$ denote multiplication by $z$ on $H^{[r]}$.

(a) Let $\zeta=e^{2\pi i/r}$. The map $p(z)\mapsto p(\zeta z)$
multiplies the polynomial $z^iF(z^r)$ by $\zeta^i$, so that it extends
to a unitary operator $U_\zeta$ on $H^{[r]}$, of order $r$. We have
$U_\zeta M_zU_\zeta^{-1}=\zeta M_z$, and the eigenspaces of $U_\zeta$
are the $r$ reducing subspaces of $M_z^{\,r}$ of
Proposition~\ref{secondop}. Thus $M_z$ has a cyclic symmetry of order
$r$ of the kind considered in~\cite{Sendall}.

(b) The operator $M_z$ has norm one, but this is not essential. For
$0<\varrho<1$ let $H^{[r]}_\varrho$ be the completion of $\cP$ for
which the basis $\{\varrho^{-i}z^iF(z^r):0\le i<r,\ F\in\cB\}$ is
orthonormal. The proof of Proposition~\ref{secondop} shows that
multiplication by $z$ on $H^{[r]}_\varrho$ is unitarily equivalent to
the operator
\[
 (u_0,\dots,u_{r-1})\mapsto
 (\varrho u_1,\dots,\varrho u_{r-1},\varrho^{1-r}\,Tu_0)
\]
on $H^{(r)}$. This operator is $\Delta^{-1}R_r(T)\Delta$ with
$\Delta=\diag(I,\varrho I,\dots,\varrho^{r-1}I)$. So it is similar to
$R_r(T)$, its $r$th power is again $T^{(r)}$, and its norm is
$\max\{\varrho,\varrho^{1-r}\norm T\}$. For $r=2$ and $\varrho=1/3$
the basis is $\{F(z^2),\,3zF(z^2):F\in\cB\}$, and multiplication by
$z$ has norm $1/3$, because $3\norm T<1/3$ by~\eqref{normT1}.
\end{remark}

\subsection{Summary of the notation}\label{ss:summary}
For the convenience of the reader we list the notation of this
section which is used in the rest of the paper.
\begin{itemize}
\item The integers $d_n$, $a_n$ and $m_n$ are defined
by~\eqref{recursion}, and $C_r=(2r)^{r/64}$. For a fixed level
$n\ge1$, the abbreviations $d$, $a$, $m$, $D$, $q$, $w$ and
$\alpha_j$ are those of~\eqref{abbrev}.
\item $H_n$ is the space of the polynomials of degree less than
$d_n$, and $P_n$ is the orthogonal projection of $H$ onto $H_n$.
\item $g_0,\dots,g_{D-1}$ are the polynomials of~\eqref{gj}. The space
$H_n$ is the orthogonal sum of the isometric copies $g_jH_{n-1}$ of
$H_{n-1}$, and $u=(g_0u+g_mu)/\sqrt2$ for every $u\in H_{n-1}$.
\item $V_n:\C^{d_n}\to H_n$ is the unitary coordinate map
of~\eqref{VJ}, and $J_n$ is the matrix of the inclusion
$H_{n-1}\subseteq H_n$. The blocks of $v\in\C^{d_n}$ are
$v_0,\dots,v_{D-1}\in\C^{d_{n-1}}$, the vector $[u]_j$ has the $j$th
block $u$ and all its other blocks are zero, and $Q_j$ is the
projection onto the $j$th block.
\item $A_n$ takes the orthonormal coordinates to the monomial
coefficients, $\kappa_n=\norm{A_n}\,\norm{A_n^{-1}}$, and $\cn p$ is
the Euclidean norm of the coefficients of a polynomial $p$.
\item $T_n=A_n^{-1}N_{d_n}A_n$ is the matrix of multiplication by $z$
modulo $z^{d_n}$ in orthonormal coordinates. The operator
$\hT_n=\io_n(T_n)$ on $H$ is unitarily equivalent to a direct sum of
copies of $T_n$, and $T$ is the norm limit of the operators $\hT_n$.
\item $y_n(z)=(m_n/a_n)\,z^{d_{n-1}}$, $x=I_D\otimes T_{n-1}$ and
$\Sigma=Q_m-Q_0$. By~\eqref{close}, the matrix $T_n$ is close to $x$
and $y_n(T_n)$ is close to $x\Sigma$.
\item For $r\ge1$, the operator $R_r(S)$ is defined by~\eqref{Rr},
and multiplication by $z$ on $H^{[r]}$ is unitarily equivalent to
$R_r(T)$ (Proposition~\ref{secondop}).
\end{itemize}

\section{The absence of invariant subspaces}\label{transitive}

In this section we prove that, for every integer $r\ge1$, the operator
$R_r(T)$ of~\eqref{Rr} has no non-trivial closed invariant subspace.
For $r=1$ this is the operator $T$ on $H$, and for $r=2$ it is the
operator $A_T$ on $H\oplus H$. The proof is the same for all $r$. A
reader who is interested only in the two examples of
Theorem~\ref{thm:main} may suppose that $r\le2$. Throughout this
section $r\ge1$ is fixed, and we write $\mathcal R=R_r(T)$ and
$\mathcal R_n=R_r(T_n)$. These operators are contractions, and
$\mathcal R^r=T^{(r)}$ and $\mathcal R_n^{\,r}=T_n^{(r)}$
by~\eqref{Rrpowers}.

The operator $\mathcal R$ is transitive if and only if, for all unit
vectors $f,g\in H^{(r)}$, there is a polynomial $p$ such that
$\ip{p(\mathcal R)f}{g}\ne0$. Indeed, this says that no non-zero
vector is orthogonal to the orbit of a non-zero vector. The proof that
such a polynomial exists follows the argument
of~\cite[Lemma~3.2 and Sections~4--5]{Claude}. See
also~\cite{Badea1,Tao}. It has three ingredients.
\begin{enumerate}[label=\textup{(\arabic*)}]
\item A vector which is close to $H_{n-1}$ has almost the same
normalised component in most of the distinguished blocks at a higher
level (Lemma~\ref{blocks}).
\item A matrix coefficient of a suitable power of $\mathcal R_n$ has
a lower bound which depends only on $n$ (Lemma~\ref{lowerr}).
\item Two prescribed actions of norm at most one on the two
distinguished blocks can be approximated by one polynomial in $T_n$
(Proposition~\ref{gluing}), and this can be iterated over several
levels (Lemma~\ref{iteration}).
\end{enumerate}
They are combined in Section~\ref{ss:trans}. In~\cite{Claude} the
lower bound in~(2) is obtained by compactness, and the dimensions of
the construction depend on it, as is pointed out
in~\cite[Section~9c]{Badea1}. Here the lower bound is explicit, and
this is what allows us to prescribe the dimensions by the
recursion~\eqref{recursion}.

\subsection{The distinguished blocks}\label{ss:blocks}

Let $N\ge s\ge0$. Applying the decomposition of $\C^{d_n}$ into blocks
successively for $n=N,N-1,\dots,s+1$, we write $\C^{d_N}$ as the
orthogonal sum of $d_N/d_s$ copies of $\C^{d_s}$. They are indexed by
the tuples $\omega=(j_{s+1},\dots,j_N)$ with $0\le j_t<2m_t$, and we
write $v_\omega\in\C^{d_s}$ for the corresponding block of
$v\in\C^{d_N}$. The \emph{distinguished blocks} are those whose
indices belong to
\[
 \Omega_{s,N}=\{(j_{s+1},\dots,j_N):\ j_t\in\{0,m_t\}\text{ for }s<t\le N\}.
\]
There are $2^{N-s}$ of them. We give $\Omega_{s,N}$ the uniform
probability measure $\nu$, so that $\nu(\omega)=2^{-(N-s)}$.
By~\eqref{VJ} we have
\begin{equation}\label{Jblocks}
 \bigl(J_N\cdots J_{s+1}u\bigr)_\omega=
 \begin{cases}\nu(\omega)^{1/2}\,u,&\omega\in\Omega_{s,N},\\
 0,&\text{otherwise},\end{cases}\qquad(u\in\C^{d_s}).
\end{equation}
Thus the inclusion of $H_s$ into $H_N$ spreads a vector evenly over
the distinguished blocks. For $N=s$ the set $\Omega_{s,s}$ consists of
the empty tuple, of measure one. Given matrices
$B_\omega\in \bM_{d_s}$, $\omega\in\Omega_{s,N}$, we write
$\bigoplus_\omega B_\omega$ for the matrix in $\bM_{d_N}$ which acts
as $B_\omega$ on the block $\omega$, for $\omega\in\Omega_{s,N}$, and
as zero on all the other blocks.

The following lemma says that a vector $f$ which is close to $H_\ell$
has almost the same normalised component in most of the distinguished
blocks.

\begin{lemma}\label{blocks}
Let $\ell\le s\le N$ and let
$f\in H$. Put
$u=J_s\cdots J_{\ell+1}V_\ell^*f\in\C^{d_s}$ and
$v_\omega=\nu(\omega)^{-1/2}(V_N^*f)_\omega$ for
$\omega\in\Omega_{s,N}$. Then
\[
 \sum_{\omega\in\Omega_{s,N}}\nu(\omega)\,\norm{v_\omega-u}_2^2
 \le\norm{f-P_\ell f}^2 .
\]
In particular, for every $\delta>0$ the set of the
$\omega\in\Omega_{s,N}$ with $\norm{v_\omega-u}_2>\delta$ has
$\nu$-measure at most $\norm{f-P_\ell f}^2/\delta^2$.
\end{lemma}

\begin{proof}
We have
$P_\ell f=V_\ell V_\ell^*f=V_su=V_NJ_N\cdots J_{s+1}u$.
Hence $V_N^*P_\ell f=J_N\cdots J_{s+1}u$, and
by~\eqref{Jblocks}
\[
 \nu(\omega)^{1/2}(v_\omega-u)=\bigl(V_N^*(f-P_\ell f)\bigr)_\omega
 \qquad(\omega\in\Omega_{s,N}).
\]
The sum of the squares of the norms of these blocks is at most
$\norm{V_N^*(f-P_\ell f)}_2^2\le\norm{f-P_\ell f}^2$. The last assertion is
Chebyshev's inequality.
\end{proof}

\subsection{A lower bound for a matrix coefficient}\label{ss:lower}

Fix $n\ge4$ and use~\eqref{abbrev}. For $v,h\in(\C^q)^{(r)}$ we look
for an exponent $k$ with $2r\le k<rq$ such that
$|\ip{\mathcal R_n^{\,k}v}{h}|$ has a positive lower bound depending
only on $q$. Such a bound cannot hold for all unit vectors $v$ and
$h$, because $\mathcal R_n$ has a non-zero kernel. We require that $v$
and $h$ have sufficiently large components in the blocks $0$ and $m$,
respectively. Recall that these are the two blocks which carry the
image of $J_n$. The result is Lemma~\ref{lowerr} below. Its proof
expresses the matrix coefficients $\ip{\mathcal R_n^{\,k}v}{h}$ as the
coefficients of a product of two polynomials, and it uses the
following inequality, which says that on a circle a product of two
polynomials cannot be much smaller than its factors.

We use the following special case of Mahler's inequality for products of polynomials~\cite[inequality~(7)]{Mahler}. 
Although sharper estimates are available, this one suffices for our purposes. We include a short proof for completeness.

\begin{lemma}[Mahler]\label{product}
Let $F$ and $G$ be polynomials of degree less than $q$, where $q\ge1$
is an integer, and let $\rho>0$. Then
\begin{equation}\label{producteq}
 \max_{|z|=\rho}|F(z)G(z)|\ge2^{-2q}\,\max_{|z|=\rho}|F(z)|\,
 \max_{|z|=\rho}|G(z)| .
\end{equation}
\end{lemma}

\begin{proof}
We may suppose that neither polynomial is identically zero. Suppose
first that neither has a zero on the circle $|z|=\rho$. For every
$\lambda\in\C$ with $|\lambda|\ne\rho$,
\begin{equation}\label{jensen}
 \frac1{2\pi}\int_0^{2\pi}\log\bigl|\rho e^{it}-\lambda\bigr|\,dt
 =\log\max\{\rho,|\lambda|\}.
\end{equation}
Indeed, if $|\lambda|>\rho$ we factor out $-\lambda$ and use the mean
value property of the harmonic function $\log|1-z/\lambda|$ on the
disc of radius $\rho$. If $|\lambda|<\rho$ we factor out $\rho e^{it}$
and apply the same argument to $\log|1-(\lambda/\rho)z|$ on the unit
disc. Since
$\max_{|z|=\rho}|z-\lambda|=\rho+|\lambda|\le2\max\{\rho,|\lambda|\}$,
factoring $F$ into linear factors and using~\eqref{jensen} we get
\[
 \max_{|z|=\rho}|F(z)|\le2^{\deg F}
 \exp\Bigl(\frac1{2\pi}\int_0^{2\pi}\log\bigl|F(\rho e^{it})\bigr|\,dt\Bigr).
\]
We multiply this by the corresponding inequality for $G$. The two
integrals combine to the mean of $\log|FG|$ over the circle, which is
at most $\log\max_{|z|=\rho}|FG|$. This proves~\eqref{producteq} for
these radii. The three maxima in~\eqref{producteq} are continuous
functions of $\rho$, so the inequality holds for every $\rho>0$.
\end{proof}

To apply Lemma~\ref{product} we need coefficients of the two
polynomials which are not too small. They are provided by the next
lemma. Here we write $(u)_{[j]}\in\C^d$ for block $j$ of a vector
$u\in\C^q$, and $(u)_c$ for its $c$th scalar entry. The
conditions~\eqref{vhr} say that $v$ has a large component in block
$0$ and that $h$ has a large component in block $m$.

\begin{lemma}\label{headsr}
Let $n\ge4$ and use~\eqref{abbrev}. Let $v=(v_i)_{i<r}$ and
$h=(h_i)_{i<r}$ be elements of $(\C^q)^{(r)}$ such that
\begin{equation}\label{vhr}
 \norm v\le2,\qquad\norm h\le2,\qquad
 \Bigl(\sum_{i<r}\norm{(v_i)_{[0]}}_2^2\Bigr)^{1/2}\ge\frac14,\qquad
 \Bigl(\sum_{i<r}\norm{(h_i)_{[m]}}_2^2\Bigr)^{1/2}\ge\frac14 .
\end{equation}
Let $x_i=A_nv_i$ and $y_i=(A_n^{-1})^*h_i$ for $i<r$. Then
\begin{equation}\label{headsrest}
 \Bigl(\sum_{i<r}\,\sum_{c<d^2}|(x_i)_c|^2\Bigr)^{1/2}\ge C_q^{-1},
 \qquad
 \Bigl(\sum_{i<r}\,\sum_{md\le c<q}|(y_i)_c|^2\Bigr)^{1/2}\ge C_q^{-1}.
\end{equation}
\end{lemma}

\begin{proof}
Recall that $Q_0$ is the projection onto the first $d$ scalar
coordinates. By~\eqref{PPt}, the vector $Q_0P^{-1}u$ depends only on
the first $d$ blocks of $u$. Indeed $R^i$ sends $e_j$ to a multiple of
$e_{j-i}$ for $j\ge i$ and to zero for $j<i$, and the sum
in~\eqref{PPt} stops at $i=d-1$. The first $m$ blocks of $Y^mu$
vanish, and $m\ge d$. Hence $Q_0P^{-1}Y^m=0$. Multiplying~\eqref{An}
on the left by $Q_0P^{-1}L^{-1}$ and applying both sides to $v_i$ we
get
\begin{equation}\label{heads1}
 \frac1{\sqrt2}\,Q_0P^{-1}L^{-1}x_i=Q_0P^{-1}\tP\,Uv_i
 =[A_{n-1}(v_i)_{[0]}]_0+E_0v_i ,
\end{equation}
where $E_0=Q_0(P^{-1}\tP-I_q)U$ satisfies
$\norm{E_0}\le a^{2-3d}$ by~\eqref{PPt} and~\eqref{Ubound}.
Taking norms in the orthogonal sum of $r$ copies, and
using~\eqref{vhr} and $\norm{A_{n-1}^{-1}}\le a$, we see that
the square root of the sum of the squares of the norms of the left-hand
sides is at least $1/(4a)-2a^{2-3d}\ge1/(8a)$. Since $L^{-1}$
is block diagonal, only the first $d$ blocks of each $x_i$ contribute
to these expressions. As $\norm{L^{-1}}=1$ and $\norm{P^{-1}}\le a^d$,
we obtain
\begin{equation}\label{heads3}
 \Bigl(\sum_{i<r}\sum_{c<d^2}|(x_i)_c|^2\Bigr)^{1/2}
 \ge\frac1{8a^{d+1}} .
\end{equation}

For the second estimate we use that $g_m=\sqrt2\,w^m$, by~\eqref{gj}.
Multiplying a polynomial of degree less than $d$ by
$\sqrt2\,m^mz^{md}$ places all its coefficients in the block $m$.
Hence, by~\eqref{VJ},
\begin{equation}\label{heads2}
 A_n[\xi]_m=\sqrt2\,m^m\,[A_{n-1}\xi]_m\qquad(\xi\in\C^d).
\end{equation}
Taking inner products with $y_i$ and using $A_n^*y_i=h_i$ we get
$(h_i)_{[m]}=\sqrt2\,m^mA_{n-1}^*(y_i)_{[m]}$. By~\eqref{vhr}
and~\eqref{Ubound},
\begin{equation}\label{heads4}
 \Bigl(\sum_{i<r}\sum_{md\le c<q}|(y_i)_c|^2\Bigr)^{1/2}
 \ge\Bigl(\sum_{i<r}\norm{(y_i)_{[m]}}_2^2\Bigr)^{1/2} \ge\frac1{4\sqrt2\,a\,m^m}.
\end{equation}
Since $n\ge4$, we have $d\ge128$, so that $q/64\ge2D$ and
$C_q\ge(2q)^{2D}$. This number exceeds the two denominators
in~\eqref{heads3} and~\eqref{heads4}, because $a^{d+1}\le m$ and
$D=2m$. This proves~\eqref{headsrest}.
\end{proof}

\begin{lemma}\label{lowerr}
Let $n\ge4$ be such that $2d_n\ge2^{192r}$, and let
$v,h\in(\C^{d_n})^{(r)}$ satisfy~\eqref{vhr}. Then there are integers $\sigma$ and $j$ with $0\le\sigma<r$ and
$2\le j<d_n$ such that
\begin{equation}\label{lowerreq}
 \bigl|\bigl\langle \mathcal R_n^{\,\sigma}\,(T_n^{\,j})^{(r)}v,\,
 h\bigr\rangle\bigr|\ge\mu_n,\qquad\text{where }\mu_n=C_{d_n}^{-20}.
\end{equation}
\end{lemma}

For $r=1$ we have $\sigma=0$, and the lemma says that
$|\ip{T_n^{\,j}v}{h}|\ge\mu_n$ for some $j$ with $2\le j<d_n$. The
condition $2d_n\ge2^{192r}$ holds for every $n\ge4$ if $r\le128$,
because $d_2=2^{24582}$.

\begin{proof}
Let $q=d_n$, $\ell=rq$ and $C=C_q$, and let $x_i$ and $y_i$ be as in
Lemma~\ref{headsr}.

\smallskip\noindent\emph{Step 1. Interlacing.} We interlace the
coefficients of the $r$ components. Write $\xi,\eta\in\C^\ell$ for the
vectors with entries
\[
 \xi_{r-1-i+rc}=(x_i)_c,\qquad \eta_{r-1-i+rc}=(y_i)_c
 \qquad(0\le i<r,\ 0\le c<q).
\]
The map $(x_i)_{i<r}\mapsto\xi$ is a permutation of the coordinates,
hence a unitary operator from $(\C^q)^{(r)}$ onto $\C^\ell$. Let
\[
 F(z)=\sum_{c<\ell}\xi_cz^c=\sum_{i<r}z^{r-1-i}X_i(z^r),\qquad
 \text{where }X_i(z)=\sum_{c<q}(x_i)_c z^c .
\]
This is the decomposition which is used in~\eqref{interlace2}.
Multiplication by $z$ takes $F$ to
\[
 zF(z)=\sum_{i=0}^{r-2}z^{r-1-i}X_{i+1}(z^r)+(zX_0)(z^r).
\]
Thus, modulo $z^\ell$, multiplication by $z$ corresponds to
$R_r(N_q)$ on the $r$-tuples $(x_0,\dots,x_{r-1})$ of coefficient
vectors, and it acts on $\xi$ as $N_\ell$. Since
$\mathcal R_n=(A_n^{(r)})^{-1}R_r(N_q)A_n^{(r)}$, the polynomial
$G(z)=\sum_{c<\ell}\overline{\eta_{\ell-1-c}}\,z^c$ satisfies
\begin{equation}\label{pairingr}
 \co{\ell-1-k}(FG)=\sum_{c<\ell-k}\xi_c\overline{\eta_{c+k}}
 =\ip{N_\ell^{\,k}\xi}{\eta}=\ip{\mathcal R_n^{\,k}v}{h}
 \qquad(0\le k<\ell).
\end{equation}
Thus it suffices to find a coefficient of $FG$, of index at most
$\ell-1-2r$, whose modulus is at least $C^{-20}$.

\smallskip\noindent\emph{Step 2. Two large coefficients.} The entries
$(x_i)_c$ with $c<d^2$ are coefficients of $F$ of index less than
$rd^2$, and the entries $(y_i)_c$ with $c\ge md=q/2$ are conjugates of
coefficients of $G$ of index less than $\ell/2$.
By~\eqref{headsrest}, $F$ has a coefficient of index less than $rd^2$
and of modulus at least $1/(\sqrt \ell\,C)$, and $G$ has a coefficient
of index less than $\ell/2$ with the same lower bound. As $m\ge5d$, we
have $rd^2\le\ell/10$, so the sum of these two indices is at most
$3\ell/5-2$.

\smallskip\noindent\emph{Step 3. A large coefficient of the product.}
Since $2q\ge2^{192r}$, we have
$C=(2q)^{q/64}\ge2^{3rq}=2^{3\ell}\ge2^{2\ell}\ell$. Let
$\rho=C^{-24/\ell}$, so that $\rho<1/2$. By Cauchy's estimates and
Lemma~\ref{product},
\[
 \max_{|z|=\rho}|F(z)G(z)|\ge\frac{2^{-2\ell}}{\ell\,C^2}\,\rho^{3\ell/5-2}
 \ge C^{-3}\rho^{3\ell/5}=C^{-3-72/5}.
\]
By~\eqref{AC} and~\eqref{vhr}, $\norm\xi_2$ and $\norm\eta_2$ are at
most $2C$, so that every coefficient of $FG$ has modulus at most
$4C^2$. The terms of $FG$ of degree at least $\ell-2r$ contribute at
most
\[
 \frac{4C^2\rho^{\ell-2r}}{1-\rho}\le8C^{2-24+48/q}\le\frac12\,C^{-3-72/5}
\]
to the maximum on the circle $|z|=\rho$. Hence the sum of the moduli
of the coefficients of $FG$ of index at most $\ell-2r-1$ is at least
$C^{-3-72/5}/2$, and one of them has modulus at least
$C^{-3-72/5}/(2\ell)\ge C^{-20}$.

\smallskip\noindent\emph{Step 4. Conclusion.} Let $\ell-1-k$ be the
index of this coefficient. Then $2r\le k<\ell$. Write $k=\sigma+rj$
with $0\le\sigma<r$. Then $2\le j<q$, and
$\mathcal R_n^{\,k}=\mathcal R_n^{\,\sigma}\,(T_n^{\,j})^{(r)}$
by~\eqref{Rrpowers}. So~\eqref{pairingr} gives~\eqref{lowerreq}.
\end{proof}

\subsection{Two actions by one polynomial}\label{ss:gluing}

For a square matrix $B$ let
\begin{equation}\label{calI}
 \cI(B)=\{p(B):\ p\in\cP,\ p(0)=p'(0)=0,\ \norm{p(B)}\le1\}
\end{equation}
be the set of the polynomials in $B$ without constant and linear terms
which have norm at most one. Since $T_n$ is a contraction and
$j\ge2$, the power $T_n^{\,j}$ in~\eqref{lowerreq} belongs to
$\cI(T_n)$. We now approximate the actions of two arbitrary elements
of $\cI(T_{n-1})$ on the blocks $0$ and $m$ by one element of
$\cI(T_n)$. The quadratic expressions used below occur
in~\cite[Lemma~3.2(c)]{Claude} and in~\cite[Equation~(4.3)]{CCFH}.
They explain why the constant and the linear terms are excluded
in~\eqref{calI}.

\begin{proposition}\label{gluing}
Let $n\ge4$ and use~\eqref{abbrev}. For all
$B_0,B_m\in\cI(T_{n-1})$ there is $B\in\cI(T_n)$ such that
\begin{equation}\label{gluingeq}
 \norm{B-Q_0(I_D\otimes B_0)-Q_m(I_D\otimes B_m)}\le C_d^{-40}.
\end{equation}
\end{proposition}

The matrix which is approximated sends $v$ to
$[B_0v_0]_0+[B_mv_m]_m$.

\begin{proof}
Let $x$ and $\Sigma$ be as in~\eqref{xSigma}, and let $y=y_n(T_n)$. We
have $\Sigma^2=Q_0+Q_m$, and $\Sigma$ commutes with $x$. Hence
\begin{equation}\label{xiexact}
 \frac{(x\Sigma)^2-x\,(x\Sigma)}2=x^2Q_0,\qquad
 \frac{(x\Sigma)^2+x\,(x\Sigma)}2=x^2Q_m .
\end{equation}
We replace $x$ and $x\Sigma$ in these expressions by $T_n$ and $y$.
This gives the two polynomials in $T_n$
\begin{equation}\label{Xidef}
 \Xi_0=\frac{y^2-T_ny}2,\qquad\Xi_m=\frac{y^2+T_ny}2 .
\end{equation}
The powers of $T_n$ which occur here have the exponents $2d$ and
$d+1$, which are at least two. By~\eqref{close},
$\norm y\le\norm{x\Sigma}+C_d^{-50}\le2$, and
\begin{align*}
 \norm{y^2-(x\Sigma)^2}&\le(\norm y+\norm{x\Sigma})\,\norm{y-x\Sigma}
 \le3C_d^{-50},\\
 \norm{T_ny-x\,(x\Sigma)}&\le\norm{T_n-x}\,\norm y
 +\norm x\,\norm{y-x\Sigma}\le3C_d^{-50}.
\end{align*}
Substituting these bounds in~\eqref{xiexact} and~\eqref{Xidef} we
obtain
\begin{equation}\label{Xiest}
 \norm{\Xi_i-x^2Q_i}\le3C_d^{-50}\qquad(i\in\{0,m\}).
\end{equation}

For $i\in\{0,m\}$ write $B_i=T_{n-1}^2\,p_i(T_{n-1})$, where $p_i$ is
a polynomial of degree at most $d-3$. This is possible
by~\eqref{calI}, since $T_{n-1}^{\,d}=0$. Since $n-1\ge3$,
Lemma~\ref{coefficients}(\ref{co:norm}) and~\eqref{AC}, applied to
the polynomial $z^2p_i(z)$ and to the matrix $T_{n-1}$, show that
$\cn{p_i}=\cn{z^2p_i}\le C_d^2$. Applying~\eqref{polydiff} to $p_i$
and to the contractions $T_n$ and $x$, and using~\eqref{close}, we
get
\begin{equation}\label{piest}
 \norm{p_i(T_n)}\le d\,C_d^2,\qquad
 \norm{p_i(T_n)-p_i(x)}\le d^2\,C_d^{-48}.
\end{equation}
Since $x^2p_i(x)=I_D\otimes B_i$, it follows from~\eqref{Xiest}
and~\eqref{piest} that
\[
 \norm{\Xi_i\,p_i(T_n)-Q_i(I_D\otimes B_i)}
 \le\norm{\Xi_i-x^2Q_i}\,\norm{p_i(T_n)}
 +\norm{x^2Q_i}\,\norm{p_i(T_n)-p_i(x)}\le(3d+d^2)\,C_d^{-48}.
\]
Let $\Gamma=\Xi_0\,p_0(T_n)+\Xi_m\,p_m(T_n)$. Adding the two estimates we
get
\begin{equation}\label{gluerr}
 \norm{\Gamma-Q_0(I_D\otimes B_0)-Q_m(I_D\otimes B_m)}\le8d^2\,C_d^{-48}.
\end{equation}
The block diagonal matrix which is approximated has norm
$\max\{\norm{B_0},\norm{B_m}\}\le1$. Hence
$\norm\Gamma\le1+8d^2C_d^{-48}$. Let $B=\Gamma/\max\{1,\norm\Gamma\}$. Then
$B\in\cI(T_n)$, by~\eqref{calI} and~\eqref{Xidef}, and
$\norm{B-\Gamma}\le8d^2C_d^{-48}$. Together with~\eqref{gluerr} this
gives~\eqref{gluingeq}, because $16d^2\le C_d^8$.
\end{proof}

\subsection{Iteration of the approximation}\label{ss:iteration}
We apply Proposition~\ref{gluing} successively, starting at a fixed
level $n$. The error in the following lemma is independent of $N$.

\begin{lemma}\label{iteration}
Let $N\ge n\ge4$, let $\mu_n=C_{d_n}^{-20}$, and let
$B_\omega\in\cI(T_n)$ for $\omega\in\Omega_{n,N}$. Put
$B=\bigoplus_\omega B_\omega$. There is a polynomial $\varphi$ of
degree less than $d_N$ such that $\varphi(T_N)\in\cI(T_N)$ and
\begin{equation}\label{approxN}
 \norm{\varphi(T_N)-B}\le\sum_{t=n}^{N-1}C_{d_t}^{-40}\le2\mu_n^2,
 \qquad \norm{\varphi(T)-\io_N(B)}\le3\mu_n^2 .
\end{equation}
\end{lemma}

\begin{proof}
We prove the first estimate by induction on $N-n$. Every element of
$\cI(T_N)$ is of the form $\varphi(T_N)$ with $\deg\varphi<d_N$, since
$T_N^{d_N}=0$. This settles the case $N=n$. Let $N>n$, and group the
indices in $\Omega_{n,N}$ according to their last coordinate
$j_N\in\{0,m_N\}$. In the decomposition of $\C^{d_N}$ into blocks of
dimension $d_{N-1}$, the matrix $\bigoplus_\omega B_\omega$ can be
non-zero only on two diagonal blocks, in the positions $0$ and $m_N$,
and each of them is a matrix of the same kind for $\Omega_{n,N-1}$. By
the induction hypothesis there are $B_0,B_m\in\cI(T_{N-1})$ which
approximate these two blocks within $\sum_{t=n}^{N-2}C_{d_t}^{-40}$.
Since the norm of a block diagonal matrix is the maximum of the norms
of its blocks, replacing the two blocks by $B_0$ and $B_m$ changes
$\bigoplus_\omega B_\omega$ by at most the same amount. Now apply
Proposition~\ref{gluing} at the level $N$. This adds at most
$C_{d_{N-1}}^{-40}$ to the error and proves the first estimate,
by~\eqref{geom}.

For the second estimate, let $q=d_N$. By~\eqref{AC} and
Lemma~\ref{coefficients}, $\cn\varphi\le C_q^2$.
Hence~\eqref{polydiff} and~\eqref{global} give
\[
 \norm{\varphi(T)-\io_N(\varphi(T_N))}=\norm{\varphi(T)-\varphi(\hT_N)}
 \le2q^{3/2}C_q^{-48}\le C_q^{-40}\le\mu_n^2 .
\]
The result follows because $\io_N$ is isometric.
\end{proof}

\subsection{Transitivity of the operators \texorpdfstring{$R_r(T)$}{Rr(T)}}\label{ss:trans}
\begin{theorem}\label{transitivethm}
For every integer $r\ge1$, every non-zero vector of $H^{(r)}$ is
cyclic for $R_r(T)$. Thus $R_r(T)$ is transitive. In particular $T$
and $A_T$ are transitive.
\end{theorem}

\begin{proof}
Let $\mathcal R=R_r(T)$ and let $f=(f_i)_{i<r}$ and $g=(g_i)_{i<r}$
be unit vectors of $H^{(r)}$. It suffices to find a polynomial $p$
with $\ip{p(\mathcal R)f}{g}\ne0$.

\smallskip\noindent\emph{Step 1. The choice of the levels.} Choose
$n\ge4$ such that $2d_n\ge2^{192r}$ and
\[
 \bigl\lVert f-P_{n-1}^{(r)}f\bigr\rVert<\frac1{16},\qquad
 \bigl\lVert g-P_{n-1}^{(r)}g\bigr\rVert<\frac1{16},
\]
and put $\mu=\mu_n=C_{d_n}^{-20}$. With $n$ fixed, choose $N\ge n$
so large that
\[
 \bigl\lVert f-P_N^{(r)}f\bigr\rVert<\frac{\mu}{16r},\qquad
 \bigl\lVert g-P_N^{(r)}g\bigr\rVert<\frac{\mu}{16r}.
\]

\smallskip\noindent\emph{Step 2. The good blocks.} For
$\omega\in\Omega_{n,N}$ put
\[
 v_\omega=\nu(\omega)^{-1/2}\bigl((V_N^*f_i)_\omega\bigr)_{i<r},
 \qquad
 h_\omega=\nu(\omega)^{-1/2}\bigl((V_N^*g_i)_\omega\bigr)_{i<r},
\]
which are elements of $(\C^{d_n})^{(r)}$. We apply Lemma~\ref{blocks}
to each of the components $f_i$ and $g_i$, with $\ell=n-1$ and $s=n$,
and we add the $r$ mean square estimates for each vector. The
reference vectors are $u_f=(J_nV_{n-1}^*f_i)_{i<r}$ and
$u_g=(J_nV_{n-1}^*g_i)_{i<r}$. Chebyshev's inequality now shows that,
outside a set of measure less than $2(1/16)^2/(1/8)^2=1/2$, we have
\[
 \norm{v_\omega-u_f}\le\frac18,\qquad
 \norm{h_\omega-u_g}\le\frac18.
\]
For such $\omega$ the vectors $v_\omega$ and $h_\omega$ have norm at
most $1+1/8\le2$. By~\eqref{VJ}, the norm of the tuple of the blocks
$0$ of $u_f$ is $\norm{P_{n-1}^{(r)}f}/\sqrt2\ge15/(16\sqrt2)$, and
the same lower bound holds for the tuple of the blocks $m_n$ of $u_g$.
Since $15/(16\sqrt2)-1/8>1/4$, we obtain a set
$\Omega'\subseteq\Omega_{n,N}$ with $\nu(\Omega')\ge1/2$ such that
$v_\omega$ and $h_\omega$ satisfy~\eqref{vhr} for every
$\omega\in\Omega'$.

\smallskip\noindent\emph{Step 3. One power for each good block.} For
$\omega\in\Omega'$, Lemma~\ref{lowerr} gives integers $\sigma(\omega)$
and $j(\omega)$ with $0\le\sigma(\omega)<r$ and $2\le j(\omega)<d_n$,
and a scalar $\epsilon_\omega$ of modulus one, chosen so that the
scalar product below is real and positive, such that
\begin{equation}\label{companionbranch}
 \bigl\langle \mathcal R_n^{\,\sigma(\omega)}\,B_\omega^{(r)}v_\omega,\,
 h_\omega\bigr\rangle\ge\mu,\qquad\text{where }
 B_\omega=\epsilon_\omega T_n^{\,j(\omega)}\in\cI(T_n).
\end{equation}
There is an integer $\sigma$ with $0\le\sigma<r$ such that
\[
 \Omega''=\{\omega\in\Omega':\sigma(\omega)=\sigma\}
 \quad\text{satisfies}\quad \nu(\Omega'')\ge\frac1{2r}.
\]
We keep only these blocks. Put $B_\omega=0$ for
$\omega\in\Omega_{n,N}\setminus\Omega''$, and let
$B=\bigoplus_\omega B_\omega$.

\smallskip\noindent\emph{Step 4. The polynomial.}
Lemma~\ref{iteration} gives a polynomial $\varphi$ with
$\norm{\varphi(T)-\io_N(B)}\le3\mu^2$. Put
\[
 p(z)=z^{\sigma}\varphi(z^r),\qquad
 \widehat{\mathcal R}_n=R_r(\hT_n),\qquad
 \Theta=\widehat{\mathcal R}_n^{\,\sigma}\bigl(\io_N(B)\bigr)^{(r)} .
\]
By~\eqref{Rrpowers},
$p(\mathcal R)=\mathcal R^{\sigma}\varphi(T)^{(r)}$. Also
by~\eqref{Rrpowers}, the operator
$\mathcal R^{\sigma}-\widehat{\mathcal R}_n^{\,\sigma}$ maps
$(u_0,\dots,u_{r-1})$ to the vector whose last $\sigma$ coordinates
are $(T-\hT_n)u_0,\dots,(T-\hT_n)u_{\sigma-1}$ and whose other
coordinates are zero. Hence
$\norm{\mathcal R^{\sigma}-\widehat{\mathcal R}_n^{\,\sigma}}
 \le\norm{T-\hT_n}\le2C_{d_n}^{-50}\le\mu^2$
by~\eqref{global}. Moreover $\mu\le1/(32r)$, because
$C_{d_n}\ge2^{3rd_n}$ by the choice of $n$. As $\norm B\le1$, it
follows that
\begin{equation}\label{companionD}
 \norm\Theta\le1,\qquad \norm{p(\mathcal R)-\Theta}\le3\mu^2+\mu^2
 \le\frac{\mu}{8r}.
\end{equation}

\smallskip\noindent\emph{Step 5. The lower bound.} We compute the
matrix coefficient of $\Theta$ on the projections of $f$ and $g$.
By~\eqref{iotadef}, $\io_N(B)V_N=V_NB$ and
$\hT_nV_N=V_N(I_{d_N/d_n}\otimes T_n)$. Regrouping the coordinates of
$(\C^{d_N})^{(r)}$ according to the blocks $\omega$ of $\C^{d_N}$, we
see that on each such block $R_r(I_{d_N/d_n}\otimes T_n)$ acts as
$\mathcal R_n$. Hence, by~\eqref{companionbranch},
\[
 \bigl\langle \Theta P_N^{(r)}f,P_N^{(r)}g\bigr\rangle
 =\sum_{\omega\in\Omega''}\nu(\omega)
 \bigl\langle\mathcal R_n^{\,\sigma} B_\omega^{(r)}v_\omega,
 h_\omega\bigr\rangle
 \ge\mu\,\nu(\Omega'')\ge\frac{\mu}{2r}.
\]
Now
\begin{multline*}
 \ip{p(\mathcal R)f}{g}-\bigl\langle\Theta P_N^{(r)}f,P_N^{(r)}g\bigr\rangle\\
 =\ip{(p(\mathcal R)-\Theta)f}{g}
 +\bigl\langle\Theta(f-P_N^{(r)}f),g\bigr\rangle
 +\bigl\langle\Theta P_N^{(r)}f,g-P_N^{(r)}g\bigr\rangle .
\end{multline*}
By~\eqref{companionD} and the choice of $N$, the three terms on the
right have modulus at most $\mu/(8r)$, $\mu/(16r)$ and $\mu/(16r)$,
respectively. We conclude that
\[
 \Rea\ip{p(\mathcal R)f}{g}
 \ge\frac{\mu}{2r}-\frac{\mu}{8r}-\frac{2\mu}{16r}
 =\frac{\mu}{4r}>0 . \qedhere
\]
\end{proof}

In particular $T$ is injective and has dense range, since its kernel
and the closure of its range are invariant subspaces and $T\ne0$.

\begin{corollary}\label{realthm}
Let $H_{\R}$ be the closure in $H$ of the polynomials with real
coefficients. Then $T$ maps $H_{\R}$ into itself, and its restriction
to the real Hilbert space $H_{\R}$ is a quasinilpotent contraction
without non-trivial closed invariant subspaces. For every $r\ge1$ the
same holds for $R_r(T)$ on $H_{\R}^{(r)}$, and in particular for
$A_T$ on $H_{\R}\oplus H_{\R}$. The unitary operator $\mathcal U_r$ of
Proposition~\textup{\ref{secondop}} maps the closure in $H^{[r]}$ of
the polynomials with real coefficients onto $H_{\R}^{(r)}$.
\end{corollary}

\begin{proof}
All the coefficients in~\eqref{factors} are real, and the proof of
Lemma~\ref{basislemma} works over $\R$. Hence $\cB$ is an orthonormal
basis of $H_{\R}$, the space $H$ is the complexification of $H_{\R}$,
and $T$ is the complexification of its restriction to $H_{\R}$. If
$M$ were a non-zero proper closed subspace of $H_{\R}$ which is
invariant under $T$, then $M+iM$ would be a non-zero proper closed
invariant subspace of $T$ in $H$. The argument for $R_r(T)$ is
identical. The last assertion holds because $\mathcal U_r$ maps the
real linear span of $\cB^{[r]}$ onto the space of the $r$-tuples of
polynomials with real coefficients.
\end{proof}

\begin{corollary}\label{noroot}
Let $r\ge2$. There is no bounded operator $X$ on $H$ with $X^r=T$.
More generally, there is no closable linear operator $J$ in $H$, with
domain $\mathcal D(J)\ne\{0\}$, such that
$J\mathcal D(J)\subseteq\mathcal D(J)$ and $J^rx=Tx$ for every
$x\in\mathcal D(J)$.
\end{corollary}

\begin{proof}
Let $J$ be such an operator, and let $\mathcal G$ be the closure in
$H^{(r)}$ of the linear subspace
\[
 \mathcal G_0=\{(x,Jx,\dots,J^{r-1}x):x\in\mathcal D(J)\}.
\]
For $x\in\mathcal D(J)$ we have
\[
 R_r(T)(x,Jx,\dots,J^{r-1}x)=(Jx,\dots,J^{r-1}x,Tx)
 =(Jx,\dots,J^{r-1}x,J^rx),
\]
which is the element of $\mathcal G_0$ corresponding to
$Jx\in\mathcal D(J)$. Hence $\mathcal G$ is a non-zero closed subspace
which is invariant under $R_r(T)$. It is proper. Indeed, the first two
coordinates of an element of $\mathcal G$ form a pair in the closure
of the graph of $J$. Since $J$ is closable, this closure is the graph
of an operator, so that it contains no pair $(0,y)$ with $y\ne0$.
Thus $\mathcal G$ does not contain the vectors $(0,y,0,\dots,0)$ with
$y\ne0$. This contradicts Theorem~\ref{transitivethm}.
\end{proof}

\begin{remark}\label{dagger}
Recall from~\cite{FJKP} that an operator $T$ on $H$ has \emph{property
$(\dagger)$} if there are injective bounded operators
$\mathcal V_1,\mathcal V_2$ on $H$ with dense range and bounded
operators $G_1,G_2$ on $H$ such that
\[
 \mathcal V_1G_1^2=T\mathcal V_1,\qquad G_2^2\mathcal V_2=\mathcal V_2T,\qquad
 (\mathcal V_2\mathcal V_1)G_1=G_2(\mathcal V_2\mathcal V_1).
\]
For a transitive operator $T$ this is equivalent to the
intransitivity of $A_T$, by~\cite[Theorem~5.1]{FJKP}. Hence the
operator $T$ of Theorem~\ref{thm:main} does not have this property.
This can also be seen directly. The closure of
$\{(\mathcal V_1x,\mathcal V_1G_1x):x\in H\}$ would be a non-zero
invariant subspace of $A_T$ by the first identity. By the last
identity it would be contained in the closed subspace
$\{(u,v):\mathcal V_2v=G_2\mathcal V_2u\}$, which is proper since
$\mathcal V_2$ is injective. This direct argument uses only the first
and the third identities and the injectivity of $\mathcal V_1$ and
$\mathcal V_2$.
\end{remark}

\section{The invariant subspaces of the square}\label{square}

In this section we prove that $T^2$ has non-trivial closed invariant
subspaces. Together with Theorem~\ref{transitivethm}, this answers the
$T^2$-problem in the negative. We construct a non-zero vector $f\in H$
and a non-zero bounded linear functional $\lambda$ on $H$ such that
$\lambda(T^{2j}f)=0$ for all $j\ge0$. The closed linear span of the
vectors $T^{2j}f$ is then a non-trivial invariant subspace of $T^2$.

The construction is based on the following observation. Let $d$ be
even and let $f$ and $G$ be polynomials of degree less than $d$ such
that $fG$ is even. Then
\begin{equation}\label{parity}
 \co{d-1}\bigl(G\,z^{2j}f\bigr)=0\qquad(j\ge0),
\end{equation}
because $G\,z^{2j}f$ is even and $d-1$ is odd. Thus the functional
$u\mapsto\co{d-1}(Gu)$ vanishes on the polynomials $z^{2j}f$. We use
this on the spaces $H_{n-1}$, with $d=d_{n-1}$. For these functionals
to have a non-zero limit as the level increases, we must control their
norms and their directions under the inclusions
$H_{n-1}\subseteq H_n$, while keeping the exact
identity~\eqref{parity} at every level. This is achieved by extending
$f$ and $G$ in two different ways. The extensions are defined in
Section~\ref{ss:ext}, where we establish their exact properties
(Lemma~\ref{exact}) and the estimates which they satisfy
(Lemma~\ref{liftest}). The limit is taken in
Section~\ref{ss:limitpair}, and Section~\ref{ss:cyclic} describes
cyclic and non-cyclic vectors of $T^2$.

\subsection{The extension of a polynomial and of a functional}\label{ss:ext}
Fix $n\ge2$ and use the abbreviations~\eqref{abbrev}. Thus $d\ge32$ is
even. For $G\in H_{n-1}$ let $\lambda_G$ be the linear functional on
$H_{n-1}$ given by
\begin{equation}\label{lambdaG}
 \lambda_G(u)=\co{d-1}(Gu)=\sum_{i=0}^{d-1}G_{d-1-i}\,u_i
 \qquad(u\in H_{n-1}),
\end{equation}
where $G_i$ and $u_i$ are the coefficients of $G$ and $u$. Every linear
functional on $H_{n-1}$ is of this form, for a unique $G$. We use the
monomial $\chi$, the polynomial $\vartheta$ and the Laurent polynomial
$\Pi$ defined by
\begin{equation}\label{chitheta}
 \chi(z)=\frac{y_n(z)}{z}=\frac ma\,z^{d-1},\qquad
 \vartheta=\frac{1-\chi}2+w^m,\qquad
 \Pi=\sum_{l=0}^{d-1}\chi^{-2l}.
\end{equation}
Since $d$ is even, $\chi$ is odd and $w^m$ is even, so that
$\vartheta(-z)=(1+\chi)/2+w^m$. For $f,G\in H_{n-1}$ with
$f(0)=G(0)=0$ we define
\begin{equation}\label{lift}
 \wh f=\vartheta\,f,\qquad
 \wh G=m^{1-2m}\,w^{m-1}\,\vartheta(-z)\,\Pi\,G,\qquad
 \wh\lambda(v)=\co{q-1}\bigl(\wh G\,v\bigr)\quad(v\in H_n).
\end{equation}
Thus $f$ is multiplied by $\vartheta$, whereas $G$ is multiplied by a
Laurent polynomial which contains the factor $\vartheta(-z)$. The
product $\wh f\,\wh G$ then contains the even polynomial
$\vartheta(z)\vartheta(-z)$, and this is what preserves the parity.
The next lemma collects the exact properties of the two extensions.

\begin{lemma}\label{exact}
Let $n\ge2$ and let $f,G\in H_{n-1}$ with $f(0)=G(0)=0$.
\begin{enumerate}[label=\textup{(\alph*)},ref=\alph*]
\item\label{ex:poly} $\wh f$ and $\wh G$ are polynomials in $H_n$
which vanish at $0$, and $\deg\wh f\le d_n/2+\deg f$.
\item\label{ex:f} We have
\begin{equation}\label{fhat}
 \wh f=f-\frac1{2a}\,F_{n,1,0}\cdot\frac fz-\frac1{2m}\,F_{n,0,1}\cdot f .
\end{equation}
In particular $\wh f-f$ is orthogonal to $H_{n-1}$, and
$\norm{\wh f-f}_H^2=\norm{f/z}_H^2/(4a^2)+\norm f_H^2/(4m^2)$.
\item\label{ex:restr} $\wh\lambda(u)=\lambda_G(u)$ for every
$u\in H_{n-1}$.
\item\label{ex:inv} $\co{q-2}(\wh G\wh f)=\co{d-2}(Gf)$.
\item\label{ex:par} If $fG$ is even, then $\wh f\,\wh G$ is even.
\end{enumerate}
\end{lemma}

\begin{proof}
(\ref{ex:poly}) The polynomial $\vartheta$ has degree $md=d_n/2$, which
gives the assertions on $\wh f$. The Laurent polynomial
$w^{m-1}\Pi=\sum_lm^{m-1}(a/m)^{2l}z^{(m-1)d-2l(d-1)}$ has exponents
between $(m-1)d-2(d-1)^2$ and $(m-1)d$. The smallest exponent is
positive because $m>2d+1$. Hence $\wh G$ is a polynomial which vanishes
at $0$, of degree at most $(m-1)d+md+(d-1)=q-1$.

(\ref{ex:f}) By~\eqref{factors}, $F_{n,1,0}=w+\alpha_1az\,b_n$ and
$F_{n,0,1}=b_n$. Since $w/(az)=\chi$ and $\alpha_1+1/m=1$, the right-hand
side of~\eqref{fhat} is
\[
 f-\frac\chi2f-\frac12\Bigl(\alpha_1+\frac1m\Bigr)b_nf
 =f-\frac\chi2f-\frac{1-2w^m}2f=\vartheta f .
\]
The polynomial $f/z$ belongs to $H_{n-1}$. By
Lemma~\ref{isometries}, the three terms on the right of~\eqref{fhat}
lie in the mutually orthogonal subspaces
$F_{n,0,0}H_{n-1}=H_{n-1}$, $F_{n,1,0}H_{n-1}$ and $F_{n,0,1}H_{n-1}$,
and multiplication by each factor is isometric on $H_{n-1}$.

(\ref{ex:restr}) Let $u\in H_{n-1}$, so that $\deg(Gu)\le2d-2$. We have
$\vartheta(-z)=(1+\chi)/2+w^m$. The polynomial
$w^{m-1}(1+\chi)\Pi\,Gu$ has degree at most $(m-1)d+(d-1)+(2d-2)$,
which is less than $q-1$. Since $w^{2m-1}=m^{2m-1}z^{q-d}$, we obtain
\[
 \wh\lambda(u)=\co{d-1}(\Pi\,Gu)
 =\sum_{l=0}^{d-1}\Bigl(\frac am\Bigr)^{2l}\co{d-1+2l(d-1)}(Gu) .
\]
For $l\ge1$ the index is at least $3(d-1)>2d-2$. Only the term $l=0$
remains, and it is $\lambda_G(u)$.

(\ref{ex:inv}) Since $4\vartheta(z)\vartheta(-z)=(1+2w^m)^2-\chi^2$,
\[
 4m^{2m-1}\,\wh G\wh f
 =w^{m-1}\bigl(1-\chi^2+4w^m+4w^{2m}\bigr)\,\Pi\,Gf .
\]
The polynomial $Gf$ has degree at most $2d-2$ and is divisible by
$z^2$. The part $w^{m-1}(1-\chi^2)\Pi\,Gf$ has degree at most
$(m-1)d+2(d-1)+(2d-2)<q-2$. All the exponents in $4w^{3m-1}\Pi\,Gf$ are
at least $(3m-1)d-2(d-1)^2+2>q-2$, again because $m>2d+1$. For the
remaining part,
\[
 \co{q-2}\bigl(4w^{2m-1}\Pi\,Gf\bigr)
 =4m^{2m-1}\sum_{l=0}^{d-1}\Bigl(\frac am\Bigr)^{2l}\co{d-2+2l(d-1)}(Gf),
\]
and for $l\ge1$ the index is at least $3d-4>2d-2$. This
gives~(\ref{ex:inv}).

(\ref{ex:par}) We have
$\wh f\,\wh G=m^{1-2m}w^{m-1}\,\vartheta(z)\vartheta(-z)\,\Pi\cdot fG$.
The polynomial $\vartheta(z)\vartheta(-z)$ is even, $w^{m-1}$ is even
because $d$ is even, and $\Pi$ contains only even powers of $z$.
\end{proof}

By~(\ref{ex:restr}) the functional $\wh\lambda$ is an extension of
$\lambda_G$ to $H_n$. The next lemma says that it is close to the
extension by zero on the orthogonal complement of $H_{n-1}$. Recall the
condition numbers $\kappa_n$ from~\eqref{kappa}. The norms of
functionals are the norms in the duals of $H_{n-1}$ and of $H_n$.

\begin{lemma}\label{liftest}
Let $n\ge2$ and let $f,G\in H_{n-1}$ with $f(0)=G(0)=0$. Then
\begin{align}
 \norm{\wh f-f}_H&\le\frac{\kappa_{n-1}}{a}\,\norm f_H,\label{primal}\\
 \norm{\wh\lambda-\lambda_G\circ P_{n-1}}
 &\le(10d+1)\,\frac{\kappa_{n-1}}{a}\,\norm{\lambda_G}.\label{dual}
\end{align}
\end{lemma}

\begin{proof}
By Lemma~\ref{exact}(\ref{ex:f}) and~\eqref{divide},
$\norm{\wh f-f}_H\le(\kappa_{n-1}/(2a)+1/(2m))\norm f_H$, which
gives~\eqref{primal}. We now prove~\eqref{dual}. Write
$\kappa=\kappa_{n-1}$.

\smallskip\noindent\emph{Step 1. A bound for the coefficients.} For
$u\in H_{n-1}$ and every integer $i$,
\begin{equation}\label{coeffbound}
 \bigl|\co i(Gu)\bigr|\le\cn G\,\cn u\le\kappa\,\norm{\lambda_G}\,\norm u_H .
\end{equation}
Indeed, by~\eqref{lambdaG} the norm of $\lambda_G$ with respect to the
coefficient norm on $H_{n-1}$ is $\cn G$, so that
$\cn G\le\norm{A_{n-1}^{-1}}\norm{\lambda_G}$ by~\eqref{twonorms}, and
$\cn u\le\norm{A_{n-1}}\norm u_H$.

\smallskip\noindent\emph{Step 2. The values of $\wh\lambda$ on the
summands of $H_n$.} For a Laurent polynomial $\psi$ and $u\in H_{n-1}$
let
\[
 \Lambda_u(\psi)=m^{1-2m}\,\co{q-1}\bigl(Gu\,w^{2m-1}\psi\bigr).
\]
A direct computation gives, for all integers $c$ and $s$,
\begin{equation}\label{carry}
 \Lambda_u(w^c\chi^{-s})=m^{c-s}a^{s}\,\co{d-1-d(c-s)-s}(Gu) .
\end{equation}
If $c-s\ge1$ and $s\ge-1$, the index in~\eqref{carry} is at most $0$.
Since $G(0)=0$,
\begin{equation}\label{carryzero}
 \Lambda_u(w^c\chi^{-s})=0\qquad\text{whenever }c-s\ge1\text{ and }s\ge-1 .
\end{equation}
For the following formulas only, put $\alpha_0=0$ to account for
$h_0^\pm=1$. By~\eqref{gj}, for $0\le j<m$,
\[
 g_j=\sqrt2\,(1-w^m)\,w^j\,(1+\alpha_j\chi^{-1}),\qquad
 g_{m+j}=\sqrt2\,w^{m+j}\,(1-\alpha_j\chi^{-1}).
\]
Let
\[
 \Pi_\pm=(1\pm\chi)\Pi=\sum_{s=-1}^{2d-2}(\pm1)^s\chi^{-s},
\]
so that $2\vartheta(-z)\Pi=\Pi_++2w^m\Pi$ and
$(1-w^m)(\Pi_++2w^m\Pi)=\Pi_++w^m\Pi_--2w^{2m}\Pi$. Substituting
in~\eqref{lift} we obtain, for $u\in H_{n-1}$ and $0\le j<m$,
\begin{align}
 \sqrt2\,\wh\lambda(g_{m+j}u)
 &=\Lambda_u\bigl(w^j\,\Pi_+\,(1-\alpha_j\chi^{-1})\bigr),\label{secondhalf}\\
 \sqrt2\,\wh\lambda(g_ju)
 &=\Lambda_u\bigl(w^j\,(\Pi_-+w^{-m}\Pi_+)\,(1+\alpha_j\chi^{-1})\bigr).\label{firsthalf}
\end{align}
Here we have omitted the terms which contain
$w^{m+j}\,\Pi\,(1\mp\alpha_j\chi^{-1})$. They are combinations of the
numbers $\Lambda_u(w^{m+j}\chi^{-s})$ with $0\le s\le2d-1$, and these
vanish by~\eqref{carryzero}.

\smallskip\noindent\emph{Step 3. The size of the terms.} The right-hand
sides of~\eqref{secondhalf} and~\eqref{firsthalf} are sums of at most
$8d$ terms of the form $\pm\Lambda_u(w^c\chi^{-s})$ or
$\pm\alpha_j\Lambda_u(w^c\chi^{-s})$, with $-1\le s\le2d-1$ and with
$c=j$ or $c=j-m$. We sort them according to $c-s$.

If $c-s\ge1$, the term vanishes by~\eqref{carryzero}. If $c-s\le-1$,
then~\eqref{carry} and~\eqref{coeffbound} show that its modulus is at
most $m^{-1}a^{2d-1}\kappa\norm{\lambda_G}\norm u_H$.

Let $c=s=j$. By~\eqref{carry},
$\Lambda_u(w^j\chi^{-j})=a^j\co{d-1-j}(Gu)$. For $j=0$ the only such
term is $\Lambda_u(1)=\lambda_G(u)$, in both formulas. For $j\ge d-1$
these terms vanish, because $G(0)=0$. For $1\le j\le d-2$ they add up
to $(1-\alpha_j)\Lambda_u(w^j\chi^{-j})$ in~\eqref{secondhalf} and to
$(-1)^j(1-\alpha_j)\Lambda_u(w^j\chi^{-j})$ in~\eqref{firsthalf}, and
$1-\alpha_j=j/m\le d/m$. So the modulus of this contribution is at
most $d\,m^{-1}a^{2d-1}\kappa\norm{\lambda_G}\norm u_H$.

Finally let $c=s=j-m$. Since $s\ge-1$ and $j<m$, this happens only for
$j=m-1$ and $s=-1$, in~\eqref{firsthalf}, and the term is
$\Lambda_u(w^{-1}\chi)=a^{-1}\co d(Gu)$. Its modulus is at most
$a^{-1}\kappa\norm{\lambda_G}\norm u_H$.

\smallskip\noindent\emph{Step 4. Conclusion.} By Step~3, for
$0\le j<D$ and $u\in H_{n-1}$,
\[
 \bigl|\sqrt2\,\wh\lambda(g_ju)-(\delta_{j,0}+\delta_{j,m})\lambda_G(u)\bigr|
 \le\varepsilon_j\,\kappa\,\norm{\lambda_G}\,\norm u_H,
\]
where $\varepsilon_j=9d\,m^{-1}a^{2d-1}$ for $j\ne m-1$ and
$\varepsilon_{m-1}=9d\,m^{-1}a^{2d-1}+a^{-1}$. By~\eqref{projg},
$\sqrt2\,\lambda_G(P_{n-1}(g_ju))=(\delta_{j,0}+\delta_{j,m})\lambda_G(u)$.
Every $v\in H_n$ has a unique decomposition $v=\sum_jg_ju_j$ with
$u_j\in H_{n-1}$, and $\norm v_H^2=\sum_j\norm{u_j}_H^2$. By the
Cauchy--Schwarz inequality,
\[
 \bigl|(\wh\lambda-\lambda_G\circ P_{n-1})(v)\bigr|
 \le\frac{\kappa\norm{\lambda_G}}{\sqrt2}
 \Bigl(\sum_{j<D}\varepsilon_j^2\Bigr)^{1/2}\norm v_H,\qquad
 \Bigl(\sum_{j<D}\varepsilon_j^2\Bigr)^{1/2}
 \le\frac{9d\sqrt{2m}\,a^{2d-1}}{m}+\frac1a .
\]
Since $\sqrt m=a^{2d}$, the last quantity is $(9\sqrt2\,d+1)/a$.
Together with the factor $1/\sqrt2$ this gives the bound
$(9d+1/\sqrt2)\,\kappa\norm{\lambda_G}/a$ for the norm of
$\wh\lambda-\lambda_G\circ P_{n-1}$, and~\eqref{dual} follows.
\end{proof}

\subsection{The limit of the extensions}\label{ss:limitpair}
We now apply the extensions~\eqref{lift} at all the levels above a
given level $N$, and we pass to the limit. Let $N\ge1$. We call a pair $(f_N,G_N)$ of polynomials in
$H_N$ \emph{admissible} if $f_N(0)=G_N(0)=0$ and
$f_NG_N$ is even. Set $\lambda_N=\lambda_{G_N}$ on $H_N$.
Starting from an admissible pair, we define
$f_n,G_n\in H_n$ for $n>N$ by applying~\eqref{lift} at each
transition,
\begin{equation}\label{recursivelift}
 f_n=\wh{f_{n-1}},\qquad G_n=\wh{G_{n-1}},\qquad
 \lambda_n(u)=\co{d_n-1}(G_nu)\quad(u\in H_n).
\end{equation}
By Lemma~\ref{exact}(\ref{ex:poly}) and~(\ref{ex:par}) every pair
$(f_n,G_n)$ is admissible, so the recursion makes sense.

\begin{proposition}\label{limitpair}
Let $N\ge1$, let $(f_N,G_N)$ be an admissible pair in
$H_N$, and define $f_n$, $G_n$ and $\lambda_n$
by~\eqref{recursivelift}. Then $f_n$ converges in $H$ to a vector $f$,
and $\lambda_n\circ P_n$ converges in the dual of $H$ to a functional
$\lambda$. They have the following properties.
\begin{enumerate}[label=\textup{(\alph*)},ref=\alph*]
\item\label{lp:restr} $P_nf=f_n$ and $\lambda|_{H_n}=\lambda_n$ for all
$n\ge N$.
\item\label{lp:norm} $\norm f_H\le\gamma\norm{f_N}_H$ and
$\norm\lambda\le\gamma\norm{\lambda_N}$, where
\[
 \gamma=\prod_{n>N}(1+\varepsilon_n^2)^{1/2},\qquad
 \varepsilon_n=(10d_{n-1}+1)\,a_n^{-1/3}.
\]
\item\label{lp:even} $\lambda(T^{2j}f)=0$ for every $j\ge0$.
\item\label{lp:odd} $\lambda(Tf)=\co{d_N-2}(G_Nf_N)$.
\end{enumerate}
\end{proposition}

\begin{proof}
By Lemma~\ref{condition} we have $\kappa_{n-1}/a_n\le a_n^{-1/3}$ for
$n\ge2$. Hence Lemma~\ref{liftest} gives, for $n>N$,
\begin{equation}\label{increments}
 \norm{f_n-f_{n-1}}_H\le\varepsilon_n\norm{f_{n-1}}_H,\qquad
 \norm{\lambda_n-\lambda_{n-1}\circ P_{n-1}}\le\varepsilon_n\norm{\lambda_{n-1}} .
\end{equation}
Let $\xi_n\in H_n$ be the vector with $\lambda_n=\ip{\cdot}{\xi_n}$
on $H_n$. By Lemma~\ref{exact}(\ref{ex:f}) and~(\ref{ex:restr}),
\[
 P_{n-1}f_n=f_{n-1},\qquad P_{n-1}\xi_n=\xi_{n-1} .
\]
Thus both sequences have orthogonal increments, and
by~\eqref{increments}
\[
 \norm{f_n}_H^2\le(1+\varepsilon_n^2)\norm{f_{n-1}}_H^2,\qquad
 \norm{\xi_n}_H^2\le(1+\varepsilon_n^2)\norm{\xi_{n-1}}_H^2 .
\]
The numbers $\varepsilon_n$ are summable, since
$a_n^{1/3}=(2d_{n-1})^{d_{n-1}/3}$. Hence the two sequences are bounded,
and then~\eqref{increments} shows that they are Cauchy sequences. Let
$f$ and $\xi$ be their limits and let $\lambda=\ip{\cdot}{\xi}$. Since
$\lambda_n\circ P_n=\ip{\cdot}{\xi_n}$ on $H$, we obtain the
convergence and~(\ref{lp:norm}). Moreover
$P_nf=\lim_{\ell\to\infty}P_nf_\ell=f_n$ and $P_n\xi=\xi_n$, which
is~(\ref{lp:restr}).

(\ref{lp:even}) Fix $j\ge0$. By Lemma~\ref{exact}(\ref{ex:poly}),
$\deg f_n\le d_n/2+d_{n-1}-1$. Hence $z^{2j}f_n\in H_n$ for all large
$n$, and for these $n$
\[
 \lambda_n\bigl(P_nT^{2j}f_n\bigr)=\lambda_n\bigl(z^{2j}f_n\bigr)
 =\co{d_n-1}\bigl(G_n\,z^{2j}f_n\bigr)=0
\]
by~\eqref{parity}, because $f_nG_n$ is even and $d_n$ is even. Since
$\lambda_n\circ P_n\to\lambda$ in norm and $T^{2j}f_n\to T^{2j}f$,
the left-hand side tends to $\lambda(T^{2j}f)$.

(\ref{lp:odd}) In the same way $zf_n\in H_n$ for $n>N$, and
$\lambda_n(P_nTf_n)=\co{d_n-1}(G_n\,zf_n)=\co{d_n-2}(G_nf_n)$. By
Lemma~\ref{exact}(\ref{ex:inv}) this number does not depend on $n$,
so it is equal to $\co{d_N-2}(G_Nf_N)$. The left-hand side tends to
$\lambda(Tf)$.
\end{proof}

\begin{theorem}\label{squarethm}
There are a vector $f\in H$ and a bounded linear functional $\lambda$
on $H$ such that
\begin{equation}\label{pair}
 \lambda(T^{2j}f)=0\quad(j\ge0),\qquad \lambda(Tf)=\frac8{113},\qquad
 \norm f_H\,\norm\lambda\le1+2^{-109}.
\end{equation}
In particular the closed linear span of $\{T^{2j}f:j\ge0\}$ is a
non-zero proper closed subspace which is invariant under $T^2$.
\end{theorem}

\begin{proof}
We start at the first level, with the notation of Lemma~\ref{levelone}.
Let
\[
 f_1=g_{16}=\sqrt2\,w_1^{16},\qquad
 G_1=\frac{z^{14}+16^{16}z^{30}}{\sqrt2\,\tau_{17}\,16^{17}} .
\]
We claim that $\lambda_{G_1}=\ip{\cdot}{g_{17}}$ on $H_1$. Indeed, let
$u=\sum_ju_jg_j\in H_1$. By~\eqref{g1},
\[
 \co1u=16\sqrt2\,\tau_1u_1,\qquad
 \co{17}u=16^{17}\sqrt2\,(\tau_{17}u_{17}-\tau_1u_1),
\]
so that $\sqrt2\,\tau_{17}16^{17}\,u_{17}=\co{17}u+16^{16}\co1u
=\sqrt2\,\tau_{17}16^{17}\co{31}(G_1u)$. Thus the pair $(f_1,G_1)$ is
admissible, $\norm{f_1}_H=\norm{\lambda_{G_1}}=1$, and by~\eqref{T1}
\[
 \co{30}(G_1f_1)=\lambda_{G_1}(zf_1)=\ip{T_1e_{16}}{e_{17}}=\frac8{113}.
\]
Proposition~\ref{limitpair} with $N=1$ gives $f$ and $\lambda$ with the
first two properties in~\eqref{pair}, and with
$\norm f_H\norm\lambda\le\gamma^2$. We have $a_2=2^{192}$, so that
$\varepsilon_2=321\cdot2^{-64}<2^{-55.5}$, and
$\varepsilon_{n+1}\le\varepsilon_n/2$ for $n\ge2$. Indeed, the
function $e(d)=(10d+1)(2d)^{-d/3}$ is decreasing for $d\ge32$,
and $e(2d)/e(d)\le2(8d)^{-d/3}<1/2$. Hence
$\sum_{n\ge2}\varepsilon_n^2\le\tfrac43\varepsilon_2^2<2^{-110}$ and
$\gamma^2\le\exp(2^{-110})\le1+2^{-109}$.

Let $M$ be the closed linear span of the vectors $T^{2j}f$, $j\ge0$.
It is invariant under $T^2$. It is not zero, because
$\lambda(Tf)\ne0$ forces $f\ne0$, and it is contained in the kernel of
$\lambda$, which is a proper subspace.
\end{proof}

\begin{proof}[Proof of Theorem~\textup{\ref{thm:main}}]
Part~(\ref{M:space}) is Proposition~\ref{normlimit}.
Part~(\ref{M:trans}) is the case $r=1$ of Theorem~\ref{transitivethm},
and part~(\ref{M:square}) is Theorem~\ref{squarethm}.
Part~(\ref{M:second}) follows from Proposition~\ref{secondop} and from
the case $r=2$ of Theorem~\ref{transitivethm}. For the real case see
Corollary~\ref{realthm} and Remark~\ref{realsquare} below.
\end{proof}

\subsection{Cyclic and non-cyclic vectors for the square}\label{ss:cyclic}

The vector $f$ of Theorem~\ref{squarethm} is not cyclic for $T^2$. The
polynomials, on the other hand, behave for $T^2$ as they do for $T$.

\begin{proposition}\label{polycyclic}
Every non-zero polynomial is cyclic for $T^2$.
\end{proposition}

\begin{proof}
Let $u$ be a non-zero polynomial and let $M_u$ be the closed linear
span of $\{T^{2j}u:j\ge0\}$. Let $n\ge2$ be so large that
$u\in H_{n-1}$. By~\eqref{factors} and~\eqref{wb},
$F_{n,1,1}=w_nb_n+(1-1/m_n)a_nz$, so that
\[
 y_nb_n\,u+\Bigl(1-\frac1{m_n}\Bigr)zu=\frac{F_{n,1,1}\,u}{a_n},\qquad
 \Bigl\lVert\frac{F_{n,1,1}\,u}{a_n}\Bigr\rVert_H=\frac{\norm u_H}{a_n},
\]
because multiplication by $F_{n,1,1}$ is isometric on $H_{n-1}$. The
polynomial $y_nb_n$ is even, since $d_{n-1}$ is even. Therefore
$y_nb_n\,u=(y_nb_n)(T)u$ belongs to $M_u$, and letting $n\to\infty$ we
see that $Tu=zu$ belongs to $M_u$. Since $M_u$ is invariant under
$T^2$, it contains $T^ju$ for every $j\ge0$. Hence $M_u=H$ by
Theorem~\ref{transitivethm}.
\end{proof}

\begin{remark}\label{unboundedapprox}
The even polynomials $-y_nb_n$ used in this proof satisfy
$-(y_nb_n)(T)u\to Tu$ for every $u\in\cP$, but
$\norm{(y_nb_n)(T)}\to\infty$. Indeed, if a subsequence of these
operators were bounded in norm, then the corresponding operators
$-(y_nb_n)(T)$ would converge strongly to $T$, by the density of
$\cP$. This is impossible by~\eqref{pair}, since
$\lambda((y_nb_n)(T)f)=0$ for every $n\ge2$.
\end{remark}

\begin{corollary}\label{continuum}
Let $M$ be a non-zero proper closed subspace of $H$ which is invariant
under $T^2$, for instance the closed linear span of the vectors
$T^{2j}f$, $j\ge0$, of Theorem~\textup{\ref{squarethm}}, and let
$M_s=(I+sT)M$ for $s\in\C$. Then every $M_s$ is a non-zero proper closed subspace which
is invariant under $T^2$. If $s\ne t$, then $M_s\cap M_t=\{0\}$ and
$M_s+M_t$ is dense in $H$. No $M_s$ contains a non-zero polynomial.
\end{corollary}

\begin{proof}
The subspace $M\cap\overline{TM}$ is closed, and it is invariant under
$T$, since $T$ maps $M$ into $\overline{TM}$ and $\overline{TM}$ into
$\overline{T^2M}\subseteq M$. It is contained in $M\ne H$. Hence
\begin{equation}\label{MTM}
 M\cap\overline{TM}=\{0\}.
\end{equation}
In the same way the closure of $M+TM$ is invariant under $T$ and is not
zero, so $M+TM$ is dense in $H$.

Since $T$ is quasinilpotent, $I+sT$ is invertible, and it commutes with
$T^2$. So $M_s$ is closed, non-zero, proper and invariant under $T^2$.
Let $s\ne t$ and suppose that $(I+sT)x=(I+tT)y$ with $x,y\in M$. Then
$x-y=T(ty-sx)$ belongs to $M\cap TM$, so $x=y$ by~\eqref{MTM}, and
then $(s-t)Tx=0$ gives $x=0$, since $T$ is injective. Thus
$M_s\cap M_t=\{0\}$. Also $M_s+M_t=M+TM$, because the system
$x+y=x'$, $sx+ty=y'$ has a solution $x,y\in M$ for all $x',y'\in M$.
Finally, a proper closed subspace which is invariant under $T^2$
contains no non-zero polynomial, by Proposition~\ref{polycyclic}.
\end{proof}

\begin{remark}\label{noncyclic}
There are two dense linear subspaces of $H$ with opposite behaviour.
Every non-zero vector of $\cP$ is cyclic for $T^2$, whereas no vector
of $\{p(T)f:p\in\cP\}$ is cyclic for $T^2$. Here $f$ is the vector of
Theorem~\ref{squarethm}, and we write $M$ for the closed linear span
of the vectors $T^{2j}f$, $j\ge0$. The latter subspace is
dense because $f$ is cyclic for $T$. To see that its vectors are not
cyclic, let $p\ne0$ and write $p(z)=z^kp_0(z)$ with $p_0(0)\ne0$. Then
$p_0(T)$ is invertible and commutes with $T^2$, and
$p(T)f=p_0(T)T^kf$ belongs to $p_0(T)M$ if $k$ is even and to
$p_0(T)\overline{TM}$ if $k$ is odd. Both are proper closed subspaces
which are invariant under $T^2$.
\end{remark}

\begin{remark}\label{realsquare}
The polynomials $f_1$ and $G_1$ in the proof of
Theorem~\ref{squarethm} have real coefficients, and the
extension~\eqref{lift} preserves this property. Hence $f$ belongs to
the closure $H_{\R}$ of the real polynomials, and $\lambda$ is real on
$H_{\R}$. With Corollary~\ref{realthm} in place of
Theorem~\ref{transitivethm}, the proofs of
Theorem~\ref{squarethm}, Proposition~\ref{polycyclic} and
Corollary~\ref{continuum} apply over the real field, with $s\in\R$.
\end{remark}

\section{The commutant and the algebra of the square}\label{commutants}

In this section we complete the proof of Theorem~\ref{thm:A}. We first
show that no non-zero operator anticommutes with $T$
(Theorem~\ref{anticomm}). It follows that $T^2$ and $T$ have the same
commutant, so that no non-trivial invariant subspace of $T^2$ is the
range of an idempotent which commutes with $T^2$. Next we show that
the commutant of $T$ is the weakly closed algebra generated by $T$
(Theorem~\ref{commT}). We then prove the assertions on the angles
between the invariant subspaces of $T^2$ and on the distance from $T$
to the algebra $\cW(T^2)$.

For the second example the situation is different. The unitary
operator $(u,v)\mapsto(u,-v)$ anticommutes with $A_T$ and commutes
with its square. In the polynomial model~\eqref{interlace2} it acts
as $p(z)\mapsto-p(-z)$.

\subsection{Anticommutation}\label{ss:anti}

\begin{theorem}\label{anticomm}
Let $B$ be a bounded operator on $H$ such that $BT+TB=0$. Then $B=0$.
\end{theorem}

\begin{proof}
Let $B_n=V_n^*BV_n\in \bM_{d_n}$ be the matrix of the compression of $B$
to $H_n$. Then $\norm{B_n}\le\norm B$, and $B_{n-1}=J_n^*B_nJ_n$
by~\eqref{VJrel}. Fix $n\ge3$, use~\eqref{abbrev}, and write
$(B_n)_{ij}\in \bM_d$ for the blocks of $B_n$, so that
\begin{equation}\label{corners}
 B_{n-1}=\tfrac12\bigl((B_n)_{00}+(B_n)_{0m}+(B_n)_{m0}+(B_n)_{mm}\bigr).
\end{equation}

\smallskip\noindent\emph{Step 1. An approximate relation for the
matrices.} Since $H_n$ reduces $\hT_n$, we have $\hT_nV_n=V_nT_n$ and
$V_n^*\hT_n=T_nV_n^*$. Hence
$B_nT_n+T_nB_n=V_n^*(B\hT_n+\hT_nB)V_n$. As
$B\hT_n+\hT_nB=B(\hT_n-T)+(\hT_n-T)B$, \eqref{global} gives
\begin{equation}\label{anti1}
 \norm{B_nT_n+T_nB_n}\le4\norm B\,C_q^{-50}.
\end{equation}

\smallskip\noindent\emph{Step 2. One corner is small.} Let
$\Delta=A_nB_nA_n^{-1}$. By~\eqref{Tn}, \eqref{anti1} and~\eqref{AC},
\[
 \norm{\Delta N_q+N_q\Delta}\le\delta:=4\norm B\,C_q^{-48}.
\]
Since $\Delta e_{j+1}=\Delta N_qe_j
=-N_q\Delta e_j+(\Delta N_q+N_q\Delta)e_j$, induction on $j$ gives
\[
 \norm{\Delta e_j-(-N_q)^j\Delta e_0}_2\le j\delta\qquad(0\le j<q).
\]
Let $\Delta'$ be the matrix whose $j$th column is
$(-N_q)^j\Delta e_0$. It is lower triangular, and
$\norm{\Delta-\Delta'}\le q^{3/2}\delta$. A lower triangular matrix
leaves invariant the span $\mathcal E$ of the vectors $e_i$ with
$i\ge q/2$. On the other hand, let $\mathcal L\subseteq\C^q$ be the
sum of the blocks $m,m+1,\dots,D-1$. By~\eqref{VJ} and~\eqref{gj}, the
polynomial $V_n[u]_{m+j}=g_{m+j}V_{n-1}u$ is divisible by $w^m$, hence
by $z^{q/2}$. Thus $A_n$ maps $\mathcal L$ into $\mathcal E$, and onto
$\mathcal E$ because the dimensions are equal. It follows that
$A_n^{-1}\Delta'A_n$ leaves $\mathcal L$ invariant. In particular
$Q_0A_n^{-1}\Delta'A_nQ_m=0$, and
\begin{equation}\label{corner}
 \norm{(B_n)_{0m}}=\norm{Q_0B_nQ_m}
 \le\norm{A_n^{-1}(\Delta-\Delta')A_n}\le4q^{3/2}\norm B\,C_q^{-46}.
\end{equation}

\smallskip\noindent\emph{Step 3. The two diagonal blocks.}
By~\eqref{anti1} and induction on $k$,
$\norm{B_nT_n^k-(-1)^kT_n^kB_n}\le4k\norm B\,C_q^{-50}$. Since $d$ is
even, we obtain for $y=y_n(T_n)=(m/a)T_n^d$
\[
 \norm{B_ny-yB_n}\le\frac{4dm}{a}\,\norm B\,C_q^{-50}\le2\norm B\,C_d^{-50},
\]
where the last inequality follows from
$(2dm/a)C_d^{50}=qC_d^{-14}\le C_q^{50}$. With $x$ and $\Sigma$ as
in~\eqref{xSigma},
the estimates~\eqref{close} and~\eqref{anti1} now give
\[
 \norm{B_n\,x\Sigma-x\Sigma\,B_n}\le6\norm B\,C_d^{-50},\qquad
 \norm{B_nx+xB_n}\le6\norm B\,C_d^{-50}.
\]
For $i\in\{0,m\}$ the block $(i,i)$ of the first matrix is, up to the
sign, $(B_n)_{ii}T_{n-1}-T_{n-1}(B_n)_{ii}$, and the block $(i,i)$ of
the second one is $(B_n)_{ii}T_{n-1}+T_{n-1}(B_n)_{ii}$. Adding, we get
\begin{equation}\label{diagblocks}
 \norm{(B_n)_{ii}T_{n-1}}\le6\norm B\,C_d^{-50}\qquad(i\in\{0,m\}).
\end{equation}

\smallskip\noindent\emph{Step 4. Conclusion.} By~\eqref{corners},
\eqref{corner} and~\eqref{diagblocks}, for every $\xi\in\C^d$,
\[
 \norm{B_{n-1}T_{n-1}\xi}_2\le\tfrac12\norm B\,\norm{T_{n-1}\xi}_2
 +\eta_n\norm B\,\norm\xi_2,\qquad
 \eta_n=6C_d^{-50}+2q^{3/2}C_q^{-46},
\]
because $\norm{(B_n)_{m0}}\le\norm B$. Let $u\in H$ and take
$\xi=V_{n-1}^*u$. Since $H_{n-1}$ reduces $\hT_{n-1}$,
\[
 V_{n-1}B_{n-1}T_{n-1}\xi=P_{n-1}B\,\hT_{n-1}P_{n-1}u,\qquad
 \norm{T_{n-1}\xi}_2=\norm{\hT_{n-1}P_{n-1}u}_H .
\]
As $n\to\infty$ we have $\eta_n\to0$, $P_{n-1}\to I$ strongly and
$\hT_{n-1}\to T$ in norm. Hence
\[
 \norm{BTu}_H\le\tfrac12\norm B\,\norm{Tu}_H\qquad(u\in H).
\]
The range of $T$ is dense, so $\norm B\le\norm B/2$ and $B=0$.
\end{proof}

\begin{corollary}\label{commcor}
We have $\{T^2\}'=\{T\}'$. Consequently $T\in\{T^2\}''$, and the
only idempotents which commute with $T^2$ are $0$ and $I$.
The only bounded square roots of $T^2$ are $T$ and $-T$.
\end{corollary}

\begin{proof}
Let $A$ be an operator which commutes with $T^2$, and put $B=AT-TA$.
Then $BT+TB=AT^2-T^2A=0$, so $B=0$ by Theorem~\ref{anticomm}. Thus
$\{T^2\}'=\{T\}'$. If $E$ is an idempotent which commutes with
$T^2$, then $E$ commutes with $T$. Its range is a closed invariant
subspace of $T$, and so $E=0$ or $E=I$.

If $X^2=T^2$, then $X$ commutes with $T^2$ and hence with $T$.
Thus $(X-T)(X+T)=0$. If $X\ne T$, the kernel of $X-T$ is a proper
closed invariant subspace of $T$, hence is zero. It follows that
$X=-T$.
\end{proof}

\subsection{The commutant of \texorpdfstring{$T$}{T}}\label{ss:commT}
The argument of Step~2 of the preceding proof, with commutation in
place of anticommutation, identifies the commutant of $T$.

\begin{theorem}\label{commT}
Every bounded operator $B$ which commutes with $T$ is the limit, in
the strong operator topology, of a sequence of polynomials $p_n(T)$
such that $\norm{p_n(T)}\to\norm B$. Consequently
\[
 \{T^2\}'=\{T\}'=\{T\}''=\cW(T),
\]
and this algebra is a maximal commutative subalgebra of $B(H)$.
Every non-zero operator in $\{T\}'$ is injective and has dense range.
In particular $\{T\}'$ has no zero divisors.
\end{theorem}

\begin{proof}
Let $B$ be an operator which commutes with $T$, and let
$B_n=V_n^*BV_n$. Fix $n\ge3$, and write $q=d_n$ and $C=C_q$. As in
Step~1 of the proof of Theorem~\ref{anticomm} we have
$B_nT_n-T_nB_n=V_n^*(B\hT_n-\hT_nB)V_n$ and
$B\hT_n-\hT_nB=B(\hT_n-T)-(\hT_n-T)B$, so that
$\norm{B_nT_n-T_nB_n}\le4\norm B\,C^{-50}$ by~\eqref{global}. Let
$\Delta=A_nB_nA_n^{-1}$. By~\eqref{Tn} and~\eqref{AC},
\[
 \norm{\Delta N_q-N_q\Delta}\le\delta:=4\norm B\,C^{-48}.
\]
Since $\Delta e_{j+1}=N_q\Delta e_j+(\Delta N_q-N_q\Delta)e_j$,
induction on $j$ gives
$\norm{\Delta e_j-N_q^{\,j}\Delta e_0}_2\le j\delta$ for $0\le j<q$.
Let
\[
 p_n(z)=\sum_{i<q}(\Delta e_0)_i\,z^i .
\]
Then $p_n(N_q)e_0=\Delta e_0$, and therefore
$p_n(N_q)e_j=N_q^{\,j}\Delta e_0$ for $0\le j<q$. Hence
$\norm{\Delta-p_n(N_q)}\le q^{3/2}\delta$, and
\begin{equation}\label{comm1}
 \norm{B_n-p_n(T_n)}=\norm{A_n^{-1}(\Delta-p_n(N_q))A_n}
 \le\eta_n\norm B,\qquad\text{where }\eta_n=4q^{3/2}C^{-46}.
\end{equation}
In particular $\norm{p_n(T_n)}\le(1+\eta_n)\norm B\le2\norm B$. By
Lemma~\ref{coefficients}(\ref{co:norm}), $\cn{p_n}\le2\norm B\,C^2$,
and then~\eqref{polydiff} and~\eqref{global} give
\begin{equation}\label{comm2}
 \norm{p_n(T)-p_n(\hT_n)}\le q^{3/2}\cdot2\norm B\,C^2\cdot2C^{-50}
 \le\eta_n\norm B .
\end{equation}
Since $p_n(\hT_n)=\io_n(p_n(T_n))$ and $\io_n$ is isometric, it
follows that $\norm{p_n(T)}\le(1+2\eta_n)\norm B$.

Let $u$ be a polynomial, and let $n$ be so large that $u\in H_n$.
Then $p_n(\hT_n)u=V_np_n(T_n)V_n^*u$ and $P_nBu=V_nB_nV_n^*u$.
By~\eqref{comm1} and~\eqref{comm2},
\[
 \norm{p_n(T)u-Bu}_H\le2\eta_n\norm B\,\norm u_H+\norm{(I-P_n)Bu}_H .
\]
The right-hand side tends to zero as $n\to\infty$, because
$\eta_n\to0$ and $P_n\to I$ strongly. The operators $p_n(T)$ are
uniformly bounded and $\cP$ is dense in $H$. Hence $p_n(T)\to B$ in
the strong operator topology, and
$\norm B\le\liminf_n\norm{p_n(T)}\le\limsup_n\norm{p_n(T)}\le\norm B$.

Thus $\{T\}'$ is contained in $\cW(T)$. The opposite inclusion always
holds, so that $\{T\}'=\cW(T)$. This algebra is commutative. Hence it
is contained in its commutant $\{T\}''$, and $\{T\}''\subseteq\{T\}'$
because $T\in\{T\}'$. So $\{T\}'=\{T\}''$, and $\{T\}'$ is a maximal
commutative subalgebra of $B(H)$. The identity $\{T^2\}'=\{T\}'$ is
contained in Corollary~\ref{commcor}. Finally, let $B\ne0$ commute
with $T$. The kernel of $B$ and the closure of its range are closed
invariant subspaces of $T$, the first is not $H$ and the second is
not $\{0\}$. Hence $B$ is injective and has dense range. If
$B,B'\in\{T\}'$ and $BB'=0$, then the range of $B'$ is contained in
the kernel of $B$, so that $B=0$ or $B'=0$.
\end{proof}

By Theorems~\ref{commT} and~\ref{distance}, the weakly closed algebra
$\cW(T^2)$ generated by $T^2$ is strictly smaller than the
bicommutant $\{T^2\}''=\cW(T)$. Note also that the algebra $\cW(T)$ is
transitive and commutative, whereas the smaller algebra $\cW(T^2)$ is
not transitive, although its commutant is the same.

\subsection{Angles between invariant subspaces}\label{ss:angles}
For two non-zero closed subspaces $M$ and $M'$ of $H$ with
$M\cap M'=\{0\}$, the cosine of the Friedrichs angle between $M$ and
$M'$ is
\[
 c(M,M')=\sup\bigl\{|\ip xy|:x\in M,\ y\in M',\
 \norm x_H=\norm y_H=1\bigr\}.
\]
We use only this case of the definition.

\begin{corollary}\label{angles}
\begin{enumerate}[label=\textup{(\alph*)},ref=\alph*]
\item\label{ang:gen} Let $M$ and $M'$ be non-zero closed subspaces
which are invariant under $T^2$ and such that $M\cap M'=\{0\}$ and
$M+M'$ is dense in $H$. Then $M+M'$ is not closed, and the Friedrichs
angle between $M$ and $M'$ is zero. Equivalently, there are unit
vectors $x_i\in M$ and $y_i\in M'$, $i\ge1$, with
$\norm{x_i-y_i}_H\to0$.
\item\label{ang:Ms} Let $M$ be a non-zero proper closed subspace of
$H$ which is invariant under $T^2$, let $M_s$, $s\in\C$, be the
subspaces of Corollary~\textup{\ref{continuum}}, and let
$M_\infty=\overline{TM}$.
For all $s\ne t$ in $\C\cup\{\infty\}$ we have $M_s\cap M_t=\{0\}$,
the sum $M_s+M_t$ is dense in $H$ and is not closed, and the
Friedrichs angle between $M_s$ and $M_t$ is zero.
\end{enumerate}
\end{corollary}

\begin{proof}
(\ref{ang:gen}) Suppose that $M+M'$ is closed. Then $M+M'=H$, and by
the closed graph theorem the projection $E$ onto $M$ along $M'$ is
bounded. It is an idempotent which commutes with $T^2$, because $M$
and $M'$ are invariant under $T^2$, and $E\ne0$, $E\ne I$ because $M$
and $M'$ are not zero. This contradicts Corollary~\ref{commcor}. Hence
$M+M'$ is not closed. If $c(M,M')<1$, the estimate
\[
 \norm{x+y}_H^2\ge(1-c(M,M'))\bigl(\norm x_H^2+\norm y_H^2\bigr)
 \qquad (x\in M,\ y\in M')
\]
would make the addition map from $M\oplus M'$ into $H$ bounded
below, hence its range would be closed. Thus $c(M,M')=1$.
Multiplying the second vector by a scalar of modulus one if
necessary, we find unit vectors $x_i\in M$ and $y_i\in M'$ with
$\ip{x_i}{y_i}\to1$, that is, with
$\norm{x_i-y_i}_H^2=2-2\Rea\ip{x_i}{y_i}\to0$. Conversely, the
existence of such vectors gives $c(M,M')=1$.

(\ref{ang:Ms}) For $s,t\in\C$ the first two properties are contained
in Corollary~\ref{continuum}. Let $s\in\C$ and $t=\infty$. If
$x\in M$ and $(I+sT)x\in\overline{TM}$, then
$x=(I+sT)x-sTx\in\overline{TM}$, and $x=0$ by~\eqref{MTM}. Thus
$M_s\cap M_\infty=\{0\}$. Moreover $M_s+M_\infty=M+\overline{TM}$,
which is dense. All the subspaces $M_s$, $s\in\C\cup\{\infty\}$, are
closed, non-zero and invariant under $T^2$, where we use that $T$ is
injective for $s=\infty$. So the remaining assertions follow
from~(\ref{ang:gen}).
\end{proof}

\subsection{The distance to the algebra of the square}\label{ss:distance}

By Corollary~\ref{commcor} the operator $T$ belongs to the bicommutant
of $T^2$. It does not belong to $\cW(T^2)$, since otherwise the
invariant subspaces of $T^2$ would be invariant under $T$. The pair
$(f,\lambda)$ of Theorem~\ref{squarethm} gives a quantitative form of
this fact.

\begin{theorem}\label{distance}
We have
\[
 \frac8{113(1+2^{-109})}\ \le\ \dist\bigl(T,\cW(T^2)\bigr)\ \le\ \norm T
 \ \le\ \frac8{113}+2^{-149}.
\]
\end{theorem}

\begin{proof}
Let $f$ and $\lambda$ be as in Theorem~\ref{squarethm}, and let
$\Phi(A)=\lambda(Af)$ for $A\in B(H)$. The functional $\Phi$ is
continuous for the weak operator topology, and
$\norm\Phi\le\norm f_H\norm\lambda\le1+2^{-109}$. By~\eqref{pair} it
vanishes on the polynomials in $T^2$, hence on $\cW(T^2)$, and
$\Phi(T)=8/113$. For every $A\in\cW(T^2)$,
\[
 \frac8{113}=|\Phi(T-A)|\le(1+2^{-109})\norm{T-A},
\]
which gives the first inequality. The second one holds because
$0\in\cW(T^2)$, and the third one is contained in~\eqref{normT1}.
\end{proof}

\begin{proof}[Proof of Theorem~\textup{\ref{thm:A}}]
Part~(\ref{A:comm}) is contained in Corollary~\ref{commcor} and
Theorem~\ref{commT}. Part~(\ref{A:even}) follows from
Corollaries~\ref{continuum} and~\ref{angles}.
Part~(\ref{A:cyclic}) is Proposition~\ref{polycyclic} and
Remark~\ref{noncyclic}. Part~(\ref{A:dist}) is Theorem~\ref{distance}.
\end{proof}

\section{The powers of the operators}\label{powers}

In this section we prove Theorem~\ref{thm:C}. We first recover $T^2$
as a limit, in the strong operator topology, of scalar multiples of
high powers of $T$ (Lemma~\ref{return}). Together with an
arithmetical property of the integers $d_n$ (Lemma~\ref{gcd}), this
determines the powers of $R_r(T)$ which belong to the weakly closed
algebra generated by a given power (Theorem~\ref{algebras}).

\subsection{A strong limit of powers}\label{ss:return}
Recall that $y_n(z)=(m_n/a_n)\,z^{d_{n-1}}$ and that
$\hT_n=\io_n(T_n)$. For $n\ge1$ let
\[
 \wh\Sigma_n=\io_n(Q_{m_n}-Q_0),
\]
where $Q_0$ and $Q_{m_n}$ are the projections of $\C^{d_n}$ onto the
blocks $0$ and $m_n$. By Lemma~\ref{iota}, $\wh\Sigma_n$ is a
self-adjoint contraction on $H$.

\begin{lemma}\label{return}
For every $n\ge2$,
\begin{equation}\label{returnest}
 \norm{y_n(T)-\hT_{n-1}\wh\Sigma_n}\le2C_{d_{n-1}}^{-50}.
\end{equation}
Moreover, as $n\to\infty$,
\begin{enumerate}[label=\textup{(\alph*)},ref=\alph*]
\item\label{ret:weak} $\wh\Sigma_n\to0$ in the weak operator topology
and $\wh\Sigma_n^{\,2}\to I$ in the strong operator topology;
\item\label{ret:norms} $y_n(T)\to0$ in the weak operator topology, and
$\norm{y_n(T)u}_H\to\norm{Tu}_H$ for every $u\in H$;
\item\label{ret:powers}
$y_n(T)^2=(m_n/a_n)^2\,T^{2d_{n-1}}\to T^2$ in the strong operator
topology.
\end{enumerate}
\end{lemma}

\begin{proof}
Use~\eqref{abbrev}. By~\eqref{global} and~\eqref{telescope},
\[
 \norm{y_n(T)-y_n(\hT_n)}=\frac ma\,\norm{T^d-\hT_n^{\,d}}
 \le\frac{2dm}{a}\,C_q^{-50}\le C_d^{-50}.
\]
The last inequality holds because
$(2dm/a)\,C_d^{50}=q\,C_d^{-14}\le C_q^{50}$. Next,
$y_n(\hT_n)=\io_n(y_n(T_n))$, and
$\io_n(x\Sigma)=\io_n(x)\,\io_n(\Sigma)=\hT_{n-1}\wh\Sigma_n$, because
$\io_n(I_D\otimes T_{n-1})=\io_{n-1}(T_{n-1})$ by Lemma~\ref{iota}.
Since $\io_n$ is isometric, the second estimate in~\eqref{close}
gives $\norm{y_n(\hT_n)-\hT_{n-1}\wh\Sigma_n}\le C_d^{-50}$. This
proves~\eqref{returnest}.

(\ref{ret:weak}) Let $u,u'\in\C^d$. Since $V_{n-1}u=V_nJ_nu$
and $\wh\Sigma_nV_n=V_n\Sigma$,
\[
 \ip{\wh\Sigma_nV_{n-1}u}{V_{n-1}u'}
 =\ip{(Q_m-Q_0)J_nu}{J_nu'}=\tfrac12\ip u{u'}-\tfrac12\ip u{u'}=0 ,
\]
and $(Q_m-Q_0)^2J_nu=(Q_m+Q_0)J_nu=J_nu$. Hence
$\ip{\wh\Sigma_nf}{g}=0$ and $\wh\Sigma_n^{\,2}f=f$ for all
$f,g\in H_{n-1}$. Every polynomial lies in $H_{n-1}$ for all large
$n$, and $\norm{\wh\Sigma_n}\le1$. The two assertions follow by
density.

(\ref{ret:norms}) and~(\ref{ret:powers}). The operators $\hT_{n-1}$
converge to $T$ in norm, and they commute with $\wh\Sigma_n$, because
$x$ commutes with $\Sigma$. By~\eqref{returnest},
\[
 \norm{y_n(T)-T\wh\Sigma_n}\to0,\qquad
 \norm{y_n(T)-\wh\Sigma_nT}\to0,\qquad
 \norm{y_n(T)^2-T^2\wh\Sigma_n^{\,2}}\to0 .
\]
Now $\ip{T\wh\Sigma_nf}{g}=\ip{\wh\Sigma_nf}{T^*g}\to0$ for all
$f,g\in H$, and
$\norm{\wh\Sigma_nTu}_H^2=\ip{\wh\Sigma_n^{\,2}Tu}{Tu}\to\norm{Tu}_H^2$
by~(\ref{ret:weak}). Finally $T^2\wh\Sigma_n^{\,2}\to T^2$ strongly,
again by~(\ref{ret:weak}).
\end{proof}

\subsection{An arithmetical lemma}
Write $d_n=2^{s_n}$. By~\eqref{recursion},
\begin{equation}\label{exponents}
 s_0=0,\qquad s_{n+1}=(s_n+1)\,\sigma_n,\qquad
 \text{where }\sigma_n=2^{2(s_n+1)}+1 .
\end{equation}
Indeed $a_{n+1}=2^{(s_n+1)d_n}$ and $m_{n+1}=2^{4(s_n+1)d_n^2}$, so
that $s_{n+1}=1+s_n+4(s_n+1)d_n^2=(s_n+1)(4d_n^2+1)$. For instance
$s_1=5$ and $s_2=6\cdot4097=24582$.

\begin{lemma}\label{gcd}
For every $n\ge1$,
\[
 \gcd(d_n-1,\,d_{n+1}-1,\,d_{n+2}-1)=1 .
\]
\end{lemma}

\begin{proof}
Since $\gcd(2^s-1,2^t-1)=2^{\gcd(s,t)}-1$, it suffices to prove that
$\gcd(s_n,s_{n+1},s_{n+2})=1$. The numbers $\sigma_n$ are odd, so
by~\eqref{exponents} the parities of $s_n$ and $s_{n+1}$ are
different.

We first show that $\sigma_n$ and $\sigma_{n+1}$ are coprime. Suppose
that a prime number divides $\sigma_i$. Modulo this prime we have
$2^{2(s_i+1)}\equiv-1$, so that the multiplicative order of $2$
divides $4(s_i+1)$ and does not divide $2(s_i+1)$. Hence the exact
power of $2$ which divides this order is $4$ times the exact power of
$2$ which divides $s_i+1$. Since $s_n+1$ and $s_{n+1}+1$ have
different parities, these powers are different for $i=n$ and
$i=n+1$. So no prime divides both $\sigma_n$ and $\sigma_{n+1}$.

Now let $t$ be a common divisor of $s_n$, $s_{n+1}$ and $s_{n+2}$.
Then $t$ is coprime to $s_n+1$ and divides
$s_{n+1}=(s_n+1)\sigma_n$, so $t$ divides $\sigma_n$. In the same way
$t$ is coprime to $s_{n+1}+1$ and divides $s_{n+2}$, so $t$ divides
$\sigma_{n+1}$. Therefore $t=1$.
\end{proof}

\subsection{The algebras generated by the powers}

\begin{theorem}\label{algebras}
Let $r\ge1$ and $k\ge1$ be integers, let $R=R_r(T)$ and let
$g=\gcd(k,2r)$. Then $R^j\in\cW(R^k)$ for every integer $j\ge2r$
which is divisible by $g$.
\end{theorem}

\begin{proof}
By~\eqref{Rrpowers}, $R^{2r}=(T^2)^{(r)}$ and
$R^{2rd_{n-1}}=(T^{2d_{n-1}})^{(r)}$. Hence
Lemma~\ref{return}(\ref{ret:powers}) gives, for every $j\ge2r$,
\begin{equation}\label{shiftexp}
 \Bigl(\frac{m_n}{a_n}\Bigr)^2R^{\,j+2r(d_{n-1}-1)}
 =R^{\,j-2r}\Bigl(\Bigl(\frac{m_n}{a_n}\Bigr)^2
 T^{\,2d_{n-1}}\Bigr)^{(r)}\longrightarrow R^{\,j-2r}(T^2)^{(r)}=R^j
\end{equation}
in the strong operator topology, as $n\to\infty$.

Let $\mathcal E$ be the set of the residues $t\in\Z/k\Z$ with the
following property: $R^j\in\cW(R^k)$ for \emph{every} $j\ge2r$ which
is congruent to $t$ modulo $k$. Clearly $0\in\mathcal E$. Suppose
that a residue $c$ is equal to $2r(d_{n-1}-1)$ modulo $k$ for
infinitely many $n$, and let $t\in\mathcal E$. If $j\ge2r$ is
congruent to $t-c$, then the operators on the left
of~\eqref{shiftexp} belong to $\cW(R^k)$ for these $n$, because their
exponents are at least $2r$ and congruent to $t$. Since $\cW(R^k)$ is
weakly closed, $R^j\in\cW(R^k)$. Thus $t-c\in\mathcal E$.

Let $\mathcal C$ be the set of the residues $c$ which occur
infinitely often in this way. In the finite group $\Z/k\Z$ the set
$\mathcal E$ contains $0$ and is stable under the subtraction of
elements of $\mathcal C$, so it contains the subgroup generated by
$\mathcal C$. There is $n_0\ge1$ such that the residue of
$2r(d_n-1)$ belongs to $\mathcal C$ for all $n\ge n_0$. By
Lemma~\ref{gcd} there are integers $c_0,c_1,c_2$ with
$\sum_ic_i(d_{n_0+i}-1)=1$. Hence the subgroup generated by
$\mathcal C$ contains the residue of $2r$, and $\mathcal E$ contains
all the multiples of this residue. These are the residues of the
multiples of $g$, and an integer $j$ is divisible by $g$ if and only
if its residue is of this form.
\end{proof}

\begin{corollary}\label{powerscor}
\begin{enumerate}[label=\textup{(\alph*)},ref=\alph*]
\item\label{pc:R} Let $r\ge1$ and $k\ge1$. The operator $R_r(T)^k$ is
transitive if and only if $\gcd(k,2r)=1$.
\item\label{pc:T} Let $k\ge1$. If $k$ is odd, then $T^k$ is
transitive. If $k$ is even, then $\cW(T^k)=\cW(T^2)$ and
$\Lat T^k=\Lat T^2$.
\item\label{pc:comm} $\{T^k\}'=\{T\}'$ for every $k\ge1$.
\end{enumerate}
\end{corollary}

\begin{proof}
(\ref{pc:R}) Let $R=R_r(T)$, and suppose first that
$\gcd(k,2r)=1$. By Theorem~\ref{algebras}, $R^j\in\cW(R^k)$ for every
$j\ge2r$. Let $\mathcal M$ be a closed subspace of $H^{(r)}$ which is
invariant under $R^k$ and contains a non-zero vector $f$. Then
$\mathcal M$ is invariant under $\cW(R^k)$, so that it contains
$R^j(R^{2r}f)$ for all $j\ge0$. The operator $R$ is injective, because
$T$ is, and every non-zero vector is cyclic for $R$, by
Theorem~\ref{transitivethm}. Hence $\mathcal M=H^{(r)}$.

Next, suppose that $t=\gcd(k,r)>1$. By~\eqref{Rr}, the operator $R^k$
maps the coordinate $i$ to the coordinate $i-k$ modulo $r$, and
$i-k\equiv i$ modulo $t$. Hence the subspace of the vectors
$(u_i)_{i<r}$ with $u_i=0$ for all $i$ which are not divisible by $t$
is invariant under $R^k$. It is closed, non-zero and proper.

It remains to consider the case where $k$ is even and $r$ is odd. Let
$M$ be a non-zero proper closed subspace of $H$ which is invariant
under $T^2$, and let $M'=\overline{TM}$. Then $TM\subseteq M'$ and
$TM'\subseteq M$. Let $\mathcal M$ be the subspace of the vectors
$(u_i)_{i<r}$ with $u_i\in M$ for even $i$ and $u_i\in M'$ for odd
$i$. By~\eqref{Rrpowers},
\[
 R^2(u_0,\dots,u_{r-1})=(u_2,\dots,u_{r-1},Tu_0,Tu_1)
\]
if $r\ge3$, and $R^2=T^2$ if $r=1$. Since $r$ is odd, $Tu_0\in M'$
stands in an odd place and $Tu_1\in M$ in an even place. Hence
$\mathcal M$ is a non-zero proper closed subspace which is invariant
under $R^2$, and therefore under $R^k$.

(\ref{pc:T}) The first assertion is the case $r=1$
of~(\ref{pc:R}). Let $k$ be even. By Theorem~\ref{algebras} with
$r=1$ we have $T^2\in\cW(T^k)$, so that
$\cW(T^2)\subseteq\cW(T^k)$. The opposite inclusion is clear, and the
two operators have the same invariant subspaces because a closed
subspace is invariant under an operator if and only if it is
invariant under the weakly closed unital algebra which the operator
generates.

(\ref{pc:comm}) Let $B$ be an operator which commutes with $T^k$. The
commutant of $B$ is weakly closed, so that $B$ commutes with
$\cW(T^k)$. By Theorem~\ref{algebras} with $r=1$ and $j=2$, this
algebra contains $T^2$, whether $k$ is even or odd. Hence $B$ commutes
with $T^2$, and then with $T$ by Corollary~\ref{commcor}.
\end{proof}

If $k\ge3$ is odd, Theorem~\ref{algebras} shows more precisely that
$\cW(T^k)$ is the closure, in the weak operator topology, of the
algebra of the polynomials in $T$ without linear term. In particular
this algebra is the same for all odd $k\ge3$.

\begin{proof}[Proof of Theorem~\textup{\ref{thm:C}}]
Part~(\ref{C:T}) is contained in
Corollary~\ref{powerscor}(\ref{pc:T}) and~(\ref{pc:comm}), together
with Theorem~\ref{squarethm}, which shows that $T^2$ is intransitive.
Part~(\ref{C:Rr}) follows from Proposition~\ref{secondop} and
Corollary~\ref{powerscor}(\ref{pc:R}), and part~(\ref{C:roots}) is
Corollary~\ref{noroot}.
\end{proof}

\section{Complements}\label{complements}

This section contains some further properties of the two examples.
They are not used in the proofs of Theorems~\ref{thm:main},
\ref{thm:A} and~\ref{thm:C}.

\subsection{The commutant of \texorpdfstring{$R_r(T)$}{Rr(T)} and the square of the second operator}\label{ss:commR}

\begin{proposition}\label{commRr}
Let $r\ge1$ and let $R=R_r(T)$. Then
\[
 \{R\}'=\Bigl\{\sum_{k=0}^{r-1}B_k^{(r)}R^k:\
 B_0,\dots,B_{r-1}\in\cW(T)\Bigr\}=\cW(R),
\]
and this algebra is a maximal commutative subalgebra of
$B(H^{(r)})$. In particular
$\{A_T\}'=\{B_0^{(2)}+B_1^{(2)}A_T:\ B_0,B_1\in\cW(T)\}=\cW(A_T)$.
\end{proposition}

\begin{proof}
If $B$ commutes with $T$, then $B^{(r)}$ commutes with $R$,
by~\eqref{Rr}. Hence the operators $\sum_kB_k^{(r)}R^k$ commute with
$R$. Conversely, let $X$ be an operator on $H^{(r)}$ which commutes
with $R$, and let $(X_{ij})_{i,j<r}$ be its matrix. Since $X$
commutes with $R^r=T^{(r)}$, every entry $X_{ij}$ commutes with $T$,
and so it belongs to $\cW(T)$ by Theorem~\ref{commT}. For $u\in H$ let
$\epsilon(u)=(0,\dots,0,u)\in H^{(r)}$. By~\eqref{Rrpowers}, for
$0\le\sigma<r$ the vector $R^\sigma\epsilon(u)$ has the coordinate
$u$ in the place $r-1-\sigma$ and zero elsewhere. Hence
\[
 X\epsilon(u)=\sum_{k<r}R^{\,r-1-k}\epsilon(X_{k,r-1}u)
 =Y\epsilon(u),\qquad\text{where }
 Y=\sum_{k<r}X_{k,r-1}^{(r)}\,R^{\,r-1-k}.
\]
The operators $X$ and $Y$ commute with $R$ and coincide on the
vectors $\epsilon(u)$. So they coincide on the vectors
$R^\sigma\epsilon(u)$, $0\le\sigma<r$, which span $H^{(r)}$. Thus
$X=Y$. This proves the first identity.

Let $B\in\cW(T)$. By Theorem~\ref{commT} there are polynomials $p_n$
such that $p_n(T)\to B$ strongly. Then
$p_n(R^r)=p_n(T)^{(r)}\to B^{(r)}$ strongly, so that
$B^{(r)}\in\cW(R)$. As $\cW(R)$ is an algebra which contains $R$, it
contains $\{R\}'$, and the opposite inclusion always holds. The
algebra $\cW(R)$ is commutative. As in the proof of
Theorem~\ref{commT}, it follows that $\{R\}'=\{R\}''$ is a maximal
commutative subalgebra.
\end{proof}

The squares of the two examples behave very differently. By
Corollary~\ref{commcor} the operator $T^2$ commutes with no
non-trivial idempotent and has exactly two bounded square roots. By
Corollary~\ref{angles}, the sum of two closed invariant subspaces of
$T^2$ with zero intersection and dense sum is never closed. The
situation for $A_T^2=T\oplus T$ is as follows.

\begin{proposition}\label{squareAT}
\begin{enumerate}[label=\textup{(\alph*)},ref=\alph*]
\item\label{sq:red} The closed subspaces of $H\oplus H$ which reduce
$A_T^2$ are $\{0\}$, $H\oplus H$ and the subspaces
\[
 \{(\alpha u,\beta u):u\in H\},\qquad
 (\alpha,\beta)\in\C^2\setminus\{(0,0)\}.
\]
The restriction of $A_T^2$ to each of the latter is unitarily
equivalent to $T$, and the sum of any two distinct ones is
$H\oplus H$.
\item\label{sq:roots} A bounded operator $X$ on $H\oplus H$ satisfies
$X^2=A_T^2$ if and only if
\[
 X=\begin{pmatrix}A&B\\ C&-A\end{pmatrix}
 \qquad\text{with }A,B,C\in\cW(T)\text{ and }A^2+BC=T .
\]
\end{enumerate}
\end{proposition}

For instance, in~(\ref{sq:roots}) one can take an arbitrary
$A\in\cW(T)$ and an arbitrary invertible $B\in\cW(T)$, and
$C=B^{-1}(T-A^2)$.

\begin{proof}
(\ref{sq:red}) Let $\Pi=(\Pi_{ij})_{i,j<2}$ be the orthogonal
projection onto a reducing subspace of $A_T^2=T\oplus T$. The entries
$\Pi_{ij}$ commute with $T$, and so do their adjoints
$\Pi_{ij}^*=\Pi_{ji}$. Now an operator $Y$ which commutes with $T$ and
with $T^*$ is a multiple of the identity. Indeed, the self-adjoint
operators $Y+Y^*$ and $i(Y-Y^*)$ commute with $T$, and so do their
spectral projections. The ranges of these projections are invariant
under $T$, so that each of them is $0$ or $I$. Thus $\Pi$ is a
$2\times2$ matrix of scalars, and this matrix is an orthogonal
projection of $\C^2$. If its rank is one and its range is spanned by
$(\alpha,\beta)$, then the range of $\Pi$ is
$\{(\alpha u,\beta u):u\in H\}$. Conversely these subspaces reduce
$T\oplus T$, and the map
$u\mapsto(|\alpha|^2+|\beta|^2)^{-1/2}(\alpha u,\beta u)$ is an
isometry of $H$ onto such a subspace which intertwines $T$ and
$T\oplus T$. Two distinct subspaces of this kind correspond to
linearly independent vectors of $\C^2$, and so their sum is
$H\oplus H$.

(\ref{sq:roots}) Let $X^2=A_T^2=T^{(2)}$. Then $X$ commutes with
$T^{(2)}$, so that its entries belong to $\{T\}'=\cW(T)$ and commute
with one another. Write $X$ as a matrix with the rows $(A,B)$ and
$(C,D)$. The identity $X^2=T^{(2)}$ means that
\[
 A^2+BC=T=D^2+BC,\qquad (A+D)B=0,\qquad (A+D)C=0 .
\]
The algebra $\cW(T)$ has no zero divisors, by Theorem~\ref{commT}. If
$A+D\ne0$, then $B=C=0$ and $A^2=T$, which contradicts
Corollary~\ref{noroot}. Hence $D=-A$, and the conditions reduce to
$A^2+BC=T$. The converse is clear.
\end{proof}

\subsection{The invariant subspaces of \texorpdfstring{$T^2$}{T2} and a question}\label{ss:lattice}
In this subsection we write $S=T^2$. By
Theorem~\ref{thm:C}(\ref{C:T}), $\Lat S$ is also the lattice of the
invariant subspaces of every even power of $T$. For the second
example the restriction of the square to either of its two coordinate
subspaces is unitarily equivalent to $T$, and is therefore
transitive. For the first example we do not know whether such a
restriction exists.

\begin{question}\label{q:lattice}
Describe $\Lat T^2$. For instance, is there a non-zero proper closed
subspace $M\in\Lat T^2$ such that the restriction of $T^2$ to $M$ is
transitive?
\end{question}

The restriction of $S$ to $M$ is transitive if and only if $M$ is a
minimal element of the set of the non-zero elements of $\Lat S$. The
next proposition contains what we know about the elements of
$\Lat S$.

\begin{proposition}\label{lattice}
Let $M$ be a non-zero proper closed subspace of $H$ which is invariant
under $S=T^2$.
\begin{enumerate}[label=\textup{(\alph*)},ref=\alph*]
\item\label{la:dim} $M$ has infinite dimension and infinite
codimension.
\item\label{la:B} The only operator $B\in\{T\}'$ such that
$BM\subseteq M$ and $TBM\subseteq M$ is $B=0$.
\item\label{la:range} $\overline{S^jM}=\overline{SM}$ for every
$j\ge1$. Consequently $\overline{SM}$ is a non-zero element of
$\Lat S$ on which $S$ has dense range.
\item\label{la:germs} Let $h$ be a function which is holomorphic in a
neighbourhood of $0$, and let $M_h=(I+T\,h(S))M$. Then $M_h$ is a
non-zero proper element of $\Lat S$, and the restriction of $S$ to
$M_h$ is similar to the restriction of $S$ to $M$. If $g\ne h$ is
another such function, then $M_g\cap M_h=\{0\}$ and $M_g+M_h$ is dense
in $H$. Moreover $M_h\cap\overline{TM}=\{0\}$.
\item\label{la:f} If $M$ is the closed linear span of the vectors
$S^jf$, $j\ge0$, where $f$ is the vector of
Theorem~\textup{\ref{squarethm}}, then $\overline{SM}=M$.
\end{enumerate}
\end{proposition}

For a constant function $h=s$ the subspace $M_h$ is the subspace $M_s$
of Corollary~\ref{continuum}. By
Corollary~\ref{angles}(\ref{ang:gen}), the sums $M_g+M_h$
in~(\ref{la:germs}) are not closed, and the Friedrichs angle between
$M_g$ and $M_h$ is zero.

\begin{proof}
(\ref{la:dim}) The operator $S$ is injective and quasinilpotent. If
$M$ had finite dimension, the restriction of $S$ to $M$ would be
nilpotent and injective, which is impossible. If $M$ had finite
codimension, the operator induced by $S$ on $H/M$ would be
quasinilpotent, hence nilpotent, so that $S^kH\subseteq M$ for some
$k$. This is impossible, because $S^k$ has dense range and $M\ne H$.

(\ref{la:B}) We have $TBM\subseteq M\cap TM$, and this is $\{0\}$
by~\eqref{MTM}. Since $T$ is injective, $M$ is contained in the kernel
of $B$. Hence $B=0$ by Theorem~\ref{commT}.

(\ref{la:range}) By Lemma~\ref{return}(\ref{ret:powers}), for every
$x\in H$ the vectors $(m_n/a_n)^2S^{d_{n-1}}x$ converge to $Sx$. If
$x\in M$ and $d_{n-1}\ge j$, these vectors belong to $S^jM$. Hence
$SM\subseteq\overline{S^jM}$, and the inclusion
$\overline{S^jM}\subseteq\overline{SM}$ is clear. In particular the
closure of $S\,\overline{SM}$ is $\overline{S^2M}=\overline{SM}$.

(\ref{la:germs}) The Taylor series of $h$ at $0$ converges in norm
at $S$, because $S$ is quasinilpotent. Its sum $h(S)$ commutes with
$T$ and maps $M$ into $M$. The operator $T\,h(S)$ is quasinilpotent,
so that $I+T\,h(S)$ is invertible, and it commutes with $S$. Hence
$M_h$ is a non-zero proper element of $\Lat S$, and $I+T\,h(S)$
implements a similarity between the two restrictions of $S$.

Let $g\ne h$, and write $g(z)-h(z)=z^k\varphi(z)$ with
$\varphi(0)\ne0$. Then $\varphi(S)$ is invertible, and
$\varphi(S)M=M$ because $\varphi(S)$ and its inverse map $M$ into
$M$. Let $x,y\in M$ with $(I+T\,h(S))x=(I+T\,g(S))y$. Then
$x-y=T(g(S)y-h(S)x)$ belongs to $M\cap TM$, so that $x=y$
by~\eqref{MTM}, and then $TS^k\varphi(S)x=0$. This operator is
injective, so $x=0$. Thus $M_g\cap M_h=\{0\}$.

Let $\mathcal N$ be the closure of $M_g+M_h$, and let
$L=\overline{S^kM}$, which is a non-zero closed subspace of $M$,
invariant under $S$. For $x\in M$ the vector
$(I+T\,g(S))x-(I+T\,h(S))x=TS^k\varphi(S)x$ belongs to $\mathcal N$.
Since $\varphi(S)M=M$, the subspace $\mathcal N$ contains $TS^kM$,
hence $TL$. For $x\in L$ we have $x+T\,h(S)x\in M_h$ and
$T\,h(S)x\in TL$, so that $x\in\mathcal N$. Thus $\mathcal N$
contains $L+TL$. The closure of $L+TL$ is a non-zero closed subspace
which is invariant under $T$, so that it is equal to $H$. Finally, if
$x\in M$ and $(I+T\,h(S))x\in\overline{TM}$, then
$x\in M\cap\overline{TM}$, and $x=0$ by~\eqref{MTM}.

(\ref{la:f}) We use the notation of the proof of
Theorem~\ref{squarethm}. The polynomial $u_1=f_1/z^2$ belongs to
$H_1$ and vanishes at $0$. So the pair $(u_1,0)$ is admissible, and
Proposition~\ref{limitpair} shows that the polynomials $u_n$, defined
by $u_n=\wh{u_{n-1}}$ for $n\ge2$, converge in $H$ to a vector $u$.
The extension~\eqref{lift} of a polynomial is its product by the
polynomial $\vartheta$ of the corresponding level. Hence
$f_n=z^2u_n=Su_n$ for every $n\ge1$, and $f=Su$ in the limit. Let
$M_u$ be the closed linear span of the vectors $S^ju$, $j\ge0$. Then
$M=\overline{SM_u}$, and the proof of~(\ref{la:range}), which does not
use that the subspace is proper, gives
$\overline{SM}=\overline{S^2M_u}=\overline{SM_u}=M$.
\end{proof}

Suppose now that $M$ is a minimal non-zero element of $\Lat S$, that
is, that the restriction of $S$ to $M$ is transitive. Then
$\overline{SM}=M$ by Proposition~\ref{lattice}(\ref{la:range}). The
subspace $\overline{TM}$ is minimal as well. Indeed, let $L\ne\{0\}$
be a closed subspace of $\overline{TM}$ which is invariant under $S$.
Then $\overline{TL}$ is a non-zero closed subspace of
$\overline{SM}=M$ which is invariant under $S$, so that
$\overline{TL}=M$, and therefore
$\overline{TM}=\overline{SL}\subseteq L$. By
Proposition~\ref{lattice}(\ref{la:germs}), the subspaces $M_h$ are
minimal too. Thus a positive answer to the second part of
Question~\ref{q:lattice} would provide a family of minimal invariant
subspaces of $T^2$, indexed by the germs of holomorphic functions at
$0$, any two of which have zero intersection.

The last result of this subsection concerns the operators which
intertwine two restrictions of $S$.

\begin{proposition}\label{intertwiners}
Let $M$ and $M'$ be non-zero closed subspaces of $H$ which are
invariant under $S=T^2$; the cases $M=H$ and $M'=H$ are allowed. Let
$C:M\to M'$ be a bounded operator such that $CSx=SCx$ for every
$x\in M$. Then
\begin{equation}\label{essineq}
 \norm{TCx}_H\le\norm C_{\mathrm e}\,\norm{Tx}_H\qquad(x\in M),
\end{equation}
where
$\norm C_{\mathrm e}=\inf\{\norm{C-K}:K:M\to M'\text{ compact}\}$
is the essential norm of $C$. In particular $C=0$ if $C$ is compact.
If $\overline{SM}=M$, then $\norm C_{\mathrm e}=\norm C$.
\end{proposition}

For $M=M'=H$ we obtain that $\norm B_{\mathrm e}=\norm B$ for every
operator $B$ which commutes with $T$. In particular no non-zero
compact operator commutes with $T^2$.

\begin{proof}
Let $n\ge2$. Since $d_{n-1}$ is even, the operator $y_n(T)$ is a
multiple of a power of $S$. Hence it maps $M$ into $M$ and $M'$ into
$M'$, and $y_n(T)Cx=Cy_n(T)x$ for $x\in M$. Let $K:M\to M'$ be
compact. Then
\[
 \norm{y_n(T)Cx}_H\le\norm{C-K}\,\norm{y_n(T)x}_H+\norm{Ky_n(T)x}_H .
\]
By Lemma~\ref{return}(\ref{ret:norms}), the vectors $y_n(T)x$ tend to
zero weakly, so that $\norm{Ky_n(T)x}_H\to0$, and
$\norm{y_n(T)v}_H\to\norm{Tv}_H$ for $v=x$ and for $v=Cx$. Letting
$n\to\infty$ we obtain $\norm{TCx}_H\le\norm{C-K}\,\norm{Tx}_H$. This
proves~\eqref{essineq}. If $C$ is compact, then $TCx=0$ for all
$x\in M$, and $C=0$ because $T$ is injective.

By~\eqref{essineq}, the map $Tx\mapsto TCx$ is well defined on $TM$,
and it extends to a bounded operator $C^\sharp$ from $\overline{TM}$
into $\overline{TM'}$ with $\norm{C^\sharp}\le\norm C_{\mathrm e}$.
The subspaces $\overline{TM}$ and $\overline{TM'}$ are non-zero and
invariant under $S$, and $C^\sharp$ intertwines the restrictions of
$S$. Applying~\eqref{essineq} to $C^\sharp$ and to the vector $Tx$,
where $x\in M$, we get
\[
 \norm{CSx}_H=\norm{TC^\sharp Tx}_H
 \le\norm{C^\sharp}_{\mathrm e}\,\norm{Sx}_H
 \le\norm C_{\mathrm e}\,\norm{Sx}_H .
\]
If $SM$ is dense in $M$, this gives
$\norm C\le\norm C_{\mathrm e}$.
\end{proof}

\subsection{Sharper numerical estimates}\label{ss:sharp}
The bounds $2^{-149}$ and $2^{-109}$ in Lemma~\ref{levelone} and in
Theorems~\ref{squarethm} and~\ref{distance} come from the general
estimates, applied at the transition from the first level to the
second one. A direct analysis of this transition gives much more.

\begin{proposition}\label{sharp}
Let $c=8/113$. Then
\[
 0<\norm T-c<2^{-48490},\qquad
 \frac c{1+2^{-48000}}\le\dist\bigl(T,\cW(T^2)\bigr)\le\norm T .
\]
More precisely, there are a vector $f\in H$ and a bounded linear
functional $\lambda$ on $H$ such that $\lambda(T^{2j}f)=0$ for every
$j\ge0$, $\lambda(Tf)=c$ and
$\norm f_H\,\norm\lambda\le1+2^{-48000}$.
\end{proposition}

In particular $0\le\norm T-\dist(T,\cW(T^2))<2^{-48000}$. We do not
know whether $\dist(T,\cW(T^2))=\norm T$.

\begin{proof}
Throughout the proof we use the abbreviations~\eqref{abbrev} for
$n=2$. Thus $d=32$, $a=2^{192}$, $m=2^{24576}$, $q=d_2$ and
$w=w_2=mz^{32}$. We write $g_i$, $0\le i<32$, for the polynomials of
Lemma~\ref{levelone}, which form an orthonormal basis of $H_1$, and
$g^{(2)}_k$, $0\le k<D$, for the polynomials~\eqref{gj} at the level
$2$. Recall from~\eqref{g1} and~\eqref{T1} that
\begin{equation}\label{zg16}
 z\,g_{16}=c\,g_{17}
\end{equation}
as polynomials, and that $\kappa_1\le2^{127}$ by~\eqref{normT1}.

\smallskip\noindent\emph{Step 1. The norm of $T$ is larger than $c$.}
By Lemma~\ref{isometries}, the polynomials $b_2g_{16}$, $b_2g_{17}$
and $g_{31}$ are unit vectors of $H$, and $b_2g_{16}$ is orthogonal
to $g_{31}$. By~\eqref{zg16}, $T(b_2g_{16})=c\,b_2g_{17}$. Next,
$g_{31}=\sqrt2\,\tau_{31}16^{31}z^{31}$ by~\eqref{g1}, and
$mz^{32}=w=F_{2,1,0}-(1-1/m)\,az\,b_2$ by~\eqref{factors}. Moreover
$16\sqrt2\,z=g_1/\tau_1+g_{17}/\tau_{17}$ by~\eqref{g1}. Hence
\[
 Tg_{31}=\frac{\sqrt2\,\tau_{31}16^{31}}{m}
 \Bigl(F_{2,1,0}-\Bigl(1-\frac1m\Bigr)\frac{a}{16\sqrt2}\,
 b_2\Bigl(\frac{g_1}{\tau_1}+\frac{g_{17}}{\tau_{17}}\Bigr)\Bigr).
\]
The polynomials $F_{2,1,0}$, $b_2g_1$ and $b_2g_{17}$ are orthonormal,
again by Lemma~\ref{isometries}. Therefore
\[
 \ip{Tg_{31}}{b_2g_{17}}
 =-\Bigl(1-\frac1m\Bigr)\frac am\,\frac{16^{30}\tau_{31}}{\tau_{17}}
 \ne0 .
\]
Bessel's inequality for the vector $T^*(b_2g_{17})$ and the
orthonormal vectors $b_2g_{16}$ and $g_{31}$ gives
\[
 \norm T^2\ge\norm{T^*(b_2g_{17})}_H^2
 \ge c^2+\bigl|\ip{Tg_{31}}{b_2g_{17}}\bigr|^2>c^2 .
\]

\smallskip\noindent\emph{Step 2. A sharper bound for $T_2-x$.} We
claim that
\begin{equation}\label{sharpclose}
 \norm{T_2-x}\le\delta:=2^{129}\,\frac am=2^{-24255},
\end{equation}
where $x=I_D\otimes T_1$. By~\eqref{ZY} we have
$Z-X=m^{-1}N_D\otimes E$, and $E^2=0$. Hence
$Z(Z-X)(R\otimes I_d)=m^{-1}N_DR\otimes N_dE$, and~\eqref{Tminusx}
gives
\[
 m\,(Z\tP-\tP X)=N_D\otimes E+a\,N_DR\otimes N_dE .
\]
We multiply this on the left by $P^{-1}$ and use the formula
in~\eqref{PPt}. Since $N_d^{\,d}=0$, we obtain
\[
 m\,P^{-1}(Z\tP-\tP X)=N_D\otimes E
 +\sum_{i=1}^{d-1}(-a)^i\,R^{i-1}(RN_D-N_DR)\otimes N_d^{\,i}E .
\]
By~\eqref{NRRN}, the matrix $RN_D-N_DR$ is diagonal, its entries have
modulus at most $1$, and it differs from $e_0e_0^*-e_me_m^*$ by a
matrix of norm $1/m$. Since $Re_0=Re_m=0$, it follows that
$\norm{R^{i-1}(RN_D-N_DR)}\le1/m$ for $i\ge2$. Therefore
\[
 \norm{P^{-1}(Z\tP-\tP X)}\le\frac1m\Bigl(1+a+\frac{2a^{d-1}}m\Bigr)
 \le\frac{2a}m .
\]
Now $\tP^{-1}=(P^{-1}\tP)^{-1}P^{-1}$ and
$\norm{(P^{-1}\tP)^{-1}}\le4/3$ by~\eqref{PPt}, and
$\norm U\,\norm{U^{-1}}=\kappa_1$. So~\eqref{Tminusx} gives
$\norm{T_2-x}\le\tfrac83\,\kappa_1\,a/m\le\delta$.

\smallskip\noindent\emph{Step 3. The upper bound for the norm.} Let
$\mathcal K$ be the subspace of the vectors $v\in\C^q$ all of whose
blocks are multiples of $e_{16}\in\C^{32}$. For $0\le k<D$ we have
$V_2[e_{16}]_k=g^{(2)}_kg_{16}$, and
$z\,g^{(2)}_kg_{16}=c\,g^{(2)}_kg_{17}$ by~\eqref{zg16}. This is a
polynomial of degree less than $q$, so that
$T_2[e_{16}]_k=c\,[e_{17}]_k=x[e_{16}]_k$. Thus $T_2$ and $x$ coincide
on $\mathcal K$. By~\eqref{T1}, the vectors $xv$ with
$v\in\mathcal K$ are orthogonal to the vectors $xv'$ with
$v'\in\mathcal K^\perp$, and $\norm{xv'}_2\le\norm{v'}_2/15$ for
$v'\in\mathcal K^\perp$, because the weights
$\tau_i/(16\tau_{i+1})$ with $i\ne16$ are at most
$129/(128\cdot16)<1/15$.

Let $v\in\C^q$ be a unit vector, and let $t$ be the norm of its
component $v'$ in $\mathcal K^\perp$. Then
$\norm{xv}_2^2\le c^2(1-t^2)+t^2/225$, $\norm{xv}_2\le c$ and
$T_2v=xv+(T_2-x)v'$. By~\eqref{sharpclose},
\[
 \norm{T_2v}_2^2\le\norm{xv}_2^2+2c\,\delta t+\delta^2t^2
 \le c^2-\Bigl(c^2-\frac1{225}-\delta^2\Bigr)t^2+2c\,\delta t
 \le c^2+2^{11}c^2\delta^2 .
\]
For the last inequality we maximise over $t$ and use that
$c^2-1/225-\delta^2>2^{-11}$. Hence
$\norm{T_2}\le c+2^{10}c\,\delta^2<c+2^{-48503}$.
By~\eqref{global},
$\norm T\le\norm{T_2}+2C_{d_2}^{-50}<c+2^{-48490}$.

\smallskip\noindent\emph{Step 4. A pair at the second level.} Let
$f_1=g_{16}$ and $G_1$ be the polynomials of the proof of
Theorem~\ref{squarethm}. Thus $f_1$ and $G_1$ are even,
$\lambda_{G_1}=\ip{\cdot}{g_{17}}$ on $H_1$ and
$\co{30}(G_1f_1)=c$. Put
\[
 f_2=\sqrt2\,(1-w^m)\,w^{m-1}f_1,\qquad
 G_2=\frac{z^{md}\,G_1}{\sqrt2\,m^{m-1}} .
\]
Both polynomials are even, they vanish at $0$, and their degrees are
less than $q$. So $(f_2,G_2)$ is an admissible pair in $H_2$, in the
sense of Section~\ref{ss:limitpair}. Since
$G_2f_2=z^{(2m-1)d}(1-w^m)\,G_1f_1$ and $q-2-(2m-1)d=30$, we have
\begin{equation}\label{sharpodd}
 \co{q-2}(G_2f_2)=\co{30}(G_1f_1)=c .
\end{equation}

We claim that $\norm{\lambda_{G_2}}=1$. Let
$v=\sum_{k<D}g^{(2)}_kp_k$ with $p_k\in H_1$. Then
$\lambda_{G_2}(v)=\co{q-1}(G_2v)
=\co{md-1}(G_1v)/(\sqrt2\,m^{m-1})$. The polynomial $G_1$ is
divisible by $z^{14}$, and $\deg(G_1p_k)\le61$. By~\eqref{gj}, the
polynomial $G_1v$ is a combination of the polynomials
$w^kG_1p_k$ with $k<m$, whose exponents lie between $kd+14$ and
$kd+61$, of the polynomials $z\,w^{k-1}G_1p_k$ with $1\le k<m$, whose
exponents lie between $(k-1)d+15$ and $(k-1)d+62$, and of polynomials
which are divisible by $w^mz^{14}$. Since $md-1=(m-1)d+31$ and
$d=32$, the exponent $md-1$ occurs only in $w^{m-1}G_1p_{m-1}$, with
the coefficient $\sqrt2$. Hence
\[
 \lambda_{G_2}(v)=\co{31}(G_1p_{m-1})=\lambda_{G_1}(p_{m-1})
 =\ip{p_{m-1}}{g_{17}} ,
\]
which proves the claim, because
$\norm v_H^2=\sum_k\norm{p_k}_H^2$.

Next we estimate the norm of $f_2$. Let $\xi=[e_{16}]_{m-1}$. By the
proof of Proposition~\ref{factorisation}, for $v\in\C^q$ the
polynomial $V_2v$ is congruent, modulo $z^q$, to the product of
$\sqrt2\,(1-w^m)$ and of the polynomial whose vector of coefficients
in the basis~\eqref{wbasis} is $\tP Uv$. The vector of the
coefficients of $w^{m-1}f_1$ in this basis is $U\xi$, and the product
$\sqrt2\,(1-w^m)\,w^{m-1}f_1=f_2$ has degree less than $q$. Hence
$V_2^*f_2=U^{-1}\tP^{-1}U\xi$. By~\eqref{PtP} and~\eqref{ZY}, and
since $r_{m-1}=1/m$,
\[
 (\tP-I_q)\,U\xi=\frac am\,Z\,[A_1e_{16}]_{m-2}
 =\frac am\,\eta,\qquad\text{where }\eta=[N_dA_1e_{16}]_{m-2} .
\]
Here we used that $EA_1e_{16}=0$, because the polynomial $f_1$ has
degree $16<31$. Thus
\[
 V_2^*f_2-\xi=-\frac am\,U^{-1}\tP^{-1}\eta .
\]
The matrix $\tP$ maps the sum of the blocks $0,\dots,m-2$ into
itself, because $R$ lowers the index of a block by one and $Z$ raises
it by at most one. So does $\tP^{-1}$, and $U$ is block diagonal.
Hence $V_2^*f_2-\xi$ is orthogonal to $\xi$. Moreover
$R^ie_{m-2}=\alpha_{m-2}\cdots\alpha_{m-1-i}\,e_{m-2-i}$ and
$\alpha_{m-l}=l/m\le d/m$ for $l\le d$, so that the formula
in~\eqref{PPt} gives
$\norm{P^{-1}\eta}_2\le\sum_{i<d}(ad/m)^i\norm\eta_2\le2\norm\eta_2$.
Since $\norm\eta_2\le\norm{A_1}$, we obtain
\[
 \norm{V_2^*f_2-\xi}_2\le\frac am\cdot\norm{A_1^{-1}}\cdot\frac43
 \cdot2\norm{A_1}=\frac83\,\kappa_1\,\frac am\le\delta,
 \qquad\norm{f_2}_H^2\le1+\delta^2 .
\]

\smallskip\noindent\emph{Step 5. Conclusion.} We apply
Proposition~\ref{limitpair} with $N=2$ to the pair $(f_2,G_2)$. It
gives $f$ and $\lambda$ with $\lambda(T^{2j}f)=0$ for $j\ge0$, with
$\lambda(Tf)=c$ by~\eqref{sharpodd}, and with
\[
 \norm f_H\,\norm\lambda\le(1+\delta^2)^{1/2}
 \prod_{n\ge3}(1+\varepsilon_n^2) .
\]
As in the proof of Theorem~\ref{squarethm},
$\sum_{n\ge3}\varepsilon_n^2\le\tfrac43\,\varepsilon_3^2$, and
$\varepsilon_3=(10d_2+1)(2d_2)^{-d_2/3}<2^{-25001}$. Since
$\delta^2=2^{-48510}$, we get
$\norm f_H\,\norm\lambda\le1+2^{-48000}$. The lower bound for the
distance follows as in the proof of Theorem~\ref{distance}.
\end{proof}

\section*{AI disclosure}
The authors used several large language models to study the coupled-block construction, to obtain the present counterexamples and in preparing
the manuscript. The authors take full responsibility for all arguments, statements, and conclusions in the paper.

\section*{Acknowledgements}
The authors acknowledge the support of
CDP C2EMPI and institutional partners for the R-CDP-24-004-C2EMPI
project, the EU-COST actions and EPSRC (grant EP/Y008375/1).

\end{document}